\documentclass[11pt,a4paper]{article}
\usepackage[T1]{fontenc}
\usepackage{lmodern}
\usepackage[margin=1in]{geometry}
\usepackage{amsmath,amssymb,amsthm}
\usepackage{microtype}
\usepackage{tikz}
\usepackage{float}
\usetikzlibrary{decorations.pathreplacing,arrows.meta}
\usepackage[hidelinks]{hyperref}
\hypersetup{
  pdftitle={Recovery of planted independent sets and pointwise anti-concentration of the independence number},
  pdfauthor={Yiming Chen and Xiaofan Guo},
  pdfsubject={Exact, list and almost-exact recovery in random graphs}
}
\numberwithin{equation}{section}
\newtheorem{theorem}{Theorem}[section]
\newtheorem{proposition}[theorem]{Proposition}
\newtheorem{lemma}[theorem]{Lemma}
\newtheorem{corollary}[theorem]{Corollary}

\theoremstyle{definition}
\newtheorem{definition}[theorem]{Definition}
\theoremstyle{remark}
\newtheorem{remark}[theorem]{Remark}
\renewcommand{\P}{\mathbb P}
\newcommand{\E}{\mathbb E}
\newcommand{\M}{\mathcal M}
\newcommand{\W}{\mathcal W}
\newcommand{\ind}{\mathbf 1}
\newcommand{\R}{\mathbb R}
\newcommand{\Z}{\mathbb Z}
\DeclareMathOperator{\Bin}{Bin}
\DeclareMathOperator{\mmse}{mmse}
\allowdisplaybreaks[2]
\title{Recovery of planted independent sets and pointwise anti-concentration of the independence number}
\author{
    Yiming Chen\textsuperscript{$\dagger$}
    \qquad
    Xiaofan Guo\textsuperscript{$\ast$}\\[6pt]
    \normalsize\textsuperscript{$\ast$}School of Mathematical Sciences,
    Ocean University of China, guoxf@ouc.edu.cn\\
    \normalsize\textsuperscript{$\dagger$}School of Mathematical Sciences,
    Peking University, ymchenmath@math.pku.edu.cn\\[3pt]
}
\date{}

\begin{document}
\maketitle

\begingroup
\renewcommand{\thefootnote}{\fnsymbol{footnote}}
\footnotetext[2]{Y.M. Chen is supported by the
National Key R\&D Program of China (No.~2023YFA1010101).}
\footnotetext[1]{Corresponding author. X. Guo is supported by NSF of Shandong Province
(No.~ZR2026QC1076).}
\endgroup

\begin{abstract}
We study the recovery of a planted independent set in the
Erd\H{o}s--R\'enyi random graph $G_{n,p}$, where $p=n^{-1+\delta}$
for fixed $0<\delta<1/3$. For exact recovery, we show that when the planted size $k$ is the
upper $\tau$-quantile of the independence number before planting,
the optimal success probability is $\frac{\tau+o(1)}{\binom{n}{k}(1-p)^{\binom{k}{2}}}$ for any fixed $\tau\in(0,1)$. 
For almost-exact recovery, let $k_0$ be the largest integer $j$ with
$\binom nj(1-p)^{\binom j2}\ge1$. If
$k_0-k=(x+o(1))\frac{4\log^2(np)}{e^2np^2}$ for fixed $x\ne1+2\log 2$, then
\[
    \sup_{\substack{\widehat S=\widehat S(G)\\|\widehat S|=k}}
    \frac{\mathbb E_*|\widehat S\cap S|}{k}
    \longrightarrow
    \begin{cases}
        1, & x<1+2\log 2,\\
        0, & x>1+2\log 2.
    \end{cases}
\]
By complementation, this gives a second-order refinement of
the all-or-nothing threshold of Mossel et al.~\cite{Mossel} for planted cliques.
For $1/4<\delta<1/3$, we also obtain Gaussian profiles for the
optimal list recovery probability and the normalized minimum mean squared error.
As an application, we derive asymptotics for the optimal
probability of recovering a hidden community with a small
Hamming error, where edges occur with probability $cp$ inside
the community and $p$ elsewhere, for fixed $0<c<1$.
A key tool for exact and small-error recovery is the pointwise
anti-concentration inequality
\[
  \sup_{j\in\mathbb Z}\mathbb P\bigl(\alpha(G_{n,p})=j\bigr)
  \le C_\delta\frac{np^{3/2}}{\log n},
\]
which resolves a conjecture of Bohman and Hofstad~\cite{BH}.
\end{abstract}

\section{Introduction}\label{sec:intro}
One of the classical problems in statistical inference on random graphs is the recovery of a planted clique~\cite{AKS,Jerrum,Kucera}. Given an Erd\H{o}s--R\'enyi random graph \(G_{n,q}\), choose a set \(S\) of \(k\) vertices uniformly at random and add all missing edges within \(S\). Given only the resulting graph, can one recover \(S\) exactly? 
A striking feature of some planted recovery problems is the
\emph{all-or-nothing} (AoN) phenomenon~\cite{Mossel,LPRZ}. In the regime studied here, as the planted size $k$ crosses a critical threshold, the
optimal expected fraction of planted vertices recovered by a $k$-set estimator undergoes a
sharp transition from $o(1)$ to $1-o(1)$. Specifically,
below the transition window, no $k$-set estimator can recover a positive
fraction of the planted vertices, whereas above it,
almost-exact recovery is possible. The location and width of the phase transition, as well as
the behavior of the optimal overlap within the critical window, are of particular interest.

The exact recovery of a planted clique has been extensively studied
from both computational and information-theoretic perspectives.
In the classical setting $q=1/2$, Alon, Krivelevich and
Sudakov~\cite{AKS} gave a polynomial-time spectral algorithm
that achieves exact recovery with high probability when
$k\geq C\sqrt n$ for any fixed $C>0$.
For a single planted clique, the minimax lower bound of Chen and
Xu~\cite{CX} gives an error probability of
at least $1/4$ if $128\le k\le n/2$ and $k\log(1/q)\le (\log n)/192$.
More recently, Huleihel~\cite{Huleihel}
derived lower bounds on the error probability for balanced planted
subgraphs by relating the optimal success
probability to the number of copies of the planted subgraph.
List recovery has also been studied in semirandom models for
planted independent sets~\cite{MMT} and cliques~\cite{BBKS,GW}.
For $q=1-n^{-1+\delta}$ with fixed $0<\delta<1/3$ and $k$ within
$o(\log n/(n(1-q)^{3/2}))$ of some quantile, we determine the optimal probability of exact
recovery up to a factor of $1+o(1)$ and establish a sharp
threshold for exact list recovery on the logarithmic scale.

When exact recovery is impossible, a natural question is
whether one can still recover all but a vanishing fraction
of the planted vertices, which is referred to as almost-exact recovery.
For planted cliques of size $k\to\infty$, Mossel et al.~\cite{Mossel}
established an AoN transition for the normalized minimum mean squared
error (MMSE) in estimating the planted edges at the first moment
threshold $q_0=\binom nk^{-1/\binom k2}$.
For weakly dense planted subgraphs, given any prescribed MMSE levels,
Lee et al.~\cite{LPRZ} determine the corresponding edge probability threshold up to a factor of \((1+o(1))\).
See also Hou and Liu~\cite{HouLiu} for almost-exact recovery
of hidden graphs from random edge weights.
These multiplicative bounds do not charactorize the MMSE profile for the case
$q_0\to1$ and $\log q/\log q_0\to1$.
Lee et al.~\cite{LPRZ} identified the behavior near the
thresholds as a direction for further work.
For planted cliques with $q=1-n^{-1+\delta}$, $0<\delta<1/3$,
we locate the AoN transition in $k$ to second order relative to
the typical clique number of the background graph.
For $1/4<\delta<1/3$, we further determine the limiting Gaussian
profile of the MMSE and, for a given sequence $k=k(n)$, the width
of the critical window in $\log q$.

Taking the complement of the observed graph turns the planted clique
into a \emph{planted independent set} (PIS) in $G_{n,p}$, where $p=1-q$.
A natural extension of the PIS model
allows edges within the planted set to occur with probability
$cp$ and all other edges with probability $p$, where $0<c<1$ is fixed.
A related problem is detecting a denser hidden community, for which
Arias-Castro and Verzelen~\cite{ACV} established minimax
detection bounds and identified regimes in which simple
edge-count or scan tests are asymptotically optimal.
Going beyond detection, Hajek, Wu and Xu~\cite{HWX}
derived sharp information-theoretic conditions for exact
and almost-exact recovery problems of a hidden community under
regularity assumptions. See~\cite{VAC,HWXdetect,EH} for related work on
detection and~\cite{GauM,JKRS,ChenReconstruction} for reconstruction
from local neighborhoods. For $p=n^{-1+\delta}$ with $0<\delta<1/3$
and $k$ within
$o(\log n/(n(1-q)^{3/2}))$ of some quantile, we notice that detection is possible but almost-exact
recovery is not for any fixed $0<c<1$.
In this regime, we derive sharp asymptotics for the optimal probability
of recovering the hidden community with a small Hamming error in
the range of list sizes for which the gain is linear, and determine
when linearity for the gain breaks down.

It is worth pointing out that our argument relies on pointwise anti-concentration
of the independence number, which enables us to obtain
sharp asymptotics for the optimal recovery probability. 
In fact, the anti-concentration of the independence number of sparse
random graphs has received considerable attention.
Bohman and Hofstad~\cite{BH} established a
pointwise anti-concentration bound of order $n^{-1/2}$
for $p=\lambda/n$ with fixed $\lambda>0$ and conjectured
a bound of $np^{3/2}$ up to polylogarithmic factors
for $0<\delta<1/3$.  For related work on concentration, anti-concentration and
moderate deviations of other random graph statistics,
see~\cite{CHL,FLS,FKS,GK,SS,SSZ,CHZ}.
We prove a uniform pointwise bound of order
$np^{3/2}/\log n$ throughout the range $0<\delta<1/3$,
which resolves Conjecture~16 of Bohman and
Hofstad~\cite{BH} in a stronger form.

\subsection*{Notation and organization of the paper}

Throughout the rest of the paper, all logarithms are natural unless otherwise specified, and
all limits are taken as $n\to\infty$. We write
$[n]=\{1,\ldots,n\}$, $d=np$ and $L=\log d$.
For positive sequences $f$ and $g$, we write $f=o(g)$ if $f/g\to0$,
$f=O(g)$ if $f/g$ is bounded, $f=\Omega(g)$ if $f/g$ is bounded
away from zero, and $f=\omega(g)$ if $f/g\to\infty$. The subscript in
$f=O_\delta(g)$ indicates that the implied constant may depend on
$\delta$. For random sequences, $f=O_{\P}(g)$ means that $f/g$ is
bounded in probability, and $f=o_{\P}(g)$ means that $f/g\to0$ in
probability. We also write $f\ll g$ or $g\gg f$ if $f=o(g)$. 
Let $\Phi$ denote the standard normal distribution function.

The rest of the paper is organized as follows. In Section~\ref{Main Results}, we present
our main results.
Section~\ref{sec:prelim} introduces preliminaries
on the independence number and pairs of independent sets
with a prescribed overlap. We establish the pointwise
anti-concentration inequality (Theorem~\ref{thm:main})
in Section~\ref{sec:point} and prove the recovery
results in Section~\ref{sec:recovery}.

\section{Main Results} \label{Main Results}

In this paper, we study both recovery problems when $q\to 1$
and $k$ is close to the typical clique number of the background
graph. It is convenient to work with the complement $G$ of the
observed graph, so that $S$ is an independent set planted in
$G_{n,p}$, where $p=1-q$. Let $\P$ denote the null law $G_{n,p}$ and $\P_*$
the joint planted law of $(S,G)$. We write $\E$ and $\E_*$ for expectations under $\P$
and $\P_*$, respectively.

Assume
$p=n^{-1+\delta}$ for fixed $\delta\in(0,1/3)$. Let $\alpha(G)$ denote the independence
number of $G$. For fixed $\tau\in(0,1)$, define its upper $\tau$-quantile by
\[
    m_\tau=\max\{j\in[n]:\P(\alpha(G)\ge j)\ge\tau\}.
\]
Our main results reveal a pronounced difference between exact and almost-exact recovery. At $k=m_\tau$, a uniformly chosen independent $k$-set of $G$
contains all but $o(k)$ vertices of $S$ with high probability.
Yet even the optimal list of polynomial size contains $S$
with probability tending to zero. 
More specifically, we derive the sharp asymptotics for the
optimal probability of exact recovery in this regime and
locate the all-or-nothing transition for almost-exact
recovery to second order. As the key tool for the arguement for exact recovery, we provide
a pointwise anti-concentration inequality for the independence
number of $G_{n,p}$.

\subsection{Exact and list recovery}\label{sec:preview}

Let $X_k$ count the independent $k$-sets of $G$ and write
$\mu_k=\E X_k=\binom nk q^{\binom k2}$.
Under planting, the law of $G$ has density $X_k/\mu_k$
with respect to $\P$ (see also~\cite[(29)]{HR}). Given $G$, the planted set $S$ is
uniform among these $X_k$ sets, so the optimal conditional
probability of exact recovery is $1/X_k$.

\begin{theorem}\label{thm:exact}
Suppose that $|k-m_\tau|=o(w)$, where $w=\log n/(np^{3/2})$. Then
\begin{equation}\label{eq:one}
    \max_{\widehat S}\P_*\bigl(\widehat S(G)=S\bigr)
    =\E_*\!\left[\frac{1}{X_k}\right]
    =\frac{\P(\alpha(G)\ge k)}{\mu_k}
    =\frac{\tau+O_\delta\bigl((1+|k-m_\tau|)/w\bigr)}{\mu_k}.
\end{equation}
Moreover, $\log\mu_k\sim 4\log^3(np)/(e^2np^2)$.
\end{theorem}

\ifdefined\IntroPreview\newpage\fi
A natural extension of exact recovery is to allow a list of
candidates. For an integer $B\ge1$, let $\mathcal L$ range over all rules
that assign to $G$ a list of at most $B$ distinct $k$-sets.
By the same conditioning argument,
\begin{equation}\label{eq:list-prob}
    \max_{\mathcal L}\P_*\bigl(S\in\mathcal L(G)\bigr)
    =\E_*\min\{1,B/X_k\}
    =\frac{\E\min\{B,X_k\}}{\mu_k}.
\end{equation}

\begin{corollary}\label{cor:list}
Suppose that $|k-m_\tau|=o(w)$. For every fixed $\varepsilon>0$,
uniformly over the indicated list sizes,
\begin{equation}\label{eq:list-transition}
    \max_{\mathcal L}\P_*\bigl(S\in\mathcal L(G)\bigr)
    =
    \begin{cases}
        o(1), & B\le\mu_k^{1+2\log 2-\varepsilon},\\
        1-o(1), & B\ge\mu_k^{1+2\log 2+\varepsilon}.
    \end{cases}
\end{equation}
\end{corollary}

\begin{remark}
Under the assumptions of Corollary~\ref{cor:list}, 
\begin{equation}\label{eq:max-probability-list}
    \max_{\mathcal L}\P_*\bigl(S\in\mathcal L(G)\bigr)
    =\frac{B}{\mu_k}
    \begin{cases}
        \tau+o(1), & B\le\mu_k^{\log 2-\varepsilon},\\
        o(1), & B\ge\mu_k^{\log 2+\varepsilon}.
    \end{cases}
\end{equation}

The two exponents reflect the typical number of candidates under
different laws. Under $\P(\,\cdot\mid X_k>0)$,
$\log X_k/\log\mu_k$ converges in probability to $\log 2$,
which determines the range of linear gain. Under $\P_*$, the
limit is $1+2\log 2$, which determines the threshold
in~\eqref{eq:list-transition}. 
\end{remark}

\begin{remark}\label{rem:gaussian}
Suppose that $|k-m_\tau|=o(w)$. To describe the transition
in~\eqref{eq:list-transition}, consider the vertices outside $S$
with zero or one neighbor in $S$.
Under the planted law,
\begin{equation}\label{eq:means}
\begin{aligned}
    \E_*\bigl|\{v\notin S : N_G(v)\cap S=\varnothing\}\bigr|
        &=(n-k)q^k,\\
    \E_*\bigl|\{v\notin S : |N_G(v)\cap S|=1\}\bigr|
        &=(n-k)kpq^{k-1}.
\end{aligned}
\end{equation}
A vertex with one neighbor in $S$ can replace that neighbor.
A vertex with no neighbors in $S$ can replace any member of $S$
or simply be added to $S$. Since the number of such vertices is
binomial with mean $(n-k)q^k\to\infty$, with high probability $S$ is
not even maximal. Thus finding a maximum independent set, as in
Feige and Ofek~\cite{FO}, would typically fail to recover $S$.

Suppose now that $1/4<\delta<1/3$. For $B>0$ and $(n-k)q^k<k$, define $t_B$ by
\begin{align*}
    \log B
    &=(n-k)q^k\log\frac{ek}{(n-k)q^k}
      +(n-k)kpq^{k-1}\log 2\\
    &\quad+t_B\sqrt{(n-k)q^k}\log\frac{k}{(n-k)q^k}.
\end{align*}
Then, uniformly over integers $B\ge1$,
\begin{equation}\label{eq:normallist}
    \max_{\mathcal L:\,|\mathcal L(G)|\le B}
    \P_*\bigl(S\in\mathcal L(G)\bigr)
    =\Phi(t_B)+o(1).
\end{equation}
\end{remark}

\subsection{Almost-exact recovery}

Given $G$, the optimal probability of exact recovery depends only
on the number of independent $k$-sets. For almost-exact recovery,
we also need to know how much these sets overlap. Let $S'$ be a conditionally independent copy of $S$ given $G$.
Let $U_S=(\ind_{\{i,j\}\subseteq S})_{i<j}$
be the edge indicator vector of the planted clique. The normalized
minimum mean squared error (MMSE) satisfies
\begin{equation}\label{eq:risk}
    \mmse(k)
    =\frac{\E_*\bigl\|U_S-\E_*[U_S\mid G]\bigr\|_2^2}
          {\binom{k}{2}}
    =1-\frac{\E_*\binom{|S\cap S'|}{2}}{\binom{k}{2}}.
\end{equation}

With $q_0$ as in Section~\ref{sec:intro}, we locate the transition even when $\log q/\log q_0\to1$.

\begin{theorem}\label{thm:approx}
Suppose that, for some fixed $s\in\R$,
\begin{equation}\label{eq:shift}
    \frac{m_\tau-k}{(n-m_\tau)q^{m_\tau}}\longrightarrow s.
\end{equation}
Then
\begin{equation}\label{eq:mmse-transition}
    \mmse(k)\longrightarrow
    \begin{cases}
        0, & s<2\log 2,\\
        1, & s>2\log 2.
    \end{cases}
\end{equation}

For fixed $1/4<\delta<1/3$, suppose instead that
$np=n^{\delta+o(1)}$ and
$|k-m_\tau|=O((n-m_\tau)q^{m_\tau})$.
Then, with $t_B$ as in Remark~\ref{rem:gaussian},
\begin{equation}\label{eq:normalrisk}
    \mmse(k)=\Phi(t_{\mu_k})+o(1).
\end{equation}
\end{theorem}

\begin{remark}
Under~\eqref{eq:shift}, if $s<2\log 2$, the posterior sample $S'$
contains all but $o(k)$ vertices of $S$ with high probability
by~\eqref{eq:risk} and~\eqref{eq:mmse-transition}.
In particular, the optimal expected overlap is at least $\E_*|S\cap S'|$,
since conditional on $G$ the posterior sample randomizes over $k$-sets.

If $s>2\log 2$, then $\E_*|S\cap S'|=o(k)$.
Hence, for every estimator $\widehat S=\widehat S(G)$ of size $k$,
Cauchy--Schwarz gives
\[
    \E_*|S\cap\widehat S|
    \le\left(k\E_*\sum_{i=1}^n\P_*(i\in S\mid G)^2\right)^{1/2}
    =\bigl(k\E_*|S\cap S'|\bigr)^{1/2}=o(k).
\]
\end{remark}

\begin{remark}\label{rem:thresholds}
Under~\eqref{eq:shift}, $\mu_k=\mu_{m_\tau}^{1+s+o(1)}$.
For a planted $m_\tau$-set, Corollary~\ref{cor:list} locates
the list recovery threshold at
$\mu_{m_\tau}^{1+2\log 2+o(1)}$.
The two exponents coincide precisely when $s=2\log 2$.

Since $\log\lceil\mu_k\rceil/\log\mu_{m_\tau}\to\max\{1+s,0\}$,
Corollary~\ref{cor:list} and~\eqref{eq:mmse-transition} give, for $s\ne 2\log 2$,
\begin{equation}\label{eq:list-risk}
    \mmse(k)
    =\frac{\E\min\{\lceil\mu_k\rceil,X_{m_\tau}\}}
           {\mu_{m_\tau}}+o(1).
\end{equation}
By~\eqref{eq:list-prob}, the fraction is the optimal probability
of recovering a planted $m_\tau$-set with a list of at most
$\lceil\mu_k\rceil$ candidates.
In fact, \eqref{eq:list-risk} also holds under the assumptions
of~\eqref{eq:normalrisk}, including within the critical window
(see Section~\ref{subsec:approxproof}).
\end{remark}

\subsection{Recovering a hidden community with few errors}
\label{subsec:softintro}

We now allow edges within the planted set $S$. Conditional on
a uniform $k$-subset $S$ of $[n]$, edges are independent with
probability $cp$ inside $S$ and $p$ elsewhere, where
$c\in[0,1)$ is fixed and known. Write $\P_*^{(c)}$ for the
joint law of $(S,G)$, so that $\P_*^{(0)}=\P_*$.

When $|k-m_\tau|=o(w)$, the edge count alone distinguishes
the planted and null models with high probability. Planting
reduces the expected number of edges by
$(1-c)p\binom{k}{2}\gg n\sqrt p$, while the standard deviation
is $O(n\sqrt p)$ under either law. 

In this range, almost-exact recovery is possible for $c=0$
by Theorem~\ref{thm:approx}, but impossible for every fixed
$0<c<1$. Indeed, for $0<c<1$,
\[
    \frac{(k-1)D_{\mathrm{KL}}\bigl(
        \operatorname{Bern}(cp)\,\|\,\operatorname{Bern}(p)
    \bigr)}{\log(n/k)}
    \longrightarrow 2(1-c+c\log c)<2.
\]
For fixed $0<c<1$, the single-edge log-likelihood ratio takes values
$\log c$ and $\log((1-cp)/q)$ and is thus uniformly bounded.
By Hajek, Wu and Xu~\cite{HWX},
almost-exact recovery 
requires the limit inferior of this ratio to be at least $2$.

We return to the list recovery problem of Section~\ref{sec:preview},
now allowing up to $R$ errors. Let $\mathcal L(G)$ contain
at most $B$ distinct subsets of $[n]$ of arbitrary sizes. For a candidate $\mathcal C\in\mathcal L(G)$, let
$i=|\mathcal C\setminus S|$ and $j=|S\setminus\mathcal C|$
be the numbers of false positives and false negatives,
respectively. Then $|\mathcal C\triangle S|:=|(\mathcal C\setminus S)\cup (S\setminus\mathcal C)|=i+j$ and
$|\mathcal C|=k+i-j$. Define $W=(n-k)\bigl(q/(1-cp)\bigr)^k$ and
$D_R=\max_{i+j=R} k^iW^j/(i!\,j!)$, where the maximum
is over nonnegative integers $i$ and $j$. Roughly,
$k^i/i!$ counts the ways to delete $i$
vertices from $\mathcal C$, while $W^j/j!$ gives the
corresponding weighted count for adding $j$ vertices.

\begin{theorem}\label{thm:community}
Suppose that $|k-m_\tau|=o(w)$ and fix $c\in[0,1)$.
Let $R$ be a nonnegative integer satisfying
\begin{equation}\label{eq:smallR}
    R=o(w),\quad \text{and}  \quad
    \begin{cases}
        R=o\bigl((np)^c/\log^2 n\bigr), & 0<c<1,\\
        R=o\bigl(np/\log^2 n\bigr), & c=0.
    \end{cases}
\end{equation}
Then, for every fixed $\varepsilon>0$, uniformly over
the indicated list sizes,
\begin{equation}\label{eq:soft}
    \max_{\mathcal L}\P_*^{(c)}\bigl(
        \exists\,\mathcal C\in\mathcal L(G)
        \text{ with }|\mathcal C\triangle S|\le R\bigr)
    =\frac{BD_R(1-cp)^{\binom{k}{2}}}{\mu_k}
    \begin{cases}
        \tau+o(1), & B\le\mu_k^{\log 2-\varepsilon},\\
        o(1), & B\ge\mu_k^{\log 2+\varepsilon}.
    \end{cases}
\end{equation}
\end{theorem}

In the first range of~\eqref{eq:soft}, the gain over exact
recovery with a single candidate is asymptotic to $BD_R$.
The exponent $\log 2$ governing the range of linear gain
in $B$ is independent of both $c$ and $R$.

\begin{remark}
Even when $k$ is known, it can be suboptimal to restrict
the candidates to sets of size $k$.
For instance, when $R=1$, such a restriction eliminates
any gain from allowing an error, since the symmetric
difference of two $k$-sets has even cardinality.

In the first range of~\eqref{eq:soft}, allowing one error at the same list size
increases the optimal success probability by a factor asymptotic to $D_1=\max\{k,W\}$.
It is asymptotically optimal to use candidates of size
$k+1$ for $c\le1/2$ and $k-1$ for $c>1/2$
(Remark~\ref{rem:optimal-size}).
\end{remark}

\subsection{Pointwise anti-concentration of the independence number}

A key technique in deriving asymptotics for the probability
of recovery with few or no errors is to bound the upper tail
of $\alpha(G)$ near $m_\tau$. By definition,
\[
    0\le \P(\alpha(G)\ge m_\tau)-\tau
    <\P(\alpha(G)=m_\tau),
\]
which leads us to seek a uniform upper bound on the point
probabilities of $\alpha(G_{n,p})$.

For fixed $p\in(0,1)$, classical results on the clique number
of the complement imply that $\alpha(G_{n,p})$ is concentrated
on two consecutive integers~\cite{Matula72,Matula76,BE}
(see also~\cite{Matula70,GM}).
For $1/n\ll p\ll 1$, Frieze~\cite{Frieze} determined the
independence number up to an additive error of $o(1/p)$
with high probability. Bohman and Hofstad~\cite[Corollary~11]{BHbic} proved
two-point concentration for $p=n^{-1/3+\varepsilon}$
with fixed $0<\varepsilon<1/3$.
They subsequently extended this result to
$p>n^{-2/3+\varepsilon}$ for every fixed
$\varepsilon>0$~\cite[Theorem~1]{BH} and then to
$p\gg(\log n/n)^{2/3}$~\cite[Theorem~2(i)]{BHm}.

For $p=n^{-1+\delta}$ with fixed $0<\delta<1/3$,
Sah and Sawhney~\cite[Theorem~2]{BH} showed that there
exists $p'\in[p,2p]$ for which $\alpha(G_{n,p'})$ is not
concentrated on fewer than $\log(np)/(2np^{3/2})$
consecutive integers. When $1/4<\delta<1/3$, Bohman and
Hofstad~\cite[Theorem~2(ii)]{BHm} showed that an interval
containing $\alpha(G_{n,p})$ with high probability cannot have length $O(w)$.

For $p=\lambda/n$ with fixed $\lambda>0$, Bohman and
Hofstad~\cite[Theorem~12]{BH} obtained an $O_\lambda(n^{-1/2})$
bound on the largest point probability of $\alpha(G_{n,p})$.
Their proof relies on four-vertex tree components, which are
absent with high probability when $np$ grows polynomially in $n$. Observing that $np^{3/2}=\lambda^{3/2}n^{-1/2}$ when
$p=\lambda/n$, Bohman and Hofstad~\cite[Conjecture~16]{BH}
conjectured that $np^{3/2}$ remains an upper bound up to
polylogarithmic factors throughout the range $0<\delta<1/3$.
We prove the following stronger bound.

\begin{theorem}\label{thm:main}
Suppose that $p=n^{-1+\delta}$ for fixed $0<\delta<1/3$.
There exists a constant $C_\delta$ such that, for all
sufficiently large $n$,
\begin{equation}\label{eq:point}
    \sup_{k\in\Z}\P\bigl(\alpha(G_{n,p})=k\bigr)
    \le C_\delta\frac{np^{3/2}}{\log n}.
\end{equation}
\end{theorem}

For $1/4<\delta<1/3$, \eqref{eq:point} is
sharp up to a constant factor. 
Bohman and Hofstad~\cite{BHm} showed that
for every sequence $b_n\to\infty$, some interval of length $b_n w$
contains $\alpha(G_{n,p})$ with high probability. Write
$M_n=\sup_j\P(\alpha(G_{n,p})=j)$. If $wM_n\to0$ along a subsequence,
choose $b_n\to\infty$ so slowly that $b_n wM_n\to0$ along it.
The probability of this interval is then at most $(b_n w+1)M_n=o(1)$,
a contradiction. Thus $M_n=\Omega(1/w)$.

By the definition of $m_\tau$, summing~\eqref{eq:point} gives
\begin{equation}\label{eq:tail}
    \bigl|\P(\alpha(G)\ge k)-\tau\bigr|
    \le C_\delta(1+|k-m_\tau|)\frac{np^{3/2}}{\log n},
    \qquad k\in\Z.
\end{equation}
In particular, if $|k-m_\tau|+R=o(\log n/(np^{3/2}))$, then
$\P(\alpha(G)\ge k+t)=\tau+o(1)$ uniformly over
integers $|t|\le R$.

\section{Preliminaries}\label{sec:prelim}

In this section and Sections~\ref{sec:overlaps}--\ref{sec:number},
we allow $p$ to vary over the wider range $n^{\delta_-}\le d\le n^{\delta_+}$ for $0<\delta_-<\delta_+<1/2$, where $\delta_-$ and $\delta_+$ are fixed.

\subsection{Localization of the independence number}

In the vertex exposure process, the coordinate of vertex $v$ records
its neighbors in $\{1,\ldots,v-1\}$. Changing one coordinate changes
$\alpha(G)$ by at most one, and the coordinates of any independent
$k$-set certify that $\alpha(G)\ge k$.
Thus Talagrand's convex distance inequality~\cite[Theorem~4.1.1
and Lemma~4.1.2]{Talagrand} gives, for $0<p<1$ and integers
$1\le r\le k\le n$,
\begin{equation}\label{eq:alpha-tal}
    \P\bigl(\alpha(G)\le k-r\bigr)\P\bigl(\alpha(G)\ge k\bigr)
    \le \exp\left(-\frac{r^2}{4k}\right).
\end{equation}

\begin{lemma}\label{lem:window}
There is a deterministic interval of integers $\W(n,p)\subseteq[n]$
such that
\begin{gather}
    \P\bigl(\alpha(G)\notin\W(n,p)\bigr)=n^{-\omega(1)},
    \label{eq:window}\\
    \sup_{k\in\W(n,p)}
    \left|pk-2\bigl(L-\log L+\log(e/2)\bigr)\right|=o(1).
    \label{eq:locationwindow}
\end{gather}
\end{lemma}

\begin{proof}
Let $M$ be an integer median of $\alpha(G)$.
Frieze's theorem~\cite{Frieze} gives
\[
    pM=2\bigl(L-\log L+\log(e/2)\bigr)+o(1)
\]
uniformly, since it applies to every sequence $p=p(n)$
in the range $n^{\delta_-}\le d\le n^{\delta_+}$.
Let $r=\lceil\sqrt M\log n\rceil$ and
$\W(n,p)=\{k\in[n]:|k-M|<r\}$.
Since $M\sim 2L/p$, we have $r=o(M)$ and $M=o(n)$.
Applying~\eqref{eq:alpha-tal} with $k=M$ and $k=M+r$ gives
\[
    \P\bigl(\alpha(G)\notin\W(n,p)\bigr)
    \le 2e^{-r^2/(4M)}+2e^{-r^2/(4(M+r))}
    \le 4e^{-(\log n)^2/8}.
\]
Finally, $pr=O(\sqrt{pL}\log n)=o(1)$,
which proves~\eqref{eq:locationwindow}.
\end{proof}

\subsection{First moment estimates}

If $pk\sim 2L$, then $k=o(n)$ and $kp^2=o(1)$.
By Stirling's formula and $\log q=-p+O(p^2)$,
\begin{equation}\label{eq:stirling}
    \frac{\log\mu_k}{k}
    =\log\frac nk+1-\frac{pk}{2}+o(1)
    =L-\log L+\log(e/2)-\frac{pk}{2}+o(1),
\end{equation}
where we used $\log(n/k)=L-\log(pk)$.
In particular, \eqref{eq:locationwindow} and~\eqref{eq:stirling} imply
\begin{equation}\label{eq:meanwindow}
    \sup_{k\in\W(n,p)}\frac{|\log\mu_k|}{k}=o(1).
\end{equation}

Let $k_0=\max\{j\in[n]:\mu_j\ge1\}$ denote the first moment cutoff.

\begin{lemma}\label{lem:cutoff-estimates}
We have $pk_0=2(L-\log L+\log(e/2))+o(1)$.
If $p|k-k_0|=o(1)$, then
\begin{align}
    (n-k)q^k
    &\sim nq^{k_0}\sim\frac{k^2}{e^2n}
    \sim\frac{4nL^2}{e^2d^2},
    \label{eq:cutoff-size}\\
    \log\mu_k
    &=(k_0-k)L+O\bigl(L+|k-k_0|\log L\bigr).
    \label{eq:log-mean}
\end{align}
\end{lemma}

\begin{proof}
Fix $\varepsilon>0$ and choose integers $k_\pm$ such that
$pk_\pm=2(L-\log L+\log(e/2))\pm\varepsilon+O(p)$.
By~\eqref{eq:stirling},
$\log\mu_{k_\pm}/k_\pm=\mp\varepsilon/2+o(1)$.
Since $\mu_{j+1}/\mu_j=(n-j)q^j/(j+1)$ decreases in $j$,
we have $k_-\le k_0<k_+$ for all sufficiently large $n$.
Letting $\varepsilon\downarrow0$ gives $$pk_0=2(L-\log L+\log(e/2))+o(1).$$ Since $k_0p^2=O(pL)=o(1)$, we obtain
\[
    q^{k_0}=\exp\{-pk_0+O(k_0p^2)\}
    \sim\frac{4L^2}{e^2d^2}.
\]

Suppose that $p|k-k_0|=o(1)$.
Uniformly for integers $j$ between $k$ and $k_0$,
we have $q^j\sim q^{k_0}$ and $j\sim 2nL/d$.
Then we have~\eqref{eq:cutoff-size} and
$\mu_{j+1}/\mu_j\sim 2L/(e^2d)$.
Hence
\[
    \log\frac{\mu_{j+1}}{\mu_j}=-L+O(\log L).
\]
By the definition of $k_0$,
$0\le\log\mu_{k_0}
<\log(\mu_{k_0}/\mu_{k_0+1})=O(L)$.
Summing the logarithmic increments between $k$ and $k_0$
now gives~\eqref{eq:log-mean}.
\end{proof}

\subsection{Counting pairs of independent sets}

Let $\mathcal I_k$ denote the family of independent
$k$-sets of $G$. For $0\le i\le k$, let
$P_i=\binom ki\binom{n-k}{k-i}/\binom nk$
be the probability that two $k$-subsets of $[n]$
chosen independently and uniformly intersect in exactly
$i$ vertices. Since two such sets have $\binom i2$
potential edges in common,
\begin{equation}\label{eq:pair-count}
    \E\bigl|\{(S,T)\in\mathcal I_k^2:|S\cap T|=i\}\bigr|
    =\binom nk^2 P_i q^{2\binom k2-\binom i2}
    =\mu_k^2P_iq^{-\binom i2}.
\end{equation}

For a fixed $k$-set $S$ and $0\le j\le k$, symmetry
and~\eqref{eq:pair-count} give
\begin{equation}\label{eq:farend}
\begin{aligned}
    \E\bigl[\#\{T\in\mathcal I_k:|S\setminus T|=j\}
        \mid S\in\mathcal I_k\bigr]
    &=\mu_k P_{k-j}q^{-\binom{k-j}2}\\
    &=\binom kj\binom{n-k}j q^{kj-\binom{j+1}2}.
\end{aligned}
\end{equation}

For intermediate overlaps, we use the smaller of $|S\cap T|$
and $|S\setminus T|$ as the index $i$.

\begin{lemma}\label{lem:pair-bounds}
Suppose that $pk\sim 2L$ and let $u>0$ satisfy
$pu\le1$ and $\log(1/(pu))=o(L)$.
Then, for all sufficiently large $n$ and every integer $u\le i\le k/2$,
\begin{equation}\label{eq:pair-bounds}
    \max\left\{
        P_iq^{-\binom i2},\,
        \mu_k P_{k-i}q^{-\binom{k-i}2}
    \right\}\le e^{-iL/3}.
\end{equation}
\end{lemma}

\begin{proof}
We have $\log(n/k)\sim L$ and, uniformly for $u\le i\le k/2$,
\[
    \log(k/i)\le\log(pk)+\log(1/(pu))=o(L).
\]
A union bound over the $i$-subsets of a fixed $k$-set gives
\[
    P_i\le\binom ki\frac{\binom{n-i}{k-i}}{\binom nk}
    \le\binom ki\left(\frac kn\right)^i.
\]
Since $-\log q\le p/q$ and $i\le k/2$,
\begin{equation}\label{eq:pair-overlap}
    \frac1i\log\left(P_iq^{-\binom i2}\right)
    \le -\log\frac nk+\log\frac{ek}{i}+\frac{pk}{4q}
    =-\frac L2+o(L).
\end{equation}
Similarly, by~\eqref{eq:farend} with $j=i$ and $\log q\le-p$,
\begin{equation}\label{eq:pair-replacements}
\begin{aligned}
    \frac1i\log\left(\mu_kP_{k-i}q^{-\binom{k-i}2}\right)
    &\le \log\frac nk+2\log\frac{ek}{i}
        -pk+\frac{p(i+1)}2\\
    &\le L-\frac34pk+o(L)=-\frac L2+o(L).
\end{aligned}
\end{equation}
Combining~\eqref{eq:pair-overlap} and~\eqref{eq:pair-replacements}
yields~\eqref{eq:pair-bounds}.
\end{proof}

\section{Pointwise anti-concentration}\label{sec:point}

Let $\M(G)$ denote the family of maximum independent sets of $G$.
Adding edges to $G$ decreases $\alpha(G)$ when every member
of $\M(G)$ contains at least one of the new edges.
We say that independent sets $C_1,\ldots,C_r$ \emph{cover} $\M(G)$ if
\begin{equation}\label{eq:cover}
    \text{for every }S\in\M(G)\text{ there is a }j\in[r]
    \text{ with } C_j\subseteq S.
\end{equation}
It then suffices to add an edge inside each $C_j$.

\begin{proposition}\label{prop:cover}
For every fixed $A>0$, there exists a constant $B>0$ such that,
with probability $1-O(n^{-A})$, $\M(G)$ admits a cover
$C_1,\ldots,C_r$ satisfying $r\le n^B$ and
\begin{equation}\label{eq:size}
|C_j|\ge L/p,\qquad 1\le j\le r.
\end{equation}
\end{proposition}

Krivelevich, Sudakov, Vu and Wormald~\cite[Section~2]{KSVW} studied
the minimum number of vertex pairs needed to hit every independent set
of a prescribed size, where a pair hits a set if both endpoints lie in it.
For the analogous problem of hitting all maximum independent sets
with vertices, see Alon~\cite{Alon}.
Here we add edges at random and use~\eqref{eq:size} to bound the
waiting time until every $C_j$ has been hit.

\subsection{Overlaps and clusters}\label{sec:overlaps}

For random graphs of fixed average degree, the geometry of
large independent sets has been studied by Coja-Oghlan and
Efthymiou~\cite{CE} and Gamarnik and Sudan~\cite{GS}
(see also~\cite{RV,Wein,GKW} for related work on overlap
patterns).
We show that, with high probability, any two maximum
independent sets are either nearly disjoint or nearly
identical.

By the uniformity of~\eqref{eq:meanwindow}, we may choose a sequence
$f_n\to0$, independent of $p$, such that
\begin{equation}\label{eq:fn}
    f_n\ge\frac{1}{\log\log n},
    \quad \text{and} \quad
    \sup_{k\in\W(n,p)}\frac{|\log\mu_k|}{k}\le f_n^2.
\end{equation}
Set $u=f_n/p$. Since $pk\sim 2L$ by~\eqref{eq:locationwindow},
we have $uL\sim f_nk/2$ and hence, uniformly for $k\in\W(n,p)$,
\begin{equation}\label{eq:overlap-scale}
    |\log\mu_k|+\log n=o(uL).
\end{equation}

\begin{lemma}\label{lem:gap} Let $\mathcal E_{\mathrm{gap}}$ be the event that for every
$k\in\W(n,p)$ and all $S,T\in\mathcal I_k$, $|S\cap T|<u$ or $|S\setminus T|<u.$
We have $\P(\mathcal E_{\mathrm{gap}}^c)=n^{-\omega(1)}$.
\end{lemma}

\begin{proof}
Since $pu=f_n$ and $\log(1/f_n)=o(L)$, Lemma~\ref{lem:pair-bounds}
applies uniformly for $k\in\W(n,p)$.
By Markov's inequality and~\eqref{eq:pair-count},
\begin{align*}
    \P(\mathcal E_{\mathrm{gap}}^c)
    &\le \sum_{k\in\W(n,p)}\ \sum_{u\le i\le k-u}
        \mu_k^2 P_i q^{-\binom i2}\\
    &\le \sum_{k\in\W(n,p)}\ \sum_{u\le i\le k-u}
        \max\{\mu_k^2,\mu_k\}e^{-uL/3}\\
    &\le (n+1)^2e^{-uL/4}=n^{-\omega(1)}.
\end{align*}
The second inequality follows from~\eqref{eq:pair-bounds}
applied at $\min\{i,k-i\}$, and the last line follows
from~\eqref{eq:overlap-scale}.
\end{proof}

\begin{lemma}\label{lem:clusters}
Suppose that $\alpha(G)\in\W(n,p)$ and $\mathcal E_{\mathrm{gap}}$ holds.
For all sufficiently large $n$, $\M(G)$ admits a unique partition
into \emph{clusters} such that, for all $S,T\in\M(G)$,
\[
    \begin{cases}
        |S\setminus T|<u, & \text{if $S,T$ belong to the same cluster},\\
        |S\cap T|<u, & \text{if $S,T$ belong to distinct clusters}.
    \end{cases}
\]
\end{lemma}

\begin{proof}
Since $p\alpha(G)\sim 2L$ by~\eqref{eq:locationwindow} and
$pu=o(1)$, we have $\alpha(G)>3u$ for all sufficiently large $n$.
On $\mathcal E_{\mathrm{gap}}$, the cluster containing $S$
must therefore consist precisely of those $T\in\M(G)$
for which $|S\setminus T|<u$.

It remains to verify that the relation $S\sim T$ defined by
$|S\setminus T|<u$ is an equivalence relation on $\M(G)$. Reflexivity and symmetry are immediate since $|S|=|T|$.
For transitivity, suppose that $S\sim T$ and $T\sim U$. Then
\[
    |S\setminus U|
    \le |S\setminus T|+|T\setminus U|
    <2u<\alpha(G)-u.
\]
Hence $|S\cap U|>u$, so $\mathcal E_{\mathrm{gap}}$
implies $S\sim U$.
\end{proof}

\subsection{Common cores of clusters}\label{sec:cores}

Pairwise overlap alone gives no lower bound on the size of the
intersection of an entire cluster. For example, the sets obtained by
deleting one vertex from a fixed set differ pairwise by one replacement,
yet their intersection is empty. We show that a pruning procedure
leaves the same large subset in every member of a cluster. Ding, Sly and Sun~\cite[Section~2]{DSS} used a related
coarsening procedure to study maximum independent sets
in random regular graphs (see~\cite{FL,BGT} for earlier
results on the independence number).

For $U\subseteq[n]$, let $e_G(U)$ denote the number of edges induced
by $U$ and write $N_U(v)=N_G(v)\cap U$.
For $V\subseteq[n]$, put $N_U(V)=\bigcup_{v\in V}N_U(v)$.
For disjoint $U,V$, let $E_G(U,V)$ be the set of edges between them.
With $f_n$ as in~\eqref{eq:fn}, set
\[
    b=\left\lceil\frac{20L}{\log(1/f_n)}\right\rceil.
\]
Since $f_n\to0$ and $\log(1/f_n)=o(L)$, we have $b\to\infty$ and $b=o(L)$.

\begin{definition}\label{def:prune}
For an independent set $S$, its \emph{core} $C(S)$ is the largest
subset $C\subseteq S$ such that every vertex of $G$ has either no
neighbors or at least $b+1$ neighbors in $C$.
\end{definition}

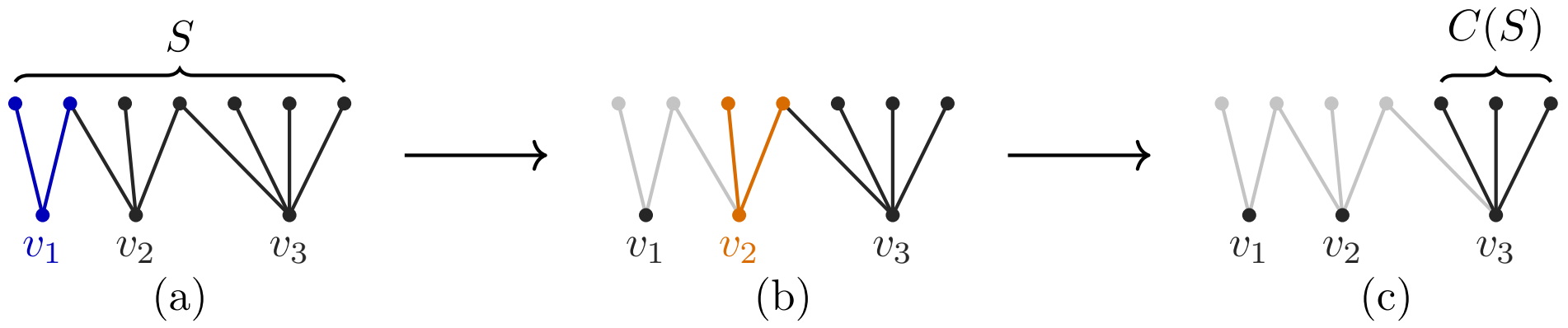
\begin{figure}[!htbp]
\centering
\begin{tikzpicture}[x=.44cm,y=.64cm,thick,
    kept/.style={black!85},gone/.style={black!23},
    first/.style={blue!72!black},second/.style={orange!85!black},
    every node/.style={font=\small}]
\foreach \panel/\offset/\lab in {0/0/a,1/11/b,2/22/c}{
  \begin{scope}[xshift=\offset*0.44cm]
    \foreach \v/\x/\targets in {1/.5/{0,1},2/2.2/{1,2,3},3/5/{3,4,5,6}}{
      \foreach \i in \targets{
        \def\styleuse{kept}
        \ifnum\panel=0 \ifnum\v=1 \def\styleuse{first}\fi\fi
        \ifnum\panel=1 \ifnum\v=2 \def\styleuse{second}\fi\fi
        \ifnum\i<\numexpr2*\panel\relax \def\styleuse{gone}\fi
        \draw[\styleuse] (\x,0)--(\i,1.4);
      }
    }
    \foreach \i in {0,...,6}{
      \def\styleuse{kept}
      \ifnum\panel=0 \ifnum\i<2 \def\styleuse{first}\fi\fi
      \ifnum\panel=1 \ifnum\i<4 \def\styleuse{second}\fi\fi
      \ifnum\i<\numexpr2*\panel\relax \def\styleuse{gone}\fi
      \fill[\styleuse] (\i,1.4) circle (1.6pt);
    }
    \foreach \v/\x in {1/.5,2/2.2,3/5}{
      \def\styleuse{kept}
      \ifnum\panel=0 \ifnum\v=1 \def\styleuse{first}\fi\fi
      \ifnum\panel=1 \ifnum\v=2 \def\styleuse{second}\fi\fi
      \fill[\styleuse] (\x,0) circle(1.6pt) node[below=1pt] {$v_{\v}$};
    }
    \node at (3,-1.05) {(\lab)};
  \end{scope}
}
\draw[->] (7.1,.75)--(9.7,.75);
\draw[->] (18.1,.75)--(20.7,.75);
\draw[decorate,decoration={brace,amplitude=3pt}] (0,1.67)--(6,1.67) node[midway,above=3pt] {$S$};
\draw[decorate,decoration={brace,amplitude=3pt}] (26,1.67)--(28,1.67) node[midway,above=3pt] {$C(S)$};
\end{tikzpicture}
\caption{Pruning with $b=2$. Deleting the neighbors of $v_1$ leaves
$v_2$ with two neighbors. Deleting these leaves $v_3$ with three
neighbors, and the procedure stops.}
\label{fig:sec3-prune}
\end{figure}

Start with $C=S$. While some $v\in[n]\setminus S$ satisfies
$1\le |N_C(v)|\le b$, delete $N_C(v)$ from $C$.
Every subset $D\subseteq S$ satisfying the condition in
Definition~\ref{def:prune} survives every step. Indeed, if $D\subseteq C$,
then $|N_D(v)|\le b$ forces $N_D(v)=\varnothing$.
At termination, $C$ itself satisfies the condition, since $S$ is
independent. Thus $C(S)$ exists and is independent of the order of
deletions. See Figure~\ref{fig:sec3-prune}.

\begin{lemma}\label{lem:prune}
Let $\mathcal E_{\mathrm{prune}}$ be the event that
$|C(S)|\ge 9k/10$ for every $k\in\W(n,p)$ and every $S\in\mathcal I_k$.
Then $\P(\mathcal E_{\mathrm{prune}}^c)=n^{-\omega(1)}$.
\end{lemma}

\begin{proof}
Fix $\varepsilon=1/10$ and, for each $k\in\W(n,p)$, set
$t_k=\lceil\varepsilon k/b\rceil$.
If $|C(S)|<(1-\varepsilon)k$ for some $S\in\mathcal I_k$,
the procedure must run for at least $t_k$ steps, since each step
deletes at most $b$ vertices.
Let $T\subseteq[n]\setminus S$ be the set of vertices chosen in the
first $t_k$ steps and $D\subseteq S$ the vertices deleted in these steps.
Once chosen, a vertex has no neighbors left in $C$ and cannot be chosen again.
Thus $|T|=t_k$, $|D|\le bt_k\le\varepsilon k+b\le 2\varepsilon k,$ and $E_G(T,S\setminus D)=\varnothing.$ 

For fixed disjoint $S,T$ of sizes $k,t_k$ and fixed $D\subseteq S$,
\[
    \P\bigl(e_G(S)=0,\,E_G(T,S\setminus D)=\varnothing\bigr)
    =q^{\binom k2+t_k(k-|D|)}.
\]
Since $t_k\ge\varepsilon k/b$ and $b=o(L)$, \eqref{eq:locationwindow} gives
\[
    \log\left(\frac{en}{t_k}q^{(1-2\varepsilon)k}\right)
    \le\log\frac{enb}{\varepsilon k}-(1-2\varepsilon)pk
    \le-\frac35L+O(\log L)\le-\frac L2.
\]
Taking a union bound over $k,S,D,T$ gives
\begin{align*}
    \P(\mathcal E_{\mathrm{prune}}^c)
    &\le\sum_{k\in\W(n,p)}\binom nk 2^k\binom{n-k}{t_k}
        q^{\binom k2+(1-2\varepsilon)kt_k}\\
    &\le\sum_{k\in\W(n,p)}\mu_k\,2^k e^{-t_kL/2}
    \le\sum_{k\in\W(n,p)}\exp\left(-\frac{\varepsilon kL}{4b}\right)
    =n^{-\omega(1)}.
\end{align*}
The last line uses~\eqref{eq:meanwindow}, $L/b\to\infty$ and
$k/\log n\to\infty$ uniformly for $k\in\W(n,p)$.
\end{proof}

To show that the core of $S$ lies in every member of its cluster,
we use the sparsity of small induced subgraphs.
\begin{lemma}\label{lem:dense}
Let $\mathcal E_{\mathrm{sparse}}$ be the event that, for each
integer $1\le r\le u$, every set of $2r$ vertices spans fewer
than $br$ edges. Then
$\P(\mathcal E_{\mathrm{sparse}}^c)=n^{-\omega(1)}$.
\end{lemma}

\begin{proof}
It suffices to consider integers $r$ with $br\le\binom{2r}{2}$,
so $r\ge (b+1)/2$. For each such $r\le u$, a union bound gives
\begin{align*}
    \P\left(\exists Q\in\binom{[n]}{2r}:e_G(Q)\ge br\right)
    &\le \binom n{2r}\binom{\binom{2r}2}{br}p^{br}\\
    &\le \left[\left(\frac{en}{2r}\right)^2
        \left(\frac{2erp}{b}\right)^b\right]^r\\
    &\le \exp\bigl\{r\bigl(2L-(b-2)\log(1/f_n)+O(b)\bigr)\bigr\}
    \le d^{-8r}.
\end{align*}
Here we used $rp\le f_n$, $b\log(1/f_n)\ge20L$ and
$b+\log(1/f_n)=o(L)$. Since $b\to\infty$ and $L\ge\delta_-\log n$,
\[
    \P(\mathcal E_{\mathrm{sparse}}^c)
    \le\sum_{r\ge\lceil(b+1)/2\rceil} d^{-8r}
    \le 2d^{-4b}=n^{-\omega(1)}. \qedhere
\]
\end{proof}

\begin{lemma}\label{lem:core}
Suppose that $\alpha(G)\in\W(n,p)$ and that
$\mathcal E_{\mathrm{gap}}$, $\mathcal E_{\mathrm{prune}}$
and $\mathcal E_{\mathrm{sparse}}$ hold.
For all sufficiently large $n$, any two members $S,T$ of the same
cluster satisfy $ C(S)=C(T)$, and
\[
|C(S)|\ge\tfrac9{10}\alpha(G)\ge L/p.
\]
\end{lemma}

\begin{proof}
On $\mathcal E_{\mathrm{prune}}$, every $S\in\M(G)$ satisfies
$|C(S)|\ge 9\alpha(G)/10\ge L/p$, where the last inequality
follows from~\eqref{eq:locationwindow}.

Now fix $S,T$ in the same cluster. We first show that
$C(S)\subseteq T$. Suppose to the contrary that $U=C(S)\setminus T$ is nonempty.
By Lemma~\ref{lem:clusters}, $1\le |U|\le |S\setminus T|<u$.
Replacing $N_T(U)$ by $U$ in $T$ leaves an independent set. Since $T$ is maximum,
$|N_T(U)|\ge |U|$.
Choose $V\subseteq N_T(U)$ with $|V|=|U|$.

Since $V\subseteq N_T(U)$ and $T$ is independent, we have
$\varnothing\ne N_U(v)=N_{C(S)}(v)$ for every $v\in V$.
By Definition~\ref{def:prune}, $|N_U(v)|\ge b+1$. Hence
\[
    e_G(U\cup V)=\sum_{v\in V}|N_U(v)|\ge (b+1)|U|,
\]
contradicting $\mathcal E_{\mathrm{sparse}}$ since
$|U\cup V|=2|U|$ and $1\le |U|<u$.

Thus $C(S)\subseteq T$. Since $C(S)$ satisfies the condition
in Definition~\ref{def:prune}, it is contained in the largest
such subset of $T$, namely $C(T)$. By symmetry, $C(S)=C(T)$.

\end{proof}

\subsection{The number of clusters}\label{sec:number}

We adjoin $t$ new vertices to the graph. If there are sufficiently
many clusters, a second moment argument shows that, with high
probability, some cluster representative forms an independent set
together with all $t$ new vertices. The independence number then
increases by $t$, forcing every maximum independent set of the
enlarged graph to contain all $t$ new vertices. We use
exchangeability to bound the probability of this inclusion.

For an integer $R\ge1$, let $\mathcal A_R$ be the family of graphs $H$
on $[n]$ for which $\alpha(H)\in\W(n,p)$, $\mathcal E_{\mathrm{gap}}$
holds and $\M(H)$ has at least $R$ clusters.

\begin{lemma}\label{lem:number}
For any fixed integer $t\ge1$, let $R=\lceil d^{4t}\rceil$.
Then, for all sufficiently large $n$,
\begin{equation}\label{eq:number}
    \P(G_{n,p}\in\mathcal A_R)\le\left(\frac{4L}{d}\right)^t.
\end{equation}
\end{lemma}

\begin{proof}
Let $G^+\sim G_{n+t,p}$, let $H$ be its subgraph induced by $[n]$,
and let $T_0=\{n+1,\ldots,n+t\}$ denote the set of new vertices.
Fix $H\in\mathcal A_R$ and choose $S_1,\ldots,S_R$
from distinct clusters of $\M(H)$. Let
\[
    X=\sum_{i=1}^R\ind_{\{E_{G^+}(S_i,T_0)=\varnothing\}}.
\]
Since $p\alpha(H)\sim2L$ by~\eqref{eq:locationwindow}
and $\log q\ge-p/q$,
\[
    \E[X\mid H]=Rq^{t\alpha(H)}
    \ge R\exp\left(-\frac{tp\alpha(H)}q\right)
    \ge Rd^{-3t}\ge d^t.
\]
For $i\ne j$, both $S_i$ and $S_j$ are counted by $X$ if and
only if all $t|S_i\cup S_j|$ possible edges between $T_0$ and
$S_i\cup S_j$ are absent (Figure~\ref{fig:sec3-extensions}).
Since $|S_i\cap S_j|<u$ by Lemma~\ref{lem:clusters},
\[
    \E[X^2\mid H]
    =\E[X\mid H]+\sum_{i\ne j}q^{t|S_i\cup S_j|}
    \le\E[X\mid H]+R^2q^{2t\alpha(H)-tu}.
\]
Consequently,
\[
    \frac{\E[X^2\mid H]}{\E[X\mid H]^2}
    \le d^{-t}+q^{-tu}
    \le d^{-t}+\exp(tf_n/q)=1+o(1)
\]
uniformly over $H\in\mathcal A_R$.

\begin{figure}[!htbp]
\centering
\begin{tikzpicture}[x=.41cm,y=.67cm,thick,every node/.style={font=\small}]
  \foreach \panel/\offset/\lab in {0/0/a,1/11/b,2/22/c}{
    \begin{scope}[xshift=\offset*0.41cm]
      \foreach \i in {0,...,6}{\fill[black!18] (\i,0) circle (1.6pt);}
      \foreach \x in {1.6,4.4}{
        \ifnum\panel=1\else
          \foreach \y in {0,1,2}{\draw[blue!72!black,dashed,line width=.5pt] (\x,1.7)--(\y,0);}
        \fi
        \ifnum\panel=0\else
          \foreach \y in {4,5,6}{\draw[orange!87!black,dashed,line width=.5pt] (\x,1.7)--(\y,0);}
        \fi
        \draw[violet,dashed,line width=.85pt] (\x,1.7)--(3,0);
        \fill (\x,1.7) circle (1.7pt);
      }
      \ifnum\panel=1\else
        \foreach \y in {0,1,2}{\fill[blue!72!black] (\y,0) circle (1.7pt);}
      \fi
      \ifnum\panel=0\else
        \foreach \y in {4,5,6}{\fill[orange!87!black] (\y,0) circle (1.7pt);}
      \fi
      \fill[violet] (3,0) circle (1.85pt);
      \node at (3,2.17) {$T_0$};
      \node at (3,-.48) {(\lab)};
    \end{scope}
  }
\end{tikzpicture}
\caption{Edges required to be absent between $T_0$ and
(a) $S_i$, (b) $S_j$, or (c) $S_i\cup S_j$. The $t|S_i\cap S_j|$
edges in purple are counted only once in (c).}
\label{fig:sec3-extensions}
\end{figure}
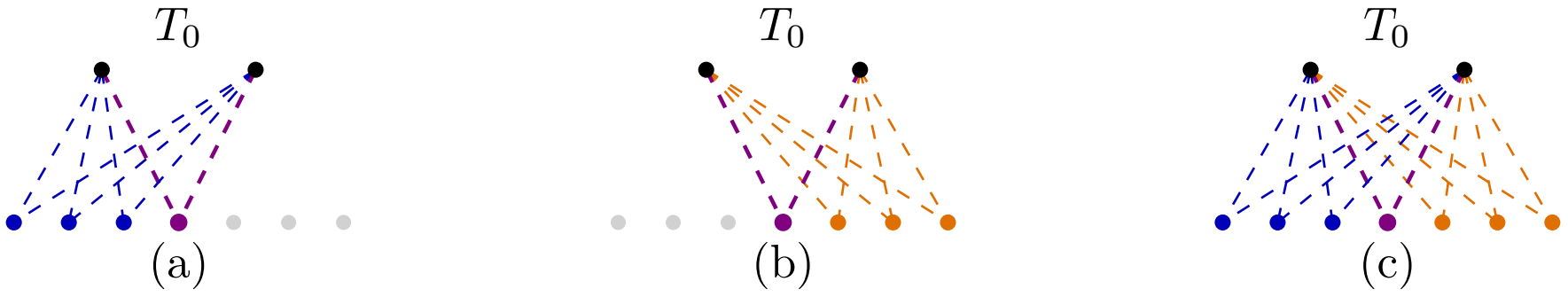

If $X>0$ and $T_0$ is independent, then $\alpha(G^+)=\alpha(H)+t$.
The edges inside $T_0$ are independent of $X$ given $H$, so
Cauchy--Schwarz gives
\[
    \P\bigl(\alpha(G^+)=\alpha(H)+t\mid H\bigr)
    \ge q^{\binom t2}
        \frac{\E[X\mid H]^2}{\E[X^2\mid H]}=1-o(1).
\]
The equality $\alpha(G^+)=\alpha(H)+t$ forces every maximum
independent set of $G^+$ to contain $T_0$, since at most
$\alpha(H)$ of its vertices can lie in $[n]$.
Moreover, for $H\in\mathcal A_R$, \eqref{eq:locationwindow} gives
$\alpha(G^+)\le\alpha(H)+t\le 3L/p$.

For any graph with independence number at most $3L/p$, at most
$\binom{\lfloor3L/p\rfloor}{t}$ different $t$-sets are contained in
every maximum independent set. Averaging over $H$ and using
exchangeability of the $n+t$ vertices of $G^+$, we obtain
\begin{align*}
    (1-o(1))\P(H\in\mathcal A_R)
    &\le\P\left(T_0\subseteq\bigcap_{S\in\M(G^+)}S,\,
                 \alpha(G^+)\le3L/p\right)\\
    &\le\frac{\binom{\lfloor3L/p\rfloor}{t}}{\binom{n+t}{t}}
      \le\left(\frac{3L}{d}\right)^t.
\end{align*}
Since $H\sim G_{n,p}$ and $t$ is fixed, the last inequality
implies~\eqref{eq:number} for all sufficiently large $n$.
\end{proof}

\begin{proof}[Proof of Proposition~\ref{prop:cover}]
Fix an integer $t\ge1$ with $\delta_-t>A$ and take $R=\lceil d^{4t}\rceil$.
By Lemma~\ref{lem:number},
\[
    \P(G_{n,p}\in\mathcal A_R)
    \le (4L/d)^t
    \le (4\delta_+\log n)^t n^{-\delta_-t}
    =o(n^{-A}).
\]
Combining this with Lemmas~\ref{lem:window}, \ref{lem:gap},
\ref{lem:prune} and~\ref{lem:dense}, we see that, with probability
$1-o(n^{-A})$, the hypotheses of Lemma~\ref{lem:core} hold and
there are fewer than $R$ clusters.
Take one core $C_j$ from each cluster. By Lemma~\ref{lem:core},
$C_j$ has size at least $L/p$ and is contained in every member of
that cluster. Since the number of clusters is less than $d^{4t}\le n^{4t}$,
\eqref{eq:cover} and~\eqref{eq:size} hold with $B=4t$.
\end{proof}

\subsection{Proof of Theorem~\ref{thm:main}}\label{subsec:process}

Let $N=\binom n2$ and let $(H_m)_{m=0}^N$ be the random graph process
obtained by adding the edges of $K_n$ in a uniformly random order.
Conditional on $H_m$, the next $h$ edges form a uniformly random
$h$-subset of its nonedges.

\begin{lemma}\label{lem:add}
Suppose $\M(H_m)$ admits a cover $C_1,\ldots,C_r$ with
$|C_j|\ge s\ge2$ for all $j\in[r]$.
For every integer $1\le h\le N-m$,
\[
    \P\bigl(\alpha(H_{m+h})=\alpha(H_m)\mid H_m\bigr)
    \le r\exp\left(-\frac{hs^2}{4(N-m)}\right).
\]
\end{lemma}

\begin{proof}
If $\alpha(H_{m+h})=\alpha(H_m)$, some member of $\M(H_m)$
remains independent in $H_{m+h}$. By~\eqref{eq:cover}, so does
some $C_j$. Each $C_j$ contains $\ell_j=\binom{|C_j|}2\ge s^2/4$
nonedges of $H_m$. A union bound gives
\begin{align*}
    \P\bigl(\alpha(H_{m+h})=\alpha(H_m)\mid H_m\bigr)
    &\le\sum_{j=1}^r\frac{\binom{N-m-\ell_j}{h}}{\binom{N-m}{h}}\\
    &\le\sum_{j=1}^r\left(1-\frac{\ell_j}{N-m}\right)^h
    \le r\exp\left(-\frac{hs^2}{4(N-m)}\right). \qedhere
\end{align*}
\end{proof}

\begin{proof}[Proof of Theorem~\ref{thm:main}]
Let $p=n^{-1+\delta}$ with $0<\delta<1/3$ fixed.
Choose $0<\delta_-<\delta<\delta_+<1/2$ depending only on $\delta$
and take $B$ from Proposition~\ref{prop:cover} with $A=1$.
Set
\[
    h=\left\lceil\frac{2(B+1)d^2\log n}{L^2}\right\rceil.
\]
Independently of the process, draw $M\sim\Bin(N,p)$, so that
$H_M\sim G_{n,p}$. By Proposition~\ref{prop:cover}, with probability
$1-O(n^{-1})$ the family $\M(H_M)$ admits a cover by at most $n^B$
sets of size at least $L/p$.

Conditional on $M$ and $H_M$, the remaining edges are uniformly ordered.
Whenever such a cover exists and $M\le N-h$, Lemma~\ref{lem:add} gives
\[
    \P\bigl(\alpha(H_{M+h})=\alpha(H_M)\mid M,H_M\bigr)
    \le n^B\exp\left(-\frac{hL^2}{4p^2(N-M)}\right)
    \le n^B\exp\left(-\frac{hL^2}{2d^2}\right)\le n^{-1}.
\]
Averaging over $M$ and $H_M$ yields
\begin{equation}\label{eq:plateau}
    \P\bigl(M\le N-h,\,\alpha(H_{M+h})=\alpha(H_M)\bigr)
    =O(n^{-1}).
\end{equation}

Fix $k\in\Z$. Since $\alpha(H_m)$ is nonincreasing in $m$, the set
$I_k=\{0\le m\le N:\alpha(H_m)=k\}$ is an integer interval,
possibly empty. Let $J_k$ consist of the last $\min\{h,|I_k|\}$
elements of $I_k$. If $M\in I_k\setminus J_k$, then $M+h\in I_k$
(Figure~\ref{fig:sec3-plateau}). Thus~\eqref{eq:plateau} gives
\begin{align*}
    \P\bigl(\alpha(G_{n,p})=k\bigr)
    &=\P(M\in I_k)\\
    &\le\P(M\in J_k)+O(n^{-1})\\
    &\le h\sup_m\P(M=m)+O(n^{-1}),
\end{align*}
where the last inequality uses the independence of $M$ and $J_k$.

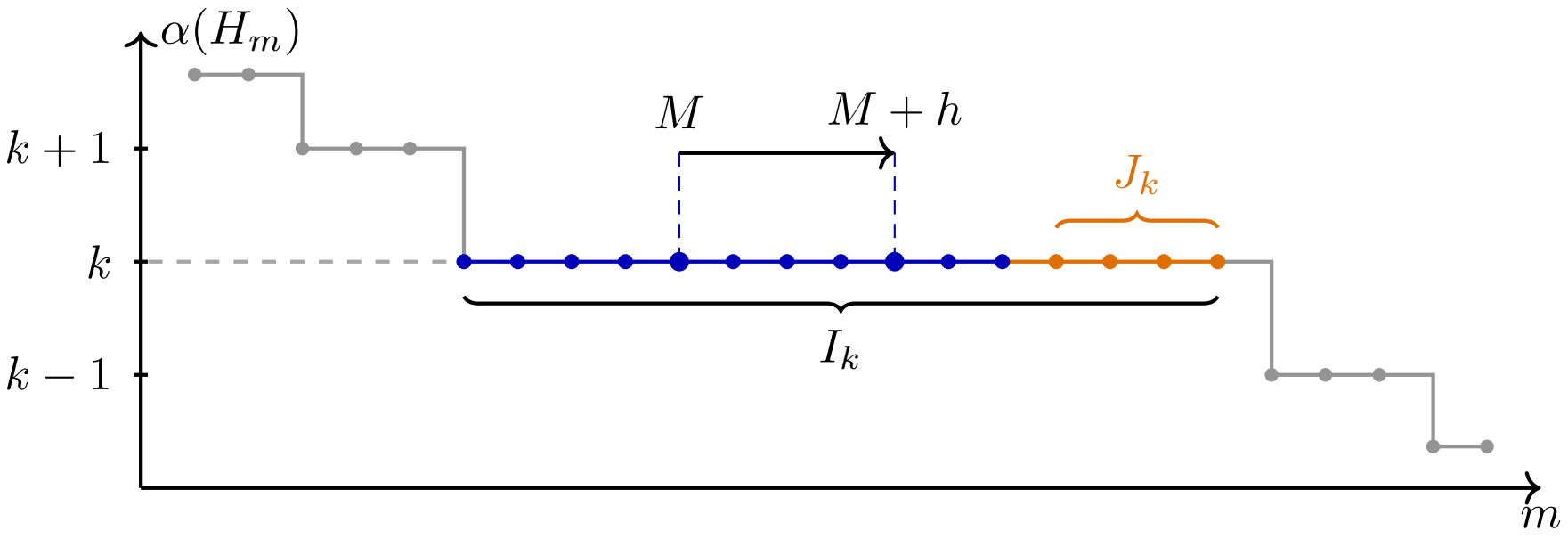
\begin{figure}[!htbp]
\centering
\begin{tikzpicture}[x=.40cm,y=.56cm,thick,every node/.style={font=\small}]
    \draw[->] (-1,0)--(25,0) node[below] {$m$};
    \draw[->] (-1,0)--(-1,6.05) node[right] {$\alpha(H_m)$};
    \foreach \y/\txt in {1.5/k-1,3/k,4.5/k+1}{
      \draw (-1.13,\y)--(-.87,\y);
      \node[left=2pt] at (-1,\y) {$\txt$};
    }
    \draw[black!35,dashed] (-.86,3)--(5,3);
    \draw[black!42] (0,5.48)-|(2,4.5)--(4,4.5)-|(5,3);
    \draw[black!42] (19,3)-|(20,1.5)--(22,1.5)-|(23,.55)--(24,.55);
    \foreach \a/\b in {0/5.48,1/5.48,2/4.5,3/4.5,4/4.5,20/1.5,21/1.5,22/1.5,23/.55,24/.55}
        \fill[black!42] (\a,\b) circle (1.45pt);
    \draw[blue!72!black] (5,3)--(15,3);
    \draw[orange!87!black] (15,3)--(19,3);
    \foreach \i in {5,...,15}\fill[blue!72!black] (\i,3) circle (1.6pt);
    \foreach \i in {16,...,19}\fill[orange!87!black] (\i,3) circle (1.6pt);
    \foreach \i/\t in {9/M,13/M+h}{
        \draw[blue!72!black,densely dashed,thin] (\i,3)--(\i,4.45);
        \fill[blue!72!black] (\i,3) circle (2.05pt);
        \node[above=1pt] at (\i,4.45) {$\t$};
    }
    \draw[->] (9,4.44)--(13,4.44);
    \draw[orange!87!black,decorate,decoration={brace,amplitude=3pt}]
        (16,3.45)--(19,3.45) node[midway,above=3pt] {$J_k$};
    \draw[decorate,decoration={brace,amplitude=3pt,mirror}]
        (5,2.54)--(19,2.54) node[midway,below=3pt] {$I_k$};
\end{tikzpicture}
\caption{The interval $I_k$ for which $\alpha(H_m)=k$.
The last $h$ points form $J_k$ (orange, $h=4$).
If $M\in I_k\setminus J_k$, then $\alpha(H_{M+h})=\alpha(H_M)=k$.}
\label{fig:sec3-plateau}
\end{figure}

By Stirling's formula,
$\sup_m\P(M=m)=O((Np(1-p))^{-1/2})=O(1/(n\sqrt p))$.
Since $L=\delta\log n$ and $d^2/\log n\to\infty$,
we have $h=O_\delta(d^2/\log n)$. It follows that
\[
    \sup_{k\in\Z}\P\bigl(\alpha(G_{n,p})=k\bigr)
    =O_\delta\left(\frac{d^2}{n\sqrt p\log n}+\frac1n\right)
    =O_\delta\left(\frac{np^{3/2}}{\log n}\right).
    \qedhere
\]
\end{proof}

\section{Proofs of the recovery results}\label{sec:recovery}

\subsection{The quantile and the number of independent sets}
\label{sec:null}

In this subsection and the next, we allow $d=n^{\delta+o(1)}$ for
fixed $0<\delta<1/3$ and consider $k$ with
$|k-k_0|=O(nq^{k_0})$.
For any $U\subseteq[n]$, let $\mathcal Z(U)=\{v\notin U:|N_U(v)|=0\},$ $\mathcal D(U)=\{v\notin U:|N_U(v)|=1\},$ and write $Z(U)=|\mathcal Z(U)|$ and $D(U)=|\mathcal D(U)|$.

For a fixed $k$-set $S$, write $\P_S^{(0)}=\P(\,\cdot\mid S\in\mathcal I_k)$
for the graph law conditional on planting $S$. The edges between $S$
and $[n]\setminus S$ are independent of $\{S\in\mathcal I_k\}$. Hence under
both $\P$ and $\P_S^{(0)}$, $Z(S)\sim\Bin(n-k,q^k)$ and
$D(S)\sim\Bin(n-k,kpq^{k-1})$.
Since $|k-k_0|=O(nq^{k_0})$, applying~\eqref{eq:cutoff-size}
at $k_0$ gives $p|k-k_0|=O(L^2/d)=o(1)$.
Hence $kp=2(L-\log L+1-\log 2)+o(1)$ by
Lemma~\ref{lem:cutoff-estimates}.
For the planted set $S$, \eqref{eq:means} and
\eqref{eq:cutoff-size} give
\begin{equation}\label{eq:local-means}
    \E_*Z(S)\sim nq^{k_0}\sim\frac{4nL^2}{e^2d^2},
    \qquad
    \E_*D(S)=\frac{kp}{q}\E_*Z(S)\sim 2L\E_*Z(S).
\end{equation}
Since $|k-k_0|=O(\E_*Z(S))$, \eqref{eq:log-mean} yields
\[
    \log\mu_k=(k_0-k)L+o(\E_*D(S))=O(\E_*D(S)).
\]

\subsubsection{Single-vertex switches}

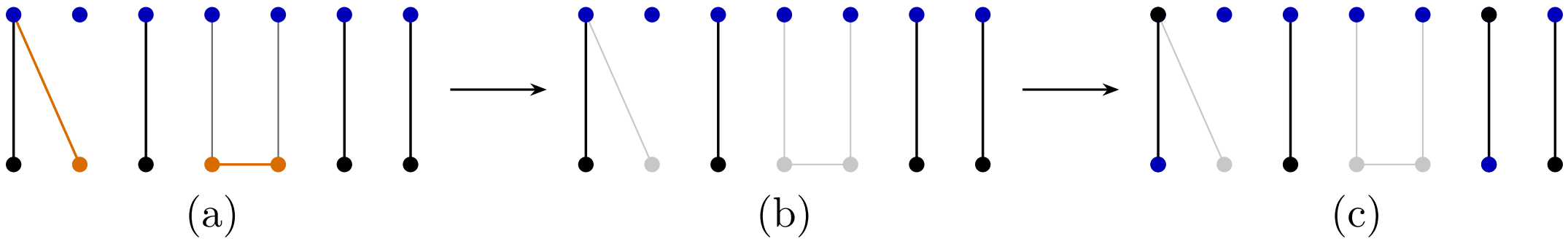
\begin{figure}[H]
\centering
\begin{tikzpicture}[x=.60cm,y=1.36cm,
  member/.style={blue!72!black},removed/.style={orange!85!black},
  faded/.style={black!22},link/.style={line width=.65pt}]
  \foreach \panel/\name in {0/a,1/b,2/c}{
    \begin{scope}[shift={({8.65*\panel},0)}]
      \foreach \x in {0,2,5,6}{\draw[link] (\x,1)--(\x,0);}
      \ifnum\panel=0
        \draw[link,removed] (0,1)--(1,0) (3,0)--(4,0);
        \foreach \x in {3,4}{\draw[black!60] (\x,1)--(\x,0);}
        \foreach \x in {1,3,4}{\fill[removed] (\x,0) circle (2pt);}
      \else
        \draw[faded] (0,1)--(1,0) (3,1)--(3,0)--(4,0)--(4,1);
        \foreach \x in {1,3,4}{\fill[faded] (\x,0) circle (2pt);}
      \fi
      \foreach \x in {0,...,6}{\fill[member] (\x,1) circle (2pt);}
      \foreach \x in {0,2,5,6}{\fill (\x,0) circle (2pt);}
      \ifnum\panel=2
        \foreach \x in {0,5}{
          \fill (\x,1) circle (2pt);
          \fill[member] (\x,0) circle (2pt);
        }
      \fi
      \node[below=4pt] at (3,0) {(\name)};
    \end{scope}
  }
  \foreach \x in {7.33,15.98}{
    \draw[-{Stealth[length=4.3pt]},line width=.6pt] (\x-.73,.5)--(\x+.73,.5);
  }
\end{tikzpicture}
\caption{Constructing compatible switches. Blue vertices form the
current independent set. (a) Two vertices outside $S$ share a
neighbor in $S$, and two others are adjacent. (b) Discarding the
orange vertices leaves four compatible switches. (c) Performing two
of them gives a new independent set.}
\label{fig:switches}
\end{figure}

For $S\in\mathcal I_k$, a \emph{switch} replaces the unique neighbor of $v\in\mathcal D(S)$
by $v$. For $A\subseteq\mathcal D(S)$, we set $S_A=(S\setminus N_S(A))\cup A$.
The family obtained by simultaneous switches is
\[
 \mathcal C(S)=\{S_A:A\subseteq\mathcal D(S),\ |N_S(A)|=|A|,\ e_G(A)=0\}
 \subseteq\mathcal I_k.
\]
Figure~\ref{fig:switches} illustrates the two conditions on $A$.

\begin{lemma}\label{lem:switch}
Let $\varepsilon_n=(\log L)^{-1/2}$ and let $\mathcal S$
be the event that every $S\in\mathcal I_k$ satisfies
\begin{gather}
    |\mathcal C(S)|
    \ge 2^{D(S)-3\varepsilon_n\E_*D(S)},
    \label{switch:number}\\
    \max_{S'\in\mathcal C(S)}|D(S')-D(S)|
    \le 3\varepsilon_n\E_*D(S).
    \label{switch:variation}
\end{gather}
Then $\P(\mathcal S)=1-o(1)$.
\end{lemma}

\begin{proof}
Fix $S\in\binom{[n]}k$ and choose $C>1$ such that
\[
    I(C)>1+\limsup_{n\to\infty}
    \frac{\log\mu_k}{\E_*D(S)},
\]
where $I(x)=1-x+x\log x$ for $x>0$ and $I(0)=1$.
By Chernoff's inequality and~\eqref{eq:local-means},
\begin{equation}\label{eq:tail-probabilities}
\begin{aligned}
    \P_S^{(0)}\bigl(D(S)>C\E_*D(S)\bigr)
    &\le e^{-I(C)\E_*D(S)},\\
    \P_S^{(0)}\bigl(Z(S)>\varepsilon_n\E_*D(S)\bigr)
    &\le \left(\frac{e\E_*Z(S)}{\varepsilon_n\E_*D(S)}
        \right)^{\varepsilon_n\E_*D(S)}
    =e^{-\omega(\E_*D(S))}.
\end{aligned}
\end{equation}

List the vertices of $\mathcal D(S)$ in increasing order
as $u_1,\ldots,u_{D(S)}$. Let $\nu_i$ be the unique neighbor
of $u_i$ in $S$. Under $\P_S^{(0)}$, conditional on
$\mathcal D(S)$, the $\nu_i$ are independent and uniform on $S$.
Thus
\begin{gather*}
    D(S)-|N_S(\mathcal D(S))|
    =\sum_{i=1}^{D(S)}
        \ind_{\{\nu_i\in\{\nu_1,\ldots,\nu_{i-1}\}\}},\\
    \P_S^{(0)}\bigl(\exists j<i:\nu_i=\nu_j
        \mid\mathcal D(S),\nu_1,\ldots,\nu_{i-1}\bigr)
    \le\frac{i-1}{k}.
\end{gather*}
On $D(S)\le C\E_*D(S)<k$, for every $r>0$,

\begin{equation}\label{eq:repeated-neighbors}
    \P_S^{(0)}\bigl(
        D(S)-|N_S(\mathcal D(S))|\ge r
        \mid\mathcal D(S)
    \bigr)
    \le\P\bigl(\Bin(D(S),D(S)/k)\ge r\bigr),
\end{equation}
and \[e_G(\mathcal D(S))\mid\mathcal D(S)
    \sim\Bin\left(\binom{D(S)}2,p\right).\]
Since $\E_*D(S)/k+p\E_*D(S)=O(L^3/d)$
by~\eqref{eq:local-means}, the binomial tail bounds give
\begin{equation}\label{eq:switch-conflict}
\begin{aligned}
    &\P_S^{(0)}\Bigl(
        \max\{D(S)-|N_S(\mathcal D(S))|,e_G(\mathcal D(S))\}
        >\varepsilon_n\E_*D(S),\,
        D(S)\le C\E_*D(S)\Bigr)\\
    &\qquad\le
    2\left(
        \frac{eC^2(\E_*D(S)/k+p\E_*D(S))}
             {\varepsilon_n}
    \right)^{\varepsilon_n\E_*D(S)}
    =e^{-\omega(\E_*D(S))}.
\end{aligned}
\end{equation}

Define
\[
    \mathcal E_S
    =\{v\notin S:|N_S(v)|\ge2,\ 
      |N_{S\setminus N_S(\mathcal D(S))}(v)|\le1\}.
\]
Let $\mathcal H_S=\sigma(\mathcal Z(S),\mathcal D(S),
\nu_1,\ldots,\nu_{D(S)})$.
Conditional on $\mathcal H_S$, the sets $N_S(v)$ for
$v\notin S\cup\mathcal Z(S)\cup\mathcal D(S)$ are independent,
each distributed as a Bernoulli $p$ subset of $S$ conditioned
to have size at least two.
Every $v\in\mathcal E_S$ has at least one neighbor
in $N_S(\mathcal D(S))$.
Hence, on $D(S)\le C\E_*D(S)$,
\begin{align*}
    \P_S^{(0)}(v\in\mathcal E_S\mid\mathcal H_S)
    &\le
    \frac{\P\bigl(\Bin(k-|N_S(\mathcal D(S))|,p)\le1\bigr)
          (1-q^{|N_S(\mathcal D(S))|})}
         {\P(\Bin(k,p)\ge2)}\\
    &\le C_1q^k(1+kp)p|N_S(\mathcal D(S))|
    \le C_2\frac{\E_*D(S)}{n}p\E_*D(S).
\end{align*}
Applying a binomial tail bound conditional on $\mathcal H_S$
and then averaging gives
\begin{equation}\label{eq:switch-exception}
\begin{aligned}
    &\P_S^{(0)}\bigl(
        |\mathcal E_S|>\varepsilon_n\E_*D(S),\,
        D(S)\le C\E_*D(S)\bigr)\\
    &\qquad\le
    \left(\frac{eC_2p\E_*D(S)}{\varepsilon_n}
    \right)^{\varepsilon_n\E_*D(S)}
    =e^{-\omega(\E_*D(S))}.
\end{aligned}
\end{equation}

For each $u\in N_S(\mathcal D(S))$, retain one vertex of
$\mathcal D(S)$ adjacent to $u$.
From the retained vertices, remove all endpoints of edges
in $G[\mathcal D(S)]$.
The resulting set $\mathcal D^*$ satisfies
\[
    |\mathcal D^*|\ge |N_S(\mathcal D(S))|-2e_G(\mathcal D(S)).
\]
For every $A\subseteq\mathcal D^*$, we have
$S_A\in\mathcal C(S)$ and $S_A\setminus S=A$.

Now consider any $S_A\in\mathcal C(S)$, where $A$ need not
be contained in $\mathcal D^*$.
The vertices of $A$ have distinct neighbors in $S$, and no
vertex of $\mathcal D^*$ has a neighbor in $\mathcal D(S)$.
Hence $|N_{S_A}(u)|=1$ for every $u\in N_S(A)$, and
$N_{S_A}(v)=N_S(v)$ for every $v\in\mathcal D^*$ satisfying
$N_S(v)\cap N_S(A)=\varnothing$.
Since $S\setminus N_S(\mathcal D(S))\subseteq S_A$,
every vertex outside $S$ with at least two neighbors in $S$
and exactly one in $S_A$ belongs to $\mathcal E_S$.
It follows that
\begin{align*}
    D(S_A)
    &\ge |N_S(A)|+|N_S(\mathcal D^*)\setminus N_S(A)|
    \ge |\mathcal D^*|,\\
    D(S_A)
    &\le |N_S(A)|+|\mathcal D(S)\setminus A|
        +Z(S)+|\mathcal E_S|
    =D(S)+Z(S)+|\mathcal E_S|.
\end{align*}

If $D(S)-|N_S(\mathcal D(S))|$ and $e_G(\mathcal D(S))$
are both at most $\varepsilon_n\E_*D(S)$, then
$|\mathcal D^*|\ge D(S)-3\varepsilon_n\E_*D(S)$.
Since $|\mathcal C(S)|\ge2^{|\mathcal D^*|}$,
we obtain~\eqref{switch:number}.
If, in addition, $Z(S)+|\mathcal E_S|\le2\varepsilon_n\E_*D(S)$,
then for every $S_A\in\mathcal C(S)$,
\[
    D(S)-3\varepsilon_n\E_*D(S)
    \le D(S_A)
    \le D(S)+2\varepsilon_n\E_*D(S),
\]
which implies~\eqref{switch:variation}.

By~\eqref{eq:tail-probabilities}, \eqref{eq:switch-conflict}
and~\eqref{eq:switch-exception}, a union bound over the
$\binom nk$ choices of $S$ gives
\[
    \P(\mathcal S^c)
    \le \mu_k\bigl(e^{-I(C)\E_*D(S)}
        +e^{-\omega(\E_*D(S))}\bigr)=o(1),
\]
where the last equality follows from the choice of $C$.
\end{proof}

\begin{lemma}\label{lem:nullcount}
\leavevmode
\begin{enumerate}
\item[(1)] If $\log\mu_k\le(1/2-\eta)\E_*D(S)$ for some fixed
$\eta>0$, then $\P(\alpha(G)\ge k)\to0$.

\item[(2)] Suppose that $\log\mu_k=(1/2+o(1))\E_*D(S)$. Let $\mathcal E$ denote the
event that
\begin{equation}\label{eq:null-switch-count}
    D(S)=(1/2+o(1))\E_*D(S),
\end{equation}
uniformly over $S\in\mathcal I_k,$ and either $X_k=0$ or
\begin{equation}\label{eq:log-Xk-asymptotic}
    \log X_k=\left(\frac{\log 2}{2}+o(1)\right)\E_*D(S).
\end{equation}
Then \(\P(\mathcal{E})=1-o(1)\).
\end{enumerate}
\end{lemma}

\begin{proof}
To compensate for the number of sets obtainable by simultaneous
switches, we give each $S\in\mathcal I_k$ weight $2^{-D(S)}$.
For $\mathcal B\subseteq\mathcal I_k$, write
$\Xi(\mathcal B)=\sum_{S\in\mathcal B}2^{-D(S)}$.
Since $D(S)\sim\Bin(n-k,kpq^{k-1})$ under $\P_S^{(0)}$,
\begin{equation}\label{eq:weightmean}
    \E\Xi(\mathcal I_k)
    =\mu_k(1-kpq^{k-1}/2)^{n-k}
    =\mu_k\exp\left\{-\tfrac12\E_*D(S)+o(\E_*D(S))\right\}.
\end{equation}
On the event $\mathcal S$ of Lemma~\ref{lem:switch},
\eqref{switch:number} and~\eqref{switch:variation} give,
for every $S\in\mathcal I_k$,
\begin{equation}\label{eq:weightlower}
    \Xi(\mathcal C(S))
    \ge 2^{D(S)-o(\E_*D(S))}2^{-D(S)-o(\E_*D(S))}
    =e^{-o(\E_*D(S))}.
\end{equation}
On $\mathcal S\cap\{X_k>0\}$, the same lower bound holds for
$\Xi(\mathcal I_k)$. If $\log\mu_k\le(1/2-\eta)\E_*D(S)$,
Markov's inequality and~\eqref{eq:weightmean} therefore give
\begin{align*}
    \P(\alpha(G)\ge k)=\P(X_k>0)
    &\le \P(\mathcal S^c)
       +e^{o(\E_*D(S))}\E\Xi(\mathcal I_k)\\
    &\le o(1)+e^{-\eta\E_*D(S)+o(\E_*D(S))}=o(1).
\end{align*}

Suppose now that $\log\mu_k=(1/2+o(1))\E_*D(S)$.
For fixed $\varepsilon>0$, let
\[
    \mathcal B_\varepsilon
    =\bigl\{S\in\mathcal I_k:
      |D(S)-\tfrac12\E_*D(S)|>\varepsilon\E_*D(S)\bigr\}.
\]
For a fixed $k$-set $S$ and $0\le j\le n-k$,
\[
    \frac{2^{-j}\P_S^{(0)}(D(S)=j)}
         {(1-kpq^{k-1}/2)^{n-k}}
    =\P\left(\Bin\left(n-k,\frac{kpq^{k-1}}{2-kpq^{k-1}}\right)=j\right).
\]
Since $kpq^{k-1}=o(1)$,
\[
    \E\left[\Bin\left(n-k,\frac{kpq^{k-1}}{2-kpq^{k-1}}\right)\right]
    =\frac{(n-k)kpq^{k-1}}{2-kpq^{k-1}}
    =\frac{\E_*D(S)}{2-kpq^{k-1}}
    \sim\frac12\E_*D(S).
\]
By Chernoff's inequality and~\eqref{eq:weightmean}, for some
$c_\varepsilon>0$,
\[
    \E\Xi(\mathcal B_\varepsilon)
    \le e^{-c_\varepsilon\E_*D(S)}\E\Xi(\mathcal I_k)
    =e^{-c_\varepsilon\E_*D(S)+o(\E_*D(S))}.
\]

Now suppose that $\mathcal S$ holds and $n$ is large enough
that $3\varepsilon_n\le\varepsilon$.
If $S\in\mathcal B_{2\varepsilon}$, then
$\mathcal C(S)\subseteq\mathcal B_\varepsilon$
by~\eqref{switch:variation}. Hence~\eqref{eq:weightlower} gives
$\Xi(\mathcal B_\varepsilon)\ge e^{-o(\E_*D(S))}$ whenever
$\mathcal B_{2\varepsilon}\ne\varnothing$.
It follows that
\[
    \P(\mathcal B_{2\varepsilon}\ne\varnothing)
    \le \P(\mathcal S^c)
       +e^{o(\E_*D(S))}\E\Xi(\mathcal B_\varepsilon)=o(1).
\]
Since $\varepsilon>0$ was arbitrary, we obtain~\eqref{eq:null-switch-count}.

Another application of Markov's inequality gives
\[
    \P\bigl(\Xi(\mathcal I_k)>e^{\varepsilon\E_*D(S)}\bigr)
    \le e^{-\varepsilon\E_*D(S)}\E\Xi(\mathcal I_k)=o(1).
\]
When $\mathcal B_{2\varepsilon}=\varnothing$, each
$S\in\mathcal I_k$ contributes at least
$2^{-(1/2+2\varepsilon)\E_*D(S)}$ to $\Xi(\mathcal I_k)$.
These bounds and~\eqref{switch:number} imply that, with high
probability, either $X_k=0$ or every $S\in\mathcal I_k$ satisfies
\begin{align*}
    2^{(1/2-2\varepsilon)\E_*D(S)-o(\E_*D(S))}
    &\le |\mathcal C(S)|\le X_k\\
    &\le 2^{(1/2+2\varepsilon)\E_*D(S)}\Xi(\mathcal I_k)\\
    &\le 2^{(1/2+2\varepsilon)\E_*D(S)}
         e^{\varepsilon\E_*D(S)}.
\end{align*}
Taking logarithms and letting $\varepsilon\downarrow0$
proves \eqref{eq:log-Xk-asymptotic}.
\end{proof}

\subsubsection{A weighted second moment}

Lemma~\ref{lem:nullcount}(1) gives an upper bound on $\alpha(G)$.
To locate $m_\tau$, we derive a matching lower bound using
a weighted second moment argument.

 Recall that $N=\binom n2$. For a fixed $k$-set $S$, we
force $S$ to be independent and include each remaining
edge independently with probability $ p'=\frac{Np}{N-\binom k2},$ so that the expected number of edges remains $Np$. The density  relative to $\P$ is
\[
 L_S=\frac{\ind_{\{S\in\mathcal I_k\}}}{q^{\binom k2}}
       (1+\theta)^{e_G([n])}
       (1-p\theta/q)^{N-\binom k2-e_G([n])},
\]
where $\theta=p'/p-1=\binom k2/(N-\binom k2)$. By symmetry, $\E(L_S L_T)$ depends on $S$ and $T$ only
through $i=|S\cap T|$. Denote $\E(L_S L_T)$ by $W_i$.
Multiplying the contributions of individual edges and using
$\log(1+x)\le x$, we obtain
\begin{align}
 \E(L_S L_T)
 &=q^{-\binom i2}
   (1-p\theta/q)^{2(\binom k2-\binom i2)}
   (1+p\theta^2/q)^{N-2\binom k2+\binom i2}\notag\\
 &\le\exp\left\{\frac pq(1+\theta)^2
          \left(\binom i2-\frac{\binom k2^2}{N}\right)\right\}.
 \label{eq:density}
\end{align}
In particular, $W_i\le q^{-\binom i2}\exp\{O(pk^4/n^2)\}$.
Under $d\mathbb Q_{S,T}=(L_SL_T/W_i)\,d\P$, both $S$ and $T$ are independent
sets and all remaining edges are independent with probability
\begin{equation}\label{eq:pairedprob}
  p''=\frac{(p')^2}{p(1+p\theta^2/q)}
       =p\big(1+O(k^2/n^2)\big).
\end{equation}

\begin{lemma}\label{lem:overlapsums}
With $P_i$ as in~\eqref{eq:pair-count}, we have
\begin{align}
    \sum_{i\le1/p}P_iW_i
    &\le \exp\{o(k^3/n^2)\},
    \label{eq:weighted-sum}\\
    \sum_{i\le k/2}P_iq^{-\binom i2}
    &\le \exp\{O(1+pk^4/n^2)\},
    \label{eq:sums}\\
    \sum_{1/p\le i\le k-1/p}P_iq^{-\binom i2}
    &\le \exp\{-\Omega(k)\}.
    \label{eq:middle}
\end{align}
\end{lemma}

\begin{proof}
For $z\ge0$, counting subsets of the intersection of two
independently chosen uniform $k$-sets gives
\[
    \sum_iP_i(1+z)^i
    =\sum_{j=0}^k\binom kj\frac{\binom kj}{\binom nj}z^j
    \le\left(1+\frac{kz}{n}\right)^k
    \le e^{k^2z/n}.
\]
For $b\ge k^2/n$, taking $z=bn/k^2-1$ yields
\begin{equation}\label{eq:overlap-tail}
    \sum_{i\ge b}P_i
    \le\exp\left\{-\frac{k^2}{n}
        I\left(\frac{bn}{k^2}\right)\right\}.
\end{equation}

Since $pk^2L^4/n=O(L^6/d)=o(1)$ and
$I(1+L^{-2})\sim1/(2L^4)$, \eqref{eq:overlap-tail}
and~\eqref{eq:density} give
\begin{align*}
    \max_{i\le(1+L^{-2})k^2/n}\log W_i
    &\le O\left(\frac{pk^4}{n^2}
        \left(L^{-2}+\frac1k\right)\right)
    =o(k^3/n^2),\\
    \sum_{(1+L^{-2})k^2/n<i\le10k^2/n}P_iW_i
    &\le\exp\left\{O\left(\frac{pk^4}{n^2}\right)
        -\Omega\left(\frac{k^2}{nL^4}\right)\right\}
    =o(1),\\
    \sum_{i\le10k^2/n}P_iq^{-\binom i2}
    &\le\exp\{O(pk^4/n^2)\}.
\end{align*}
For $10k^2/n\le i\le1/p$, using
$I(x)\ge(\log 10-1)x$ for $x\ge10$ and
$-\log q\le p/q$, we obtain
\[
    P_i\max\{W_i,q^{-\binom i2}\}
    \le\exp\left\{-(\log 10-1)i+\frac{i}{2q}
        +O(pk^4/n^2)\right\}
    =e^{-\Omega(i)}.
\]
Splitting the sum in~\eqref{eq:weighted-sum} at
$(1+L^{-2})k^2/n$ and $10k^2/n$, we obtain
\[
    \sum_{i\le1/p}P_iW_i
    \le e^{o(k^3/n^2)}+o(1)
        +\sum_{i>10k^2/n}e^{-\Omega(i)}
    =e^{o(k^3/n^2)}.
\]

Finally, Lemma~\ref{lem:pair-bounds} with $u=1/p$ gives
\[
    \sum_{1/p\le i\le k-1/p}P_iq^{-\binom i2}
    \le(k+1)\max\{1,\mu_k^{-1}\}e^{-L/(3p)}
    =e^{-\Omega(k)},
\]
since $|\log\mu_k|=O(\E_*D(S))=o(k)$ and $L/p\sim k/2$.
This proves~\eqref{eq:middle}. Splitting the sum at $10k^2/n$ and $1/p$
and applying the preceding bounds gives~\eqref{eq:sums}.
\end{proof}

For $0<t\le1$, let $f_t(0)=0$, $f_t(1)=t$ and $f_t(j)=1$ for $j\ge2$.
For integers $r\ge1$ and $0<x<1$, define
\[
    F_t(r,x):=\E f_t(\Bin(r,x))=1-(1-x)^r-(1-t)rx(1-x)^{r-1}.
\]

\begin{lemma}\label{lem:products}
Fix $k$-sets $S,T$ with $|S\cap T|\le1/p$. Force both sets to be
independent and include each remaining edge independently with
probability $\tilde p=p(1+O(k^2/n^2))$. For $0<t\le1$,
\begin{equation}\label{eq:product}
 \E\left[\prod_{v\notin S} f_t(|N_S(v)|)
         \prod_{v\notin T} f_t(|N_T(v)|)\right]
 \le \min_{y\in\{p, p'\}} F_t(k,y)^{2(n-k)}\exp\{o(k^3/n^2)\}.
\end{equation}
\end{lemma}

\begin{proof}
Let $i=|S\cap T|$ and
$z=\E_*D(S)/n=(1-k/n)kpq^{k-1}$.
Uniformly for $k-i-1\le r\le k$ and
$y=p(1+O(k^2/n^2))$,
\[
 1-F_t(r,y)\le\P(\Bin(r,y)\le1)=O(q^k(1+kp))=O(z),
\]
since $pi\le1$ and $k|y-p|=o(1)$. For $v\notin S\cup T$, we obtain
\[
    \P\bigl(|N_S(v)|\le1,\ |N_T(v)|\le1\bigr)
 \le\P(\Bin(k-i,\tilde{p})\le1)^2=O(z^2),
\]
and hence,
\[
    \E\bigl[f_t(|N_S(v)|)f_t(|N_T(v)|)\bigr]
 \le F_t(k,\tilde{p})^2+O(z^2).
\]
The pairs $\bigl(f_t(|N_S(v)|),f_t(|N_T(v)|)\bigr)$ are independent over $v\notin S\cup T$.
The remaining factors indexed by $v\in S\triangle T$ depend on the row and column sums of the
$(k-i)\times(k-i)$ edge matrix $\Sigma$ between $S\setminus T$ and
$T\setminus S$. Let $\Sigma'$ be an independent copy of $\Sigma$. In the product $\prod_a f_t\left(\sum_b\Sigma_{ab}\right)
    \prod_b f_t\left(\sum_a\Sigma'_{ab}\right),$ we replace $\Sigma'_{ab}$ by $\Sigma_{ab}$ one entry at a time. We use $\Sigma'$ to denote the partially replaced matrix.
Immediately before the replacement at $(a,b)$, let $U_0$ be
the product of all factors except those corresponding to row
$a$ and column $b$. With $\Delta f_t(j)=f_t(j+1)-f_t(j)$,
the increase in expectation is
\begin{align*}
    &\E\left[
        U_0 f_t\left(\sum_j\Sigma_{aj}\right)
        \left\{
        f_t\left(\Sigma_{ab}+\sum_{j\ne a}\Sigma'_{jb}\right)
        -f_t\left(\sum_j\Sigma'_{jb}\right)
        \right\}
    \right]\\
    &\qquad=\tilde p(1-\tilde p)
        \E\left[
        U_0\Delta f_t\left(\sum_{j\ne b}\Sigma_{aj}\right)
        \Delta f_t\left(\sum_{j\ne a}\Sigma'_{jb}\right)
        \right]\\
    &\qquad\le\tilde p\,\E\left[
        U_0\ind_{\{\sum_{j\ne b}\Sigma_{aj}\le1,\,
                   \sum_{j\ne a}\Sigma'_{jb}\le1\}}
        \right]\\
    &\qquad\le\tilde p\,\E U_0\,
        \P\left(\sum_{j\ne b}\Sigma_{aj}\le1\right)
        \P\left(\sum_{j\ne a}\Sigma'_{jb}\le1\right)
        =O(pz^2)\E U_0.
\end{align*}
The first inequality follows from
$0\le\Delta f_t(j)\le\ind_{\{j\le1\}}$.
For the second, we apply Harris' inequality to the increasing
$U_0$ and the decreasing indicator, noting that
$\sum_{j\ne b}\Sigma_{aj}$ and $\sum_{j\ne a}\Sigma'_{jb}$
involve disjoint entries and are therefore independent.
By the same argument,
\[
    \E\left[
        U_0 f_t\left(\sum_j\Sigma_{aj}\right)
        f_t\left(\sum_j\Sigma'_{jb}\right)
    \right]
    \ge\E U_0\,F_t(k-i,\tilde p)^2.
\]
Since $F_t(k-i,\tilde p)=1-O(z)$, each step costs a factor
at most $1+O(pz^2)$. After $(k-i)^2$ steps,
\begin{equation}\label{eq:expectation-product-bound}
\begin{aligned}
    &\E\left[
        \prod_{v\notin S}f_t(|N_S(v)|)
        \prod_{v\notin T}f_t(|N_T(v)|)
    \right]\\
    &\qquad\le
    \bigl(F_t(k,\tilde p)^2+O(z^2)\bigr)^{n-2k+i}
    F_t(k-i,\tilde p)^{2(k-i)}
    \exp\{O(k^2pz^2)\}\\
    &\qquad\le
    F_t(k,\tilde p)^{2(n-k)}
    \exp\{O(nz^2+k^2pz^2)\},
\end{aligned}
\end{equation}
since $F_t(k-i,\tilde p)\le F_t(k,\tilde p)$.
For $y\in\{p,p'\}$ and $u$ between $\tilde p$ and $y$,
\[
    \partial_u F_t(k,u)
    =kt(1-u)^{k-1}+(1-t)k(k-1)u(1-u)^{k-2}
    =O(kz).
\]
It follows from $z=O(Lk^2/n^2)$ that
\begin{align*}
    |\log F_t(k,\tilde p)-\log F_t(k,y)|
    &=O(kz|\tilde p-y|)=O(zLk^2/n^2),\\
    nz^2+k^2pz^2+zLk^2/n&=o(k^3/n^2).
\end{align*}
\end{proof}

Bohman and Hofstad~\cite[Theorem~17]{BH} showed that, with high
probability, $k_0-\alpha(G)$ is at least a constant multiple of
$L^2/(np^2)$. Since $nq^{k_0}\sim 4L^2/(e^2np^2)$
by~\eqref{eq:cutoff-size}, the following proposition identifies
the leading constant as $4/e^2$.

\begin{proposition}\label{prop:location}
We have $\alpha(G)=k_0-nq^{k_0}+o_{\P}(nq^{k_0})$.
In particular, for every fixed $0<\tau<1$,
\begin{equation}\label{eq:location}
    m_\tau=k_0-nq^{k_0}+o(nq^{k_0}).
\end{equation}
\end{proposition}

\begin{proof}
Fix $0<\varepsilon<1$ and let
$k_\pm=\lfloor k_0-(1\mp\varepsilon)nq^{k_0}\rfloor$.
By~\eqref{eq:log-mean} and~\eqref{eq:local-means},
\begin{equation}\label{eq:mean-kpm}
    \log\mu_{k_\pm}
    =\left(\frac{1\mp\varepsilon}{2}+o(1)\right)
      (n-k_\pm)k_\pm p q^{k_\pm-1}.
\end{equation}
Lemma~\ref{lem:nullcount}(1) therefore gives
$\P(\alpha(G)\ge k_+)=o(1)$.

For the lower bound, take $k=k_-$ and orient each edge independently
and uniformly. For a $k$-set $S$, let $\mathcal A_S$ be the event
that $Z(S)=0$ and, for every $v\in\mathcal D(S)$, the unique edge
from $v$ to $S$ is directed into $S$. Define
\[
    Y^\circ=\binom nk^{-1}\sum_{|S|=k}L_S\ind_{\mathcal A_S}.
\]
Since $L_S=0$ unless $S$ is independent,
$\{Y^\circ>0\}\subseteq\{\alpha(G)\ge k\}$.
For fixed $S$, conditional on $G$,
\[
    \P(\mathcal A_S\mid G)
    =\ind_{\{Z(S)=0\}}2^{-D(S)}
    =\prod_{v\notin S}f_{1/2}(|N_S(v)|).
\]
Since $k|p'-p|=O(pk^3/n^2)=o(1)$ and
$\E_*Z(S)=o(\E_*D(S))$ by~\eqref{eq:local-means}, we obtain
\begin{equation}\label{eq:yfirst}
    \E Y^\circ
    =F_{1/2}(k,p')^{n-k}
    =\exp\left\{-\left(\frac12+o(1)\right)\E_*D(S)\right\}.
\end{equation}

For each $0\le i\le k$, take two $k$-sets $S,T$ with
$|S\cap T|=i$. Under $\mathbb Q_{S,T}$, orient the edges
independently and uniformly as before. We show that
\begin{equation}\label{eq:ysecond}
    \frac{\E[(Y^\circ)^2]}{(\E Y^\circ)^2}
    =\frac{1}{(\E Y^\circ)^2}
    \sum_{i=0}^k P_i\E[L_SL_T]
    \mathbb Q_{S,T}(\mathcal A_S\cap\mathcal A_T)
    \le\exp\{o(k^3/n^2)\}.
\end{equation}

Suppose first that $i\le1/p$. By inclusion--exclusion
and independence across vertices,
\begin{equation}\label{eq:outside}
\begin{aligned}
    &\mathbb Q_{S,T}\left(
        \bigcap_{v\notin S\cup T}
        \bigcap_{U\in\{S,T\}}
        \bigl(\{|N_U(v)|\ge2\}\cup\{\exists u\in U:\,v\to u\}\bigr)
    \right)\\
    &\qquad\le
    \left(2F_{1/2}(k,p'')-1
        +\P(\Bin(k-i,p'')\le1)^2\right)^{n-2k+i}\\
    &\qquad\le
    \left(F_{1/2}(k,p'')^2
        +O\left(\frac{(\E_*D(S))^2}{n^2}\right)\right)^{n-2k+i}.
\end{aligned}
\end{equation}

For vertices in $S\triangle T$, condition on the edges
between $S\setminus T$ and $T\setminus S$.
Whenever $\mathcal A_S$ and $\mathcal A_T$ constrain the same
edge, they require opposite orientations.
Assigning each edge two independent orientations, one for
$\mathcal A_S$ and one for $\mathcal A_T$, can therefore only
increase the probability of satisfying both sets of constraints.
The edges between the two parts of $S\triangle T$ are independent
of those used in~\eqref{eq:outside}. With $t=1/2$ and $\tilde p=p''$,
the row--column estimate in the proof of Lemma~\ref{lem:products}
therefore bounds the contribution from $S\triangle T$ by
$F_{1/2}(k-i,p'')^{2(k-i)}\exp\{O(k^2pz^2)\}$, where $z=\E_*D(S)/n$.
Combining this with~\eqref{eq:outside} and using the comparison of
$F_{1/2}(k,p'')$ and $F_{1/2}(k,p')$ following~\eqref{eq:expectation-product-bound}, we obtain
\[
    \mathbb Q_{S,T}(\mathcal A_S\cap\mathcal A_T)
    \le F_{1/2}(k,p')^{2(n-k)}e^{o(k^3/n^2)}.
\]

By~\eqref{eq:yfirst} and~\eqref{eq:weighted-sum}, we obtain
\begin{align*}
    &\frac{1}{(\E Y^\circ)^2}
    \sum_{i\le1/p}P_i\E[L_SL_T]
    \mathbb Q_{S,T}(\mathcal A_S\cap\mathcal A_T)\le e^{o(k^3/n^2)}
    \sum_{i\le1/p}P_i\E[L_SL_T]
    \le e^{o(k^3/n^2)}.
\end{align*}

For intermediate overlaps, \eqref{eq:density}, \eqref{eq:yfirst}
and~\eqref{eq:middle} give
\begin{align*}
    \frac{1}{(\E Y^\circ)^2}
    \sum_{1/p\le i\le k-1/p}P_i\E[L_SL_T]
    \mathbb Q_{S,T}(\mathcal A_S\cap\mathcal A_T)
    &\le e^{O(pk^4/n^2+\E_*D(S))}
    \sum_{1/p\le i\le k-1/p}P_iq^{-\binom i2}
    \le e^{-\Omega(k)},
\end{align*}
since $pk^4/n^2=o(\E_*D(S))$ and $\E_*D(S)=o(k)$.

Finally, suppose that $0\le j=k-i\le1/p$.
Under $\mathbb Q_{S,T}$, $G[S\triangle T]$ is bipartite
with parts $S\setminus T$ and $T\setminus S$.
On $\mathcal A_S\cap\mathcal A_T$, $G[S\triangle T]$
has no isolated vertex since $Z(S)=Z(T)=0$, and no
single-edge component since its edge would be forced
in opposite directions (Figure~\ref{fig:orientation}).
Thus every component has at least three vertices, so
there are at most $2j/3$ components and
$e_G(S\triangle T)\ge2j-2j/3=4j/3$.
For $j\ge1$,
\[
    \mathbb Q_{S,T}(e_G(S\triangle T)\ge4j/3)
    =\P(\Bin(j^2,p'')\ge4j/3)
    \le(Cjp)^{4j/3}.
\]

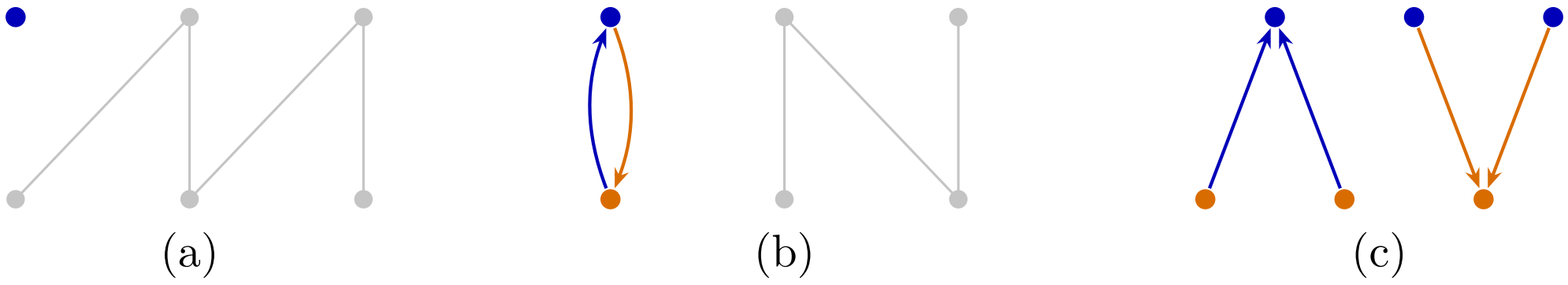
\begin{figure}[H]
\centering
\begin{tikzpicture}[x=1.46cm,y=1.53cm,
  topdot/.style={blue!72!black},bottomdot/.style={orange!85!black},
  faint/.style={black!23,line width=.58pt},
  directed/.style={-{Stealth[length=4.7pt]},shorten >=2.8pt,
    shorten <=2.8pt,line width=.8pt}]
  \draw[faint] (0,0)--(1,1)--(1,0)--(2,1)--(2,0);
  \foreach \x in {0,1,2}{\fill[faint] (\x,0) circle (2.2pt);}
  \foreach \x in {1,2}{\fill[faint] (\x,1) circle (2.2pt);}
  \fill[topdot] (0,1) circle (2.4pt);
  \node[below=4pt] at (1,0) {(a)};
  \begin{scope}[shift={(3.42,0)}]
    \draw[faint] (1,0)--(1,1)--(2,0)--(2,1);
    \foreach \x in {1,2}{
      \foreach \y in {0,1}{\fill[faint] (\x,\y) circle (2.2pt);}
    }
    \draw[directed,topdot] (0,0) to[bend left=21] (0,1);
    \draw[directed,bottomdot] (0,1) to[bend left=21] (0,0);
    \fill[topdot] (0,1) circle (2.4pt);
    \fill[bottomdot] (0,0) circle (2.4pt);
    \node[below=4pt] at (1,0) {(b)};
  \end{scope}
  \begin{scope}[shift={(6.84,0)}]
    \foreach \x in {0,.8}{\draw[directed,topdot] (\x,0)--(.4,1);}
    \foreach \x in {1.2,2}{\draw[directed,bottomdot] (\x,1)--(1.6,0);}
    \foreach \x in {.4,1.2,2}{\fill[topdot] (\x,1) circle (2.4pt);}
    \foreach \x in {0,.8,1.6}{\fill[bottomdot] (\x,0) circle (2.4pt);}
    \node[below=4pt] at (1,0) {(c)};
  \end{scope}
\end{tikzpicture}
\caption{Orientation constraints between $S\setminus T$ (top) and
$T\setminus S$ (bottom). (a) The isolated vertex violates
$\mathcal A_T$. (b) $\mathcal A_S$ and $\mathcal A_T$ force
opposite orientations of the same edge. (c) Two paths attain the
lower bound of $4j/3$ edges for $j=3$.}
\label{fig:orientation}
\end{figure}

By independence, uniformly for $0\le j\le1/p$,
\begin{align*}
    &\mathbb Q_{S,T}\left(
        \bigcap_{v\notin S\cup T}
        \bigl(\{|N_S(v)|\ge2\}\cup\{\exists u\in S:\,v\to u\}\bigr)
        \,\middle|\,G[S\triangle T]\right)\\
    &\qquad=F_{1/2}(k,p'')^{n-k-j}
    =\exp\left\{-\tfrac12\E_*D(S)+o(\E_*D(S))\right\}.
\end{align*}
Hence
\[
    \mathbb Q_{S,T}(\mathcal A_S\cap\mathcal A_T)
    \le\mathbb Q_{S,T}(e_G(S\triangle T)\ge4j/3)
        F_{1/2}(k,p'')^{n-k-j}.
\]

Using~\eqref{eq:farend}, \eqref{eq:density}, \eqref{eq:yfirst}
and $q^{-j(j+1)/2}=e^{O(j)}$, we obtain
\begin{align*}
    &\frac{1}{(\E Y^\circ)^2}
    \sum_{k-1/p\le i\le k}P_i\E[L_SL_T]
    \mathbb Q_{S,T}(\mathcal A_S\cap\mathcal A_T)\\
    &\qquad\le
    \frac{e^{\E_*D(S)/2+o(\E_*D(S))}}{\mu_k}
    \left[1+\sum_{1\le j\le1/p}
        \left(\frac{Ck\E_*Z(S)p^{4/3}}{j^{2/3}}\right)^j\right]\\
    &\qquad\le
    \exp\left\{-\tfrac{\varepsilon}{2}\E_*D(S)
        +o(\E_*D(S))\right\}=o(1),
\end{align*}
where the last inequality follows from~\eqref{eq:mean-kpm}
and
\[
    \log n+\sup_{s>0}s\log
    \frac{Ck\E_*Z(S)p^{4/3}}{s^{2/3}}
    =\log n+O\bigl((k\E_*Z(S))^{3/2}p^2\bigr)
    =o(\E_*D(S)).
\]
Summing the bounds for $i\le1/p$, $1/p<i<k-1/p$
and $i\ge k-1/p$ proves~\eqref{eq:ysecond}.

Now take $r=\lceil\varepsilon nq^{k_0}\rceil$.
By Cauchy--Schwarz, \eqref{eq:ysecond} and~\eqref{eq:alpha-tal},
\begin{align*}
    \P(\alpha(G)\ge k)
    &\ge\frac{(\E Y^\circ)^2}{\E[(Y^\circ)^2]}
     \ge e^{-o(k^3/n^2)},\\
    \P(\alpha(G)\le k-r)
    &\le\exp\{-r^2/(4k)+o(k^3/n^2)\}=o(1),
\end{align*}
since $r^2/k\sim(\varepsilon^2/e^4)k^3/n^2\to\infty$.
Thus
\[
    \P(k_{-}-r<\alpha(G)<k_+)=1-o(1).
\]
For each fixed $0<\tau<1$, it follows that
$k_{-}-r<m_\tau<k_+$ for all sufficiently large $n$.
Since $k_{-}-r=k_0-(1+2\varepsilon)nq^{k_0}+O(1)$
and $\varepsilon>0$ was arbitrary, \eqref{eq:location} follows.
\end{proof}

By~\eqref{eq:location} and Lemma~\ref{lem:cutoff-estimates},
$(n-m_\tau)q^{m_\tau}\sim nq^{k_0}$.
Hence $|k-k_0|=O(nq^{k_0})$ is equivalent to
$|k-m_\tau|=O((n-m_\tau)q^{m_\tau})$.
In this range, \eqref{eq:log-mean} and~\eqref{eq:local-means} give
\begin{equation}\label{eq:log-mu-shift}
    \frac{\log\mu_k}{\E_*D(S)}
    =\frac12\left(1+\frac{m_\tau-k}{(n-m_\tau)q^{m_\tau}}\right)
    +o(1).
\end{equation}

\subsection{Independent sets close to the planted set}
\label{sec:planted}

We now work under the planted law $\P_*$. By symmetry,
we may fix the planted set $S$. Let $V(S)=\#\{T\in\mathcal I_k:|T\setminus S|\le 1/p\},$ and $F(S)=\#\{T\in\mathcal I_k:|T\cap S|\le 1/p\}$.

\begin{lemma}\label{lem:local}
Under $\P_*$,
\begin{equation}\label{eq:local}
    \log V(S)
    =Z(S)\log\frac{ek}{Z(S)}+D(S)\log 2
    +O_{\P_*}\left(\log n+\frac{nL^7}{d^3}\right).
\end{equation}
Moreover, for every fixed $K,\varepsilon>0$,
\begin{equation}\label{eq:local-conditional}
    \P_*\left(
        \left|\log V(S)-z\log\frac{ek}{z}-\ell\log 2\right|
        >\varepsilon\E_*D(S)
        \,\middle|\, Z(S)=z,D(S)=\ell
    \right)=o(1)
\end{equation}
uniformly over nonnegative integers $z\le K\E_*Z(S)$
and $\ell\le K\E_*D(S)$.
\end{lemma}

\begin{proof}
By symmetry, we may fix the planted set $S$.
Conditional on $\mathcal Z(S)$ and $\mathcal D(S)$,
the unique neighbors in $S$ of the vertices in
$\mathcal D(S)$ are independent and uniform on $S$,
and the edges within $[n]\setminus S$ remain independent
with probability $p$. Since the edges within
$[n]\setminus S$ are independent of $\mathcal Z(S)$
and $\mathcal D(S)$, uniformly for $z\le K\E_*Z(S)$
and $\ell\le K\E_*D(S)$,
\begin{align}
    \E_*\bigl[D(S)-|N_S(\mathcal D(S))|
        \mid Z(S)=z,D(S)=\ell\bigr]
    &\le\frac1k\binom{\ell}{2}
    =O\left(\frac{(\E_*D(S))^2}{k}\right),
    \label{eq:J-conditional-bound}\\
    \E_*\bigl[e_G(\mathcal Z(S)\cup\mathcal D(S))
        \mid Z(S)=z,D(S)=\ell\bigr]
    &=p\binom{z+\ell}{2}
    =O\bigl(p(\E_*D(S))^2\bigr).
    \label{eq:M-conditional-expectation}
\end{align}

\paragraph{Lower bound.}
Suppose that $Z(S)+D(S)\le 1/p$.
Construct $\mathcal D^*$ as in the proof of
Lemma~\ref{lem:switch}. From $\mathcal Z(S)\cup\mathcal D^*$,
delete both endpoints of every induced edge.
Denote the remaining subsets of $\mathcal Z(S)$ and
$\mathcal D^*$ by $\mathcal Z'$ and $\mathcal D'$,
respectively, and let $Z'=|\mathcal Z'|$ and $D'=|\mathcal D'|$.
Then
\begin{align*}
    Z'&\ge Z(S)-2e_G(\mathcal Z(S)\cup\mathcal D(S)),\\
    D'&\ge |N_S(\mathcal D(S))|-2e_G(\mathcal Z(S)\cup\mathcal D(S)).
\end{align*}

For every $A\subseteq\mathcal D'$ and every
$A'\subseteq S\setminus N_S(A)$ with $|A'|=Z'$, the set
$(S_A\setminus A')\cup\mathcal Z'$ is an independent $k$-set
with $Z'+|A|\le Z(S)+D(S)\le 1/p$ vertices outside $S$
(Figure~\ref{fig:planted}).

\begin{figure}[H]
\centering
\begin{tikzpicture}[x=.52cm,y=1.38cm,
  member/.style={blue!72!black},
  ring/.style={draw=orange!85!black,line width=.75pt},
  group/.style={decorate,decoration={brace,mirror,amplitude=2.5pt}}]
  \foreach \panel/\name in {0/a,1/b,2/c}{
    \begin{scope}[shift={({9.85*\panel},0)}]
      \foreach \x in {3,4,5,6}{\draw[line width=.6pt] (\x,1)--(\x,0);}
      \foreach \x in {0,...,7}{\fill[member] (\x,1) circle (2.1pt);}
      \foreach \x in {.3,1.3,3,4,5,6}{\fill (\x,0) circle (2.1pt);}
      \ifnum\panel=0
        \draw[group] (.1,-.12)--(1.5,-.12) node[midway,below=3pt] {$\mathcal Z'$};
        \draw[group] (2.8,-.12)--(6.2,-.12) node[midway,below=3pt] {$\mathcal D'$};
      \else
        \foreach \x in {3,5}{
          \fill (\x,1) circle (2.1pt);
          \fill[member] (\x,0) circle (2.1pt);
        }
      \fi
      \ifnum\panel=1
        \foreach \x in {3,5}{
          \foreach \y in {0,1}{\draw[ring] (\x,\y) circle (4.4pt);}
        }
      \fi
      \ifnum\panel=2
        \foreach \x in {1,7}{
          \fill (\x,1) circle (2.1pt);
          \draw[ring] (\x,1) circle (4.4pt);
        }
        \foreach \x in {.3,1.3}{
          \fill[member] (\x,0) circle (2.1pt);
          \draw[ring] (\x,0) circle (4.4pt);
        }
      \fi
      \node at (3.5,-.80) {(\name)};
    \end{scope}
  }
  \foreach \x in {8.425,18.275}{
    \draw[-{Stealth[length=4.3pt]},line width=.6pt] (\x-.74,.5)--(\x+.74,.5);
  }
\end{tikzpicture}
\caption{Independent sets close to the planted set. Blue vertices form
the current independent set. Orange rings mark the vertices exchanged
at each step. (a) Start with $S$. (b) Replace $N_S(A)$ by
$A\subseteq \mathcal D'$. (c) Replace any $|\mathcal Z'|$ vertices
of $S\setminus N_S(A)$ by $\mathcal Z'$.}
\label{fig:planted}
\end{figure}
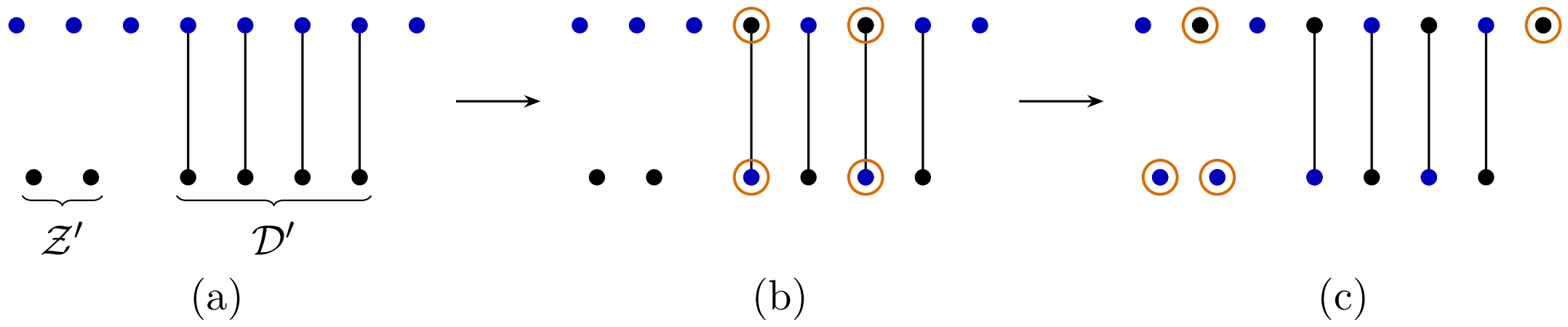

Since distinct choices of $(A,A')$ yield distinct independent sets,
\begin{equation}\label{eq:local-lower}
    V(S)\ge\sum_{A\subseteq\mathcal D'}\binom{k-|A|}{Z'}
    \ge 2^{D'}\binom{k-D'}{Z'}.
\end{equation}
By Stirling's formula,
\[
    \log\binom{k}{Z(S)}
    =Z(S)\log\frac{ek}{Z(S)}
    +O\left(\log n+\frac{Z(S)^2}{k}\right).
\]
Since $Z(S)-Z'\le 2e_G(\mathcal Z(S)\cup\mathcal D(S))$
and $D'\le D(S)$,
\begin{align*}
    \log\binom{k-D'}{Z'}
    &=\log\binom{k}{Z'}
      +O\left(\frac{Z(S)D(S)}{k}\right)\\
    &=\log\binom{k}{Z(S)}
      +O\left(e_G(\mathcal Z(S)\cup\mathcal D(S))\log n
           +\frac{Z(S)D(S)}{k}\right).
\end{align*}
Substituting into~\eqref{eq:local-lower} and using
$D'\ge |N_S(\mathcal D(S))|-2e_G(\mathcal Z(S)\cup\mathcal D(S))$,
we obtain
\begin{equation}\label{eq:local-error}
\begin{aligned}
    \log V(S)
    &\ge Z(S)\log\frac{ek}{Z(S)}+D(S)\log 2\\
    &\quad-O\Biggl(
         \bigl(1+D(S)-|N_S(\mathcal D(S))|
              +e_G(\mathcal Z(S)\cup\mathcal D(S))\bigr)\log n\\
    &\hspace{26mm}{}+\frac{Z(S)^2}{k}+\frac{Z(S)D(S)}{k}
       \Biggr).
\end{aligned}
\end{equation}

\paragraph{Upper bound.}
Let $S_{\ge2}=\{v\notin S:|N_S(v)|\ge2\}$.
For $U\subseteq S$ with $|U|=r\le 1/p$ and $v\in S_{\ge2}$,
\begin{equation}\label{eq:neighbor-deletion}
    \P_*\bigl(N_S(v)\subseteq U\mid\mathcal H_S\bigr)
    =\frac{q^{k-r}\P(\Bin(r,p)\ge2)}{\P(\Bin(k,p)\ge2)}
    \le Cq^k(pr)^2,
\end{equation}
since $q^{-r}=O(1)$, $kp\to\infty$ and
$\P(\Bin(r,p)\ge2)\le\binom r2p^2$.

For a set $T'$ counted by $V(S)$, let $U=S\setminus T'$ and write $r_0=|T'\cap\mathcal Z(S)|,$ $r_1=|T'\cap\mathcal D(S)|,$ and $r_2=|T'\cap S_{\ge2}|.$ Then $r=|U|=r_0+r_1+r_2$ and $N_S(T'\setminus S)\subseteq U$.
 Since
\[
    r_1-|N_S(T'\cap\mathcal D(S))|
    \le D(S)-|N_S(\mathcal D(S))|,
\]
at most $r_0+r_2+D(S)-|N_S(\mathcal D(S))|$ further vertices
of $U$ remain to be chosen. For $0<x<1$,
\begin{equation}\label{eq:deletion-count}
\begin{aligned}
    \#\left\{U\in\binom Sr:N_S(T'\cap\mathcal D(S))\subseteq U\right\}
    &\le\sum_{i=0}^{r_0+r_2+D(S)-|N_S(\mathcal D(S))|}\binom ki\\
    &\le(1+x)^k x^{-r_0-r_2-D(S)+|N_S(\mathcal D(S))|}.
\end{aligned}
\end{equation}
For each such $U$, we bound the number of choices for $T'\cap S_{\ge2}$
by ignoring edges within $T'\setminus S$. By conditional independence
and~\eqref{eq:neighbor-deletion},
\begin{equation}\label{eq:local-insertions}
\begin{aligned}
    \E_*\left[
        \#\left\{I\in\binom{S_{\ge2}}{r_2}:N_S(I)\subseteq U\right\}
        \,\middle|\,\mathcal H_S
    \right]
    &\le\binom{n-k}{r_2}\bigl(Cq^k(pr)^2\bigr)^{r_2}\\
    &\le\frac{\bigl(C\E_*Z(S)(pr)^2\bigr)^{r_2}}{r_2!}.
\end{aligned}
\end{equation}

Now condition on $Z(S)=z$ and $D(S)=\ell$, where
$z\le K\E_*Z(S)$ and $\ell\le K\E_*D(S)$.
By~\eqref{eq:local-means}, for all sufficiently large $n$,
\[
    z+\ell\le K\bigl(\E_*Z(S)+\E_*D(S)\bigr)
    \le 2K\E_*D(S)=o(1/p).
\]
Thus~\eqref{eq:local-error} applies.

We first bound $\E_*[V(S)\mid\mathcal H_S]$ on the event
$\ell-|N_S(\mathcal D(S))|\le\E_*Z(S)$.
If $4K\E_*D(S)<r\le1/p$, then $r_2\ge r-z-\ell\ge r/2$.
Fix $T'\cap(\mathcal Z(S)\cup\mathcal D(S))$ and $r_2$.
Taking $x=r/k$ in~\eqref{eq:deletion-count} gives at most
$e^{2r_2}(k/r_2)^{r_2+z+\ell-|N_S(\mathcal D(S))|}$
choices for $U$.
For each such $U$, by~\eqref{eq:local-insertions},
\begin{align*}
    \E_*\left[
        \#\left\{I\in\binom{S_{\ge2}}{r_2}:N_S(I)\subseteq U\right\}
        \,\middle|\,\mathcal H_S
    \right]
    &\le\frac{\bigl(C\E_*Z(S)(pr)^2\bigr)^{r_2}}{r_2!}\\
    &\le\bigl(C'\E_*Z(S)p^2r_2\bigr)^{r_2},
\end{align*}
since $r\le2r_2$ and $r_2!\ge(r_2/e)^{r_2}$.
There are at most $2^{z+\ell}$ choices for
$T'\cap(\mathcal Z(S)\cup\mathcal D(S))$, and
$(z+\ell-|N_S(\mathcal D(S))|)\log k=O(\E_*D(S))$.
Thus
\begin{equation}\label{eq:large-r}
\begin{aligned}
    &\E_*\left[
        \#\{T'\in\mathcal I_k:4K\E_*D(S)<|T'\setminus S|\le1/p\}
        \,\middle|\,\mathcal H_S
    \right]\\
    &\qquad\le\exp\{O(\E_*D(S))\}
        \sum_{r_2>2K\E_*D(S)}
        \bigl(C''kp^2\E_*Z(S)\bigr)^{r_2}
    =o(1),
\end{aligned}
\end{equation}
since $kp^2\E_*Z(S)=O(L^3/d)=o(1)$.

For $r\le4K\E_*D(S)$, we bound $(pr)^2$
in~\eqref{eq:local-insertions} by $(4Kp\E_*D(S))^2$
and sum separately over $r_0,r_1,r_2$.
By~\eqref{eq:deletion-count}, \eqref{eq:local-insertions}
and~\eqref{eq:large-r},
\begin{equation}\label{eq:generating}
\begin{aligned}
    &\E_*[V(S)\mid\mathcal H_S]\\
    &\quad\le o(1)+(1+x)^k x^{|N_S(\mathcal D(S))|-\ell}
      \left(\sum_{r_0=0}^z\binom z{r_0}x^{-r_0}\right)
      \left(\sum_{r_1=0}^{\ell}\binom{\ell}{r_1}\right)\\
    &\qquad\qquad{}\times\sum_{r_2\ge0}\frac{1}{r_2!}
      \left(\frac{C\E_*Z(S)(p\E_*D(S))^2}{x}\right)^{r_2}\\
    &\quad=o(1)+(1+x)^k x^{|N_S(\mathcal D(S))|-\ell}
      (1+x^{-1})^z2^\ell
      \exp\left\{\frac{C\E_*Z(S)(p\E_*D(S))^2}{x}\right\}.
\end{aligned}
\end{equation}

By conditional Markov's inequality,
$\P_*(V(S)>n\E_*[V(S)\mid\mathcal H_S]
\mid\mathcal H_S)\le1/n$.
Averaging over $\mathcal H_S$ for fixed $z,\ell$ and applying
Markov's inequality to~\eqref{eq:J-conditional-bound} gives
\begin{align*}
    &\P_*\Bigl(
        \ell-|N_S(\mathcal D(S))|\le\E_*Z(S),\
        V(S)\le n\E_*[V(S)\mid\mathcal H_S]
        \,\Bigm|\,Z(S)=z,D(S)=\ell
    \Bigr)\\
    &\qquad\ge
    1-\frac{\binom{\ell}{2}}{k\E_*Z(S)}
    -\frac1n=1-o(1).
\end{align*}
Substituting~\eqref{eq:generating} into
$V(S)\le n\E_*[V(S)\mid\mathcal H_S]$ and taking logarithms,
we obtain with conditional probability $1-o(1)$,
simultaneously for all $0<x<1$,
\begin{equation}\label{eq:generating-log}
\begin{aligned}
    \log V(S)
    &\le kx+z\log(1+x^{-1})+\ell\log 2\\
    &\quad+\bigl(\ell-|N_S(\mathcal D(S))|\bigr)\log(1/x)
        +\frac{C\E_*Z(S)(p\E_*D(S))^2}{x}+2\log n.
\end{aligned}
\end{equation}

Take $x=\max\left\{\frac zk,\,
p\E_*D(S)\sqrt{\frac{\E_*Z(S)}{k}}\right\}$.
Then $kx\le z+p\E_*D(S)\sqrt{k\E_*Z(S)}$ and
\[
    \E_*Z(S)(p\E_*D(S))^2/x
    \le p\E_*D(S)\sqrt{k\E_*Z(S)}.
\]
For $z>0$,
\[
    z\log(1+x^{-1})
    \le z\log(1+k/z)=z\log(k/z)+O(z^2/k).
\]
Since $\log(1/x)=O(\log n)$, \eqref{eq:generating-log} gives
\begin{align*}
    \log V(S)
    &\le z\log\frac{ek}{z}+\ell\log 2\\
    &\quad+O\left(
        \bigl(1+\ell-|N_S(\mathcal D(S))|\bigr)\log n
        +\frac{z^2}{k}
        +p\E_*D(S)\sqrt{k\E_*Z(S)}
    \right).
\end{align*}
By~\eqref{eq:local-means} and Lemma~\ref{lem:cutoff-estimates},
the estimates in~\eqref{eq:J-conditional-bound}
and~\eqref{eq:M-conditional-expectation} give
\begin{align*}
    &\E_*\Bigl[
        1+\ell-|N_S(\mathcal D(S))|
        +e_G(\mathcal Z(S)\cup\mathcal D(S))
        \,\Bigm|\,Z(S)=z,D(S)=\ell
    \Bigr]\log n+\frac{z^2+z\ell}{k}\\
    &\qquad=O\left(\log n+\frac{nL^7}{d^3}\right)
    =o(\E_*D(S)).
\end{align*}
Since $p\sqrt{k\E_*Z(S)}=O(L^{3/2}/\sqrt d)=o(1)$,
applying Markov's inequality to the error terms
in~\eqref{eq:local-error} and~\eqref{eq:generating-log}
proves~\eqref{eq:local-conditional} uniformly in $z$ and $\ell$.

Finally, take $K=2$.
By binomial concentration,
$\E_*Z(S)/2\le Z(S)\le2\E_*Z(S)$ and
$D(S)\le2\E_*D(S)$ with probability $1-o(1)$.
In this range, taking $x=z/k$ in~\eqref{eq:generating-log}
gives $kx=z$ and
\[
    \frac{\E_*Z(S)(p\E_*D(S))^2}{x}
    \le 2k(p\E_*D(S))^2
    =O(nL^7/d^3).
\]
Markov's inequality now gives the error bound
in~\eqref{eq:local} uniformly over this range of $z,\ell$.
Averaging over $z,\ell$ completes the proof.
\end{proof}

\begin{lemma}\label{lem:competition}
We have $\P_*(X_k=V(S)+F(S))=1-o(1)$.
Moreover, there exists a constant $C>0$ such that, for every
sequence $u_n\to\infty$,
\begin{equation}\label{eq:competition}
    \P_*\left(
        \max\{V(S),\mu_k e^{-u_n}\}
        \le X_k
        \le V(S)+\mu_k\exp\{C(1+pk^4/n^2)+u_n\}
    \right)=1-o(1).
\end{equation}
\end{lemma}

\begin{proof}
For all sufficiently large $n$, we have $k>2/p$, so
$X_k-V(S)-F(S)$ counts the sets $T'\in\mathcal I_k$ with
$1/p<|S\cap T'|<k-1/p$.
Since $\log\mu_k=O(\E_*D(S))=o(k)$,
\eqref{eq:farend} and~\eqref{eq:middle} give
\begin{equation}\label{eq:intermediate-overlap}
\begin{aligned}
    \P_*\bigl(X_k\ne V(S)+F(S)\bigr)
    &\le \E_*[X_k-V(S)-F(S)]\\
    &=\mu_k\sum_{1/p<i<k-1/p}P_iq^{-\binom i2}
    \le e^{-\Omega(k)}.
\end{aligned}
\end{equation}

By~\eqref{eq:farend} and~\eqref{eq:sums}, for some constant $C>0$,
\begin{equation}\label{eq:far-mean}
    \E_*F(S)
    =\mu_k\sum_{i\le 1/p}P_iq^{-\binom i2}
    \le\mu_k\exp\{C(1+pk^4/n^2)\}.
\end{equation}
By~\eqref{eq:intermediate-overlap} and Markov's inequality,
\[
    \P_*\bigl(X_k>V(S)+\mu_k\exp\{C(1+pk^4/n^2)+u_n\}\bigr)
    \le e^{-\Omega(k)}+e^{-u_n}.
\]

For the lower bound, we have $X_k\ge V(S)$.
A change of measure as in~\cite{MNSZ} gives
\[
    \P_*(X_k<\mu_k e^{-u_n})
    =\E\left[
        \frac{X_k}{\mu_k}
        \ind_{\{X_k<\mu_k e^{-u_n}\}}
    \right]
    \le e^{-u_n}.
    \qedhere
\]
\end{proof}

We now use~\eqref{eq:local} to determine the typical size
and fluctuations of $\log V(S)$.

\begin{lemma}\label{lem:local-limits}
Under $\P_*$,
\begin{equation}\label{eq:local-lln}
    \frac{\log V(S)}{\E_*D(S)}
    \xrightarrow{\P_*}\frac12+\log 2.
\end{equation}
For $1/4<\delta<1/3$, with $t_B$ as in Remark~\ref{rem:gaussian},
\begin{equation}\label{eq:clt}
    t_{V(S)}\xrightarrow{\mathrm d}\mathcal N(0,1).
\end{equation}
For $0<\delta<1/3$ and $|k-m_\tau|=o\bigl((n-m_\tau)q^{m_\tau}\bigr)$,
\begin{equation}\label{eq:local-dominance}
    \frac{X_k}{V(S)}\xrightarrow{\P_*}1.
\end{equation}
\end{lemma}

\begin{proof}
By binomial concentration, $Z(S)-\E_*Z(S)=O_{\P_*}\bigl(\sqrt{\E_*Z(S)}\bigr),$ and $D(S)-\E_*D(S)=O_{\P_*}\bigl(\sqrt{\E_*D(S)}\bigr).$ Since $\E_*Z(S)\to\infty$ and $(x\log(ek/x))''=-1/x$, the
first-order Taylor expansion at $\E_*Z(S)$ has remainder
$O_{\P_*}(1)$ at $Z(S)$. Hence, by~\eqref{eq:local},
\begin{equation}\label{eq:local-expansion}
\begin{aligned}
    \log V(S)
    &=\E_*Z(S)\log\frac{ek}{\E_*Z(S)}+\E_*D(S)\log 2\\
    &\quad+\bigl(Z(S)-\E_*Z(S)\bigr)\log\frac{k}{\E_*Z(S)}\\
    &\quad+O_{\P_*}\left(\sqrt{\E_*D(S)}+\log n+\frac{nL^7}{d^3}\right).
\end{aligned}
\end{equation}
By~\eqref{eq:local-means} and Lemma~\ref{lem:cutoff-estimates}, $\log\frac{k}{\E_*Z(S)}\sim L,$ and
\[
    \E_*D(S)\sim 2L\E_*Z(S).
\]
Since $\log n+nL^7/d^3=o(\E_*D(S))$, dividing~\eqref{eq:local-expansion}
by $\E_*D(S)$ proves~\eqref{eq:local-lln}.

For $1/4<\delta<1/3$, \eqref{eq:local-means} gives
\[
    \frac{\sqrt{\E_*D(S)}+\log n+nL^7/d^3}
         {\sqrt{\E_*Z(S)}\log(k/\E_*Z(S))}
    =O\left(\frac{1}{\sqrt L}+\frac{\sqrt n\,L^5}{d^2}\right)
    =o(1).
\]
Thus~\eqref{eq:local-expansion} and the definition of $t_B$ give
\[
    t_{V(S)}
    =\frac{Z(S)-\E_*Z(S)}{\sqrt{\E_*Z(S)}}+o_{\P_*}(1).
\]
Since $Z(S)\sim\Bin(n-k,q^k)$, $q^k=o(1)$ and $\E_*Z(S)\to\infty$,
the Lindeberg--Feller theorem~\cite[Theorem~3.4.10]{Durrett}
yields~\eqref{eq:clt}.

Finally, suppose that $|k-m_\tau|=o\bigl((n-m_\tau)q^{m_\tau}\bigr)$.
By~\eqref{eq:log-mu-shift} and~\eqref{eq:local-lln},
\[
    \frac{\log(V(S)/\mu_k)}{\E_*D(S)}
    \xrightarrow{\P_*}\log 2.
\]

Since $pk^4/n^2=o(\E_*D(S))$, \eqref{eq:local-dominance}
follows from~\eqref{eq:competition} with
$u_n=\sqrt{\E_*D(S)}$.
\end{proof}

\subsection{Exact and list recovery}\label{subsec:listproof}

We return to $p=n^{-1+\delta}$ with fixed $0<\delta<1/3$
and assume throughout this subsection that $|k-m_\tau|=o(w)$.

\subsubsection{Exact recovery and list size thresholds}

Under the null law, conditioning on $X_k>0$
in~\eqref{eq:list-prob} gives
\[
    \frac{\mu_k}{B}\max_{\mathcal L}\P_*(S\in\mathcal L(G))
    =\P(X_k>0)\,
        \E\!\left[\min\{1,X_k/B\}\mid X_k>0\right].
\]
The factor $\P(X_k>0)$ accounts for the constant $\tau$ in
both~\eqref{eq:one} and~\eqref{eq:max-probability-list}.

\begin{proof}[Proof of Theorem~\ref{thm:exact}]
Taking $B=1$ in~\eqref{eq:list-prob} gives
\[
    \max_{\widehat S}\P_*(\widehat S(G)=S)
    =\E_*\!\left[\frac{1}{X_k}\right]
    =\frac{\P(\alpha(G)\ge k)}{\mu_k}.
\]
The tail estimate~\eqref{eq:tail} obtained from
Theorem~\ref{thm:main} now yields~\eqref{eq:one}.

By~\eqref{eq:cutoff-size} and~\eqref{eq:location},
$w/((n-m_\tau)q^{m_\tau})=O(\sqrt p/\log n)=o(1)$.
It follows from~\eqref{eq:log-mu-shift}
and~\eqref{eq:local-means} that
\begin{equation}\label{eq:near-quantile}
    \log\mu_k\sim\frac12\E_*D(S)
    \sim\frac{4L^3}{e^2np^2}.
    \qedhere
\end{equation}
\end{proof}

For every real $B>0$ and every $b>0$, splitting the
conditional expectation at $X_k=Be^{-b}$ and the planted
expectation in~\eqref{eq:list-prob} at $X_k=Be^b$ gives
\begin{align}
    \P(X_k\ge B\mid X_k>0)
    &\le \E\!\left[\min\{1,X_k/B\}\mid X_k>0\right]\notag\\
    &\le \P(X_k\ge Be^{-b}\mid X_k>0)+e^{-b},
    \label{eq:list-sandwich-1}\\
    \P_*(X_k\le B)
    &\le \E_*\min\{1,B/X_k\}
    \le \P_*(X_k\le Be^b)+e^{-b}.
    \label{eq:list-sandwich-2}
\end{align}

\begin{proof}[Proof of Corollary~\ref{cor:list}]
By~\eqref{eq:local-lln}, \eqref{eq:local-dominance}
and~\eqref{eq:near-quantile},
\[
    \frac{\log X_k}{\log\mu_k}
    \xrightarrow{\P_*}1+2\log 2.
\]
Take $b=\tfrac{\varepsilon}{2}\log\mu_k$
in~\eqref{eq:list-sandwich-2}.
For $B\le\mu_k^{1+2\log 2-\varepsilon}$,
\[
    \E_*\min\{1,B/X_k\}
    \le\P_*\bigl(X_k\le\mu_k^{1+2\log 2-\varepsilon/2}\bigr)
        +\mu_k^{-\varepsilon/2}=o(1).
\]
For $B\ge\mu_k^{1+2\log 2+\varepsilon}$,
\[
    \E_*\min\{1,B/X_k\}
    \ge\P_*\bigl(X_k\le\mu_k^{1+2\log 2+\varepsilon}\bigr)
    =1-o(1).
\]
This proves~\eqref{eq:list-transition} by~\eqref{eq:list-prob}.
\end{proof}

\begin{proof}[Proof of~\eqref{eq:max-probability-list}]
By~\eqref{eq:tail}, $\P(X_k>0)=\tau+o(1)$.
Hence Lemma~\ref{lem:nullcount}(2) and~\eqref{eq:near-quantile}
give, for every fixed $\varepsilon>0$,
\begin{equation}\label{eq:many-independent}
    \P\left(
        \mu_k^{\log 2-\varepsilon/2}<X_k<
        \mu_k^{\log 2+\varepsilon/2}
        \,\middle|\,X_k>0
    \right)=1-o(1).
\end{equation}
Taking $b=\tfrac{\varepsilon}{2}\log\mu_k$
in~\eqref{eq:list-sandwich-1}, we obtain, uniformly over
the indicated list sizes,
\[
    \E\!\left[\min\{1,X_k/B\}\mid X_k>0\right]
    =
    \begin{cases}
        1-o(1), & B\le\mu_k^{\log 2-\varepsilon},\\
        o(1),   & B\ge\mu_k^{\log 2+\varepsilon}.
    \end{cases}
\]
Multiplying by $B\P(X_k>0)/\mu_k$
proves~\eqref{eq:max-probability-list}.
\end{proof}

\begin{proof}[Proof of~\eqref{eq:normallist}]
Suppose that $1/4<\delta<1/3$ and recall the definition
of $t_B$ in Remark~\ref{rem:gaussian}.
By~\eqref{eq:local-means} and Lemma~\ref{lem:cutoff-estimates},
\[
    t_{nB}-t_B
    =\frac{\log n}{\sqrt{\E_*Z(S)}\log(k/\E_*Z(S))}
    =O\left(\frac{d}{\sqrt n\,L}\right)=o(1)
\]
uniformly over $B>0$.
By~\eqref{eq:local-dominance} and~\eqref{eq:clt},
\[
    t_{X_k}=t_{V(S)}+o_{\P_*}(1)
    \xrightarrow{\mathrm d}\mathcal N(0,1).
\]
Since $\Phi$ is continuous,
\[
    \sup_{x>0}\bigl|\P_*(X_k\le x)-\Phi(t_x)\bigr|=o(1).
\]
Taking $b=\log n$ in~\eqref{eq:list-sandwich-2} gives,
uniformly over integers $B\ge1$,
\[
    \Phi(t_B)-o(1)
    \le \E_*\min\{1,B/X_k\}
    \le \Phi(t_{nB})+o(1).
\]
Since
\[
    0\le\Phi(t_{nB})-\Phi(t_B)
    \le\frac{t_{nB}-t_B}{\sqrt{2\pi}}=o(1),
\]
we obtain~\eqref{eq:normallist} by~\eqref{eq:list-prob}.
\end{proof}

\subsubsection{Large deviations for list recovery}\label{subsubsec:list-rates}

We now determine how fast the optimal success probability
tends to zero for list sizes between the two thresholds.
As $B$ increases, the rate of decay is governed first by
the lower tail of $D(S)$ and then by that of $Z(S)$.
Recall that $I(x)=1-x+x\log x$ for $x>0$ and $I(0)=1$.

\begin{proposition}\label{prop:list-rates}
Suppose $|k-m_\tau|=o(w)$ and $\log B/\E_*D(S)\to v\ge0$.
Then
\begin{equation}\label{eq:first-rate}
    \lim_{n\to\infty}
    \frac{\log\max_{\mathcal L}\P_*(S\in\mathcal L(G))}
         {\E_*D(S)}=
    \begin{cases}
        v-\tfrac12, & 0\le v\le\tfrac12\log 2,\\[2pt]
        -I(v/\log 2), & \tfrac12\log 2\le v\le\log 2,\\[2pt]
        0, & v\ge\log 2.
    \end{cases}
\end{equation}
Moreover, for $\log 2<v<\log 2+\tfrac12$,
\begin{equation}\label{eq:second-rate}
    \lim_{n\to\infty}
    \frac{\log\max_{\mathcal L}\P_*(S\in\mathcal L(G))}
         {\E_*Z(S)}=-I\bigl(2(v-\log 2)\bigr).
\end{equation}
\end{proposition}

\begin{proof}
Let $\xi$ be binomial with mean $m\to\infty$ and success probability
$o(1)$. For nonnegative integers $r$ with $r/m\to x$, Stirling's formula and the Chernoff bound give
\begin{align*}
    \P(\xi=r)
    &=\exp\{-mI(x)+o(m)\}, \qquad x\ge0,\\
    \P(\xi\le xm)
    &=\exp\{-mI(x)+o(m)\}, \qquad 0<x<1.
\end{align*}

\paragraph{Proof of~\eqref{eq:first-rate}.}
Under $\P_*$ consider only the switches at vertices with exactly
one neighbor in $S$. Fix $C>1$ and $\varepsilon>0$.
Since $3\varepsilon_n\le\varepsilon$ for all sufficiently large $n$,
averaging~\eqref{eq:switch-conflict} over $S$ gives
\[
    \P_*\Bigl(
        D(S)-|N_S(\mathcal D(S))|+2e_G(\mathcal D(S))
        >\varepsilon\E_*D(S),\ D(S)\le C\E_*D(S)
    \Bigr)\le e^{-\omega(\E_*D(S))}.
\]
Retaining one vertex per neighbor and deleting the endpoints of the
remaining edges leaves at least
$|N_S(\mathcal D(S))|-2e_G(\mathcal D(S))$ independent switches. Hence
\[
    X_k\ge 2^{|N_S(\mathcal D(S))|-2e_G(\mathcal D(S))}.
\]
By~\eqref{eq:list-prob} and the Chernoff bound,
\begin{align*}
    &\E_*\min\{1,B/X_k\}\\
    &\quad\le \sum_{0\le r\le C\E_*D(S)}
        \P_*(D(S)=r)\min\{1,B2^{-r+\varepsilon\E_*D(S)}\}\\
    &\qquad{}+e^{-\omega(\E_*D(S))}+\P_*(D(S)>C\E_*D(S))\\
    &\quad\le \sum_{0\le r\le C\E_*D(S)}
        \exp\!\left\{-\E_*D(S)I\!\left(\frac{r}{\E_*D(S)}\right)
        -\bigl((r-\varepsilon\E_*D(S))\log 2-\log B\bigr)_+\right\}\\
    &\qquad{}+e^{-\omega(\E_*D(S))}+e^{-\E_*D(S) I(C)}.
\end{align*}
Since $\log(C\E_*D(S)+1)=o(\E_*D(S))$, taking $n\to\infty$, then $C\to\infty$
and $\varepsilon\downarrow0$, gives
\[
  \limsup_{n\to\infty}\frac{\log\E_*\min\{1,B/X_k\}}{\E_*D(S)}
       \le-\inf_{x\ge0}\{I(x)+(x\log 2-v)_+\}.
\]
As $I'(x)=\log x$, the minimizer is
$\min\{1,\max\{1/2,v/\log 2\}\}$, proving the upper bound
in~\eqref{eq:first-rate}.

If $v<\tfrac12\log 2$, then
$\log B/\log\mu_k\to 2v<\log 2$ by~\eqref{eq:near-quantile}.
Hence~\eqref{eq:max-probability-list} gives
\[
    \frac{\log\E_*\min\{1,B/X_k\}}{\E_*D(S)}
    =\frac{\log B-\log\mu_k+\log(\tau+o(1))}{\E_*D(S)}
    \longrightarrow v-\frac12.
\]

For the remaining cases, fix $1/2\le x\le1$ and set
$r=\lfloor x\E_*D(S)\rfloor$.
For each $k$-set $S$, define
\[
    \mathcal R_x(S)=\{Z(S)=0,\ D(S)=r,\
        V(S)\le e^{(x\log 2+\varepsilon)\E_*D(S)}\},
\]
and let $Y_x=\sum_{S\in\mathcal I_k}\ind_{\mathcal R_x(S)}$.
Then
\[
    \P_S^{(0)}(Z(S)=0)=(1-q^k)^{n-k}
    =\exp\{-(1+o(1))\E_*Z(S)\}.
\]
Given $Z(S)=0$, we have
$D(S)\sim\Bin(n-k,kpq^{k-1}/(1-q^k))$
with mean $\E_*D(S)/(1-q^k)=(1+o(1))\E_*D(S)$, which implies
\[
    \P_S^{(0)}(D(S)=r\mid Z(S)=0)
    =\exp\{-(I(x)+o(1))\E_*D(S)\}.
\]
By~\eqref{eq:local-conditional},
\[
    \P_S^{(0)}\bigl(
        V(S)\le e^{(x\log 2+\varepsilon)\E_*D(S)}
        \mid Z(S)=0,D(S)=r\bigr)=1-o(1).
\]
Since $\E_*Z(S)=o(\E_*D(S))$, we obtain
$\P_S^{(0)}(\mathcal R_x(S))=\exp\{-(I(x)+o(1))\E_*D(S)\}$.
Therefore
\begin{equation}\label{eq:rare-mean}
    \E Y_x=\mu_k\P_S^{(0)}(\mathcal R_x(S))
    =\mu_k\exp\{-(I(x)+o(1))\E_*D(S)\}.
\end{equation}

To bound $\E Y_x^2$, we split the ordered pairs $(S,T)$
counted by $Y_x^2$ according to their overlap. By the definitions of $V(S)$ and $\mathcal R_x(S)$,
\begin{align*}
    \E\sum_{\substack{S,T\in\mathcal I_k\\
                      |T\setminus S|\le1/p}}
        \ind_{\mathcal R_x(S)}\ind_{\mathcal R_x(T)}
    &\le\E\sum_{S\in\mathcal I_k}\ind_{\mathcal R_x(S)}V(S)\\
    &\le(\E Y_x)e^{(x\log 2+\varepsilon)\E_*D(S)}.
\end{align*}
By~\eqref{eq:pair-count} and~\eqref{eq:middle},
\[
    \E\sum_{\substack{S,T\in\mathcal I_k\\
                      1/p<|S\cap T|<k-1/p}}
        \ind_{\mathcal R_x(S)}\ind_{\mathcal R_x(T)}
    \le\mu_k^2\sum_{1/p<i<k-1/p}P_iq^{-\binom i2}
    \le\mu_k^2e^{-\Omega(k)}.
\]
For $i=|S\cap T|\le1/p$, we have
\begin{align*}
    &\E\bigl[\ind_{\{S,T\in\mathcal I_k\}}
        \ind_{\mathcal R_x(S)}\ind_{\mathcal R_x(T)}\bigr]\\
    &\quad\le x^{-2r}\E\left[
        \ind_{\{S,T\in\mathcal I_k\}}
        \prod_{u\notin S}f_x(|N_S(u)|)
        \prod_{v\notin T}f_x(|N_T(v)|)
    \right]\\
    &\quad\le x^{-2r}q^{2\binom k2-\binom i2}
        F_x(k,p)^{2(n-k)}e^{o(k^3/n^2)},
\end{align*}
where the last inequality follows from Lemma~\ref{lem:products}
with $t=x$ and $\tilde p=p$.

Summing over $i\le1/p$ and using~\eqref{eq:sums}, we obtain
\begin{align*}
    &\E\sum_{\substack{S,T\in\mathcal I_k\\
                       |S\cap T|\le1/p}}
        \ind_{\mathcal R_x(S)}\ind_{\mathcal R_x(T)}\\
    &\quad\le\sum_{i\le1/p}\binom nk^2P_i\,
        x^{-2r}q^{2\binom k2-\binom i2}
        F_x(k,p)^{2(n-k)}e^{o(k^3/n^2)}\\
    &\quad=\mu_k^2x^{-2r}F_x(k,p)^{2(n-k)}e^{o(k^3/n^2)}
        \sum_{i\le1/p}P_iq^{-\binom i2}\\
    &\quad\le\mu_k^2\exp\{-2I(x)\E_*D(S)+o(\E_*D(S))\}
        =(\E Y_x)^2e^{o(\E_*D(S))},
\end{align*}
since $1+pk^4/n^2+k^3/n^2=o(\E_*D(S))$ and
\begin{align*}
    (n-k)\log F_x(k,p)
    &=-\E_*Z(S)-(1-x)\E_*D(S)+o(\E_*D(S)),\\
    r\log x&=x\E_*D(S)\log x+O(1).
\end{align*}
Therefore,
\[
    \E Y_x^2\le(\E Y_x)e^{(x\log 2+\varepsilon)\E_*D(S)}
    +\mu_k^2e^{-\Omega(k)}+(\E Y_x)^2e^{o(\E_*D(S))}.
\]
Since $0\le Y_x\le X_k$ and
$Y_x^2/\min\{B,Y_x\}\le Y_x+Y_x^2/B$ (with $0/0=0$),
Cauchy--Schwarz gives
\begin{equation}\label{eq:trunc}
    \E\min\{B,X_k\}\ge\E\min\{B,Y_x\}
    \ge\frac{(\E Y_x)^2}{\E Y_x+B^{-1}\E Y_x^2}.
\end{equation}
Choose $x=v/\log 2$ if $(\log 2)/2\le v\le\log 2$, and $x=1$ if
$v>\log 2$. Then $x\log 2\le v$ and
$I(x)\ge 1/2-x\log 2$. Since
$\log\mu_k=\E_*D(S)/2+o(\E_*D(S))$
by~\eqref{eq:near-quantile},
$\log\E Y_x\le(v+o(1))\E_*D(S)$.
It follows from $\log B=(v+o(1))\E_*D(S)$ and $\E_*D(S)=o(k)$ that
\[
\begin{aligned}
    \E Y_x+B^{-1}\E Y_x^2
    &\le \E Y_x+(\E Y_x)e^{(x\log 2-v+\varepsilon+o(1))\E_*D(S)}
        +\mu_k^2e^{-\Omega(k)-\log B}\\
    &\qquad+(\E Y_x)\exp\{\log\E Y_x-\log B+o(\E_*D(S))\}\\
    &\le(\E Y_x)e^{(\varepsilon+o(1))\E_*D(S)}.
\end{aligned}
\]
Combining~\eqref{eq:trunc}, \eqref{eq:list-prob}
and~\eqref{eq:rare-mean} gives
\[
    \E_*\min\{1,B/X_k\}
    \ge\frac{\E Y_x}{\mu_k}e^{-(\varepsilon+o(1))\E_*D(S)}
    =\exp\{-(I(x)+\varepsilon+o(1))\E_*D(S)\}.
\]
Letting $\varepsilon\downarrow0$ proves the lower bounds
in~\eqref{eq:first-rate}.

\paragraph{Proof of~\eqref{eq:second-rate}.}
By symmetry and~\eqref{eq:list-prob}, for any fixed $k$-set $S$,
\[
    \E_*\min\{1,B/X_k\}
    =\E_{\P_S^{(0)}}\min\{1,B/X_k\}.
\]
Suppose $\log 2<v<\log 2+1/2$ and put $z_*=2(v-\log 2)\in(0,1)$.
Fix $z_+\in(z_*,1)$ and $C>1$ with $I(C)>I(z_*)+1$.
Choose $\varepsilon>0$ so small that
$(1-2\varepsilon)\log 2+(z_+-\varepsilon)/2>v$. Set
\begin{align*}
    \mathcal B_S
    &=\bigl\{|D(S)-\E_*D(S)|>\varepsilon\E_*D(S)\bigr\}\\
    &\quad{}\cup\bigl\{D(S)-|N_S(\mathcal D(S))|
        +2e_G(\mathcal Z(S)\cup\mathcal D(S))
        >\varepsilon\E_*Z(S)\bigr\}.
\end{align*}
By Chernoff's inequality,
\[
    \P_S^{(0)}\bigl(
        |D(S)-\E_*D(S)|>\varepsilon\E_*D(S)
    \bigr)
    \le 2\exp\left\{-\frac{\varepsilon^2}{3}\E_*D(S)\right\}
    =e^{-\Omega_\varepsilon(\E_*D(S))}.
\]
By the conditional independence used in~\eqref{eq:J-conditional-bound}
and~\eqref{eq:M-conditional-expectation},
the stochastic domination in~\eqref{eq:repeated-neighbors}
remains valid upon further conditioning on $Z(S)$.
Since
\[
    \frac{(\E_*D(S))^2}{k}+p(\E_*D(S))^2
    =O\left(\E_*Z(S)\frac{L^4}{d}\right)
    =o(\E_*Z(S)),
\]
the Chernoff bound and $\E_*Z(S)=o(\E_*D(S))$ give
\[
    \P_S^{(0)}(\mathcal B_S,\ Z(S)\le C\E_*Z(S))
    \le e^{-\omega(\E_*Z(S))}.
\]
On $\{z_+\E_*Z(S)\le Z(S)\le C\E_*Z(S)\}\cap\mathcal B_S^c$,
we have $D'\ge(1-2\varepsilon)\E_*D(S)$ and
$Z'\ge(z_+-\varepsilon)\E_*Z(S)$,
with $D',Z'$ as in the proof of Lemma~\ref{lem:local}.
By~\eqref{eq:local-lower}, Stirling's formula and
$\E_*Z(S)\log(k/\E_*Z(S))\sim\E_*D(S)/2$,
\begin{align*}
    \log X_k\ge\log V(S)
    &\ge D'\log 2+\log\binom{k-D'}{Z'}\\
    &\ge\left((1-2\varepsilon)\log 2
        +\frac{z_+-\varepsilon}{2}+o(1)\right)\E_*D(S).
\end{align*}
Thus $\min\{1,B/X_k\}\le e^{-\eta\E_*D(S)}$ for some $\eta>0$. Since $Z(S)\sim\Bin(n-k,q^k)$ under $\P_S^{(0)}$,
\begin{align*}
    \E_*\min\{1,B/X_k\}
    &\le\P_S^{(0)}(Z(S)<z_+\E_*Z(S))
        +\P_S^{(0)}(Z(S)>C\E_*Z(S))\\
    &\quad{}+\P_S^{(0)}(\mathcal B_S,\ Z(S)\le C\E_*Z(S))
        +e^{-\eta\E_*D(S)}\\
    &\le e^{-I(z_+)\E_*Z(S)}+e^{-I(C)\E_*Z(S)}\\
    &\quad{}+e^{-\omega(\E_*Z(S))}+e^{-\eta\E_*D(S)}.
\end{align*}

Letting $z_+\downarrow z_*$ gives
\[
    \limsup_{n\to\infty}
    \frac{\log\E_*\min\{1,B/X_k\}}{\E_*Z(S)}
    \le-I(z_*)=-I(2(v-\log 2)).
\]

For the lower bound, fix $0<z_-<z_*$ and take
$z=\lfloor z_-\E_*Z(S)\rfloor$. Then
\[
    \P_S^{(0)}(Z(S)=z)
    =\exp\{-(I(z_-)+o(1))\E_*Z(S)\}.
\]
Conditionally on $Z(S)=z$, $D(S)\sim\Bin\left(n-k-z,\frac{kpq^{k-1}}{1-q^k}\right),$ with mean $(1+o(1))\E_*D(S)$ and variance $O(\E_*D(S))$.
Thus, by Chebyshev's inequality,
\[
    \P_S^{(0)}\left(
        \left|\frac{D(S)}{\E_*D(S)}-1\right|>\varepsilon
        \,\middle|\,Z(S)=z\right)
    \le\frac{O(\E_*D(S))}{\varepsilon^2(\E_*D(S))^2}\to0.
\]
By \eqref{eq:local-conditional} and
$\E_*Z(S)\log(k/\E_*Z(S))\sim\E_*D(S)/2$, we obtain
\[
    \frac{\log V(S)}{\E_*D(S)}
    \xrightarrow{\P_S^{(0)}(\,\cdot\mid Z(S)=z)}\log 2+z_-/2.
\]
Fix $0<\varepsilon<v-1/2$. By symmetry, Markov's inequality
and~\eqref{eq:intermediate-overlap}--\eqref{eq:far-mean},
\begin{align*}
    &\P_S^{(0)}\bigl(X_k-V(S)>e^{(1/2+\varepsilon)\E_*D(S)}
        \mid Z(S)=z\bigr)\\
    &\quad\le\frac{\E_*[X_k-V(S)]}
        {e^{(1/2+\varepsilon)\E_*D(S)}\P_S^{(0)}(Z(S)=z)}\\
    &\quad\le\frac{e^{-\Omega(k)}+\mu_k e^{O(1+pk^4/n^2)}}
        {e^{(1/2+\varepsilon)\E_*D(S)-(I(z_-)+o(1))\E_*Z(S)}}\\
    &\quad=e^{-\varepsilon\E_*D(S)+o(\E_*D(S))}=o(1),
\end{align*}
where the last estimate follows from~\eqref{eq:near-quantile}
and $1+pk^4/n^2+\E_*Z(S)=o(\E_*D(S))$.
Since $\log 2+z_-/2<v$ and $1/2+\varepsilon<v$, we obtain
\[
    \P_S^{(0)}(X_k\le B\mid Z(S)=z)=1-o(1).
\]

Consequently,
\begin{align*}
    \E_*\min\{1,B/X_k\}
    &\ge\P_S^{(0)}(Z(S)=z)\P_S^{(0)}(X_k\le B\mid Z(S)=z)\\
    &\ge\exp\{-(I(z_-)+o(1))\E_*Z(S)\}.
\end{align*}

Letting $z_-\uparrow z_*$ implies
\[
    \liminf_{n\to\infty}
    \frac{\log\E_*\min\{1,B/X_k\}}{\E_*Z(S)}
    \ge-I(z_*),
\]
completing \eqref{eq:second-rate}.
\end{proof}

\subsection{Almost-exact recovery}\label{subsec:approxproof}

\begin{proof}[Proof of Theorem~\ref{thm:approx}]
In either part of the theorem, $|k-k_0|=O(nq^{k_0})$ by
Proposition~\ref{prop:location} and~\eqref{eq:cutoff-size}.
By Lemma~\ref{lem:competition},
\begin{align*}
    \E_*\left|
        \frac{\binom{|S\cap S'|}{2}}{\binom{k}{2}}
        -\ind_{\{|S'\setminus S|\le 1/p\}}
    \right|
    &\le \frac{2}{kp}
        +\P_*\bigl(1/p<|S\cap S'|<k-1/p\bigr)\\
    &\le \frac{2}{kp}+\P_*\bigl(X_k\ne V(S)+F(S)\bigr)
    =o(1).
\end{align*}
Since $S'$ is uniform on $\mathcal I_k$ conditional on $(G,S)$,
\eqref{eq:risk} gives
\begin{equation}\label{eq:posterior}
    \mmse(k)
    =\P_*\bigl(|S'\setminus S|>1/p\bigr)+o(1)
    =\E_*\!\left[1-\frac{V(S)}{X_k}\right]+o(1).
\end{equation}

Set $u_n=(1+pk^4/n^2)\log n$. By~\eqref{eq:competition}
with $u_n/2$ in place of $u_n$,
\begin{align*}
    &\P_*\left(
        \ind_{\{V(S)\le\mu_k e^{-2u_n}\}}-e^{-u_n}
        \le 1-\frac{V(S)}{X_k}
        \le \ind_{\{V(S)\le\mu_k e^{2u_n}\}}+e^{-u_n}
    \right)\\
    &\qquad\ge
    \P_*\bigl(\mu_k e^{-u_n}\le X_k\le V(S)+\mu_k e^{u_n}\bigr)
    =1-o(1).
\end{align*}
Since $0\le 1-V(S)/X_k\le 1$, \eqref{eq:posterior} gives
\begin{equation}\label{eq:risk-bounds}
    \P_*\bigl(V(S)\le\mu_k e^{-2u_n}\bigr)-o(1)
    \le\mmse(k)
    \le\P_*\bigl(V(S)\le\mu_k e^{2u_n}\bigr)+o(1).
\end{equation}

Under~\eqref{eq:shift}, \eqref{eq:log-mu-shift} and~\eqref{eq:local-lln}
give
\[
    \frac{\log(V(S)/\mu_k)}{\E_*D(S)}
    \xrightarrow{\P_*}\log 2-\frac{s}{2}.
\]
Since $pk^4/n^2=O(nL^4/d^3)$ and $\E_*D(S)\asymp nL^3/d^2$,
we have $u_n=o(\E_*D(S))$. Thus~\eqref{eq:risk-bounds}
gives~\eqref{eq:mmse-transition}.

For~\eqref{eq:normalrisk}, suppose that $1/4<\delta<1/3$,
without assuming~\eqref{eq:shift}. By the definition of $t_B$,
\[
    \bigl|t_{\mu_k e^{\pm 2u_n}}-t_{\mu_k}\bigr|
    =\frac{2u_n}{\sqrt{\E_*Z(S)}\log(k/\E_*Z(S))}
    =O\!\left(\frac{d}{\sqrt n\,L}
        +\frac{\sqrt n\,L^3}{d^2}\right)=o(1).
\]
Since $\Phi$ is continuous, \eqref{eq:clt} implies that the
distribution functions of $t_{V(S)}$ converge uniformly to $\Phi$.
Hence, for either sign,
\[
    \P_*\bigl(V(S)\le\mu_k e^{\pm 2u_n}\bigr)
    =\Phi\bigl(t_{\mu_k e^{\pm 2u_n}}\bigr)+o(1)
    =\Phi(t_{\mu_k})+o(1).
\]
Substituting into~\eqref{eq:risk-bounds} proves~\eqref{eq:normalrisk}.
\end{proof}

To verify~\eqref{eq:list-risk} under the assumptions
of~\eqref{eq:normalrisk}, write $t_B(j)$ for $t_B$ at planted size $j$.
At $j=m_\tau$, the proof of~\eqref{eq:normallist} applies to
$\E_*\min\{1,B/X_{m_\tau}\}$ for $d=n^{\delta+o(1)}$, since
\eqref{eq:clt} and~\eqref{eq:local-dominance} hold in this range
and~\eqref{eq:list-sandwich-2} holds for all real $B>0$. Hence
\begin{align*}
    \frac{\E\min\{\lceil\mu_k\rceil,X_{m_\tau}\}}{\mu_{m_\tau}}
    &=\frac{\E\min\{\mu_k,X_{m_\tau}\}}{\mu_{m_\tau}}
      +O\!\left(\frac{1}{\mu_{m_\tau}}\right)\\
    &=\Phi\bigl(t_{\mu_k}(m_\tau)\bigr)+o(1).
\end{align*}

Since $|k-m_\tau|=O(nL^2/d^2)$, we have $\frac{k}{m_\tau}=1+O(L/d)$ and
\[
    \frac{(n-k)q^k}{(n-m_\tau)q^{m_\tau}}
    =1+O(L^2/d).
\]
Substituting into the definition of $t_B$ and using
$|\log\mu_k|=O(nL^3/d^2)$ by~\eqref{eq:log-mu-shift},
we obtain
\[
    \bigl|t_{\mu_k}(m_\tau)-t_{\mu_k}(k)\bigr|
    =O\!\left(\frac{L^2}{d}\,
        \frac{nL^3/d^2}{\sqrt n\,L^2/d}\right)
    =O\!\left(\frac{\sqrt n\,L^3}{d^2}\right)=o(1).
\]
Thus~\eqref{eq:list-risk} follows from~\eqref{eq:normalrisk}.

We now return to the planted clique model, fixing the clique
size $k=k(n)$ and varying the background edge probability $q$.
Write $\mmse(k,q)$ for the normalized edge MMSE and recall
that $q_0=\binom nk^{-1/\binom k2}$ is the first moment threshold.

\begin{corollary}\label{cor:clique}
Suppose that $k=n^{1-\delta+o(1)}$ for some fixed
$1/4<\delta<1/3$. For $0<q<1$, define $t(q)$ by
\begin{equation}\label{eq:clique-shift}
    \log\mu_k=\binom{k}{2}\log\frac{q}{q_0}
    =\frac{k^2}{e^2n}
      \left[(1+2\log 2)\log\frac nk+3+2\log 2\right]
     +t(q)\frac{k}{e\sqrt n}\log\frac nk.
\end{equation}
Then, uniformly over $0<q<1$,
\begin{equation}\label{eq:clique-risk}
    \mmse(k,q)=\Phi\bigl(t(q)\bigr)+o(1).
\end{equation}
\end{corollary}

By~\eqref{eq:clique-shift}, the shift and width of the
transition on the $\log q$ scale satisfy
\begin{align*}
    \left.\log\frac{q}{q_0}\right|_{t(q)=0}
    &\sim\frac{2(1+2\log 2)}{e^2n}\log\frac nk,\\
    \frac{\mathrm d\log q}{\mathrm dt}
    &=\frac{2}{e(k-1)\sqrt n}\log\frac nk
    \sim\frac{2}{ek\sqrt n}\log\frac nk.
\end{align*}
In particular, the shift exceeds the width by a factor of
\[
    -t(q_0)\sim\frac{1+2\log 2}{e}\frac{k}{\sqrt n}
    \longrightarrow\infty.
\]

\begin{proof}[Proof of Corollary~\ref{cor:clique}]
Fix $t\in\R$ and solve~\eqref{eq:clique-shift} for $q$ with
$t(q)=t$. Since $k\log(q/q_0)=O(k\log n/n)$ and
$n\log n=o(k^2)$, Stirling's formula gives
\begin{equation}\label{eq:clique-expansion}
    -k\log q
    =\frac{2}{k-1}\log\binom nk-k\log\frac{q}{q_0}
    =2\left(\log\frac nk+1\right)
      +O\!\left(\frac{k\log n}{n}\right).
\end{equation}
In particular, $0<q<1$ for all sufficiently large $n$ and
$kp\sim 2\log(n/k)$. Hence $d=n^{\delta+o(1)}$ and $kp\sim 2L$.
Since $kp^2=O(\log^2 n/k)=o(k\log n/n)$,
\[
    kp=-k\log q+O(kp^2)
      =2\bigl(L-\log(kp)+1\bigr)+o(1)
      =2(L-\log L+1-\log 2)+o(1).
\]

Lemma~\ref{lem:cutoff-estimates} gives $p|k-k_0|=o(1)$ and
$nq^{k_0}\sim k^2/(e^2n)$. Since $\log L=o(L)$ and
$\log\mu_k=O(k^2L/n)$ by~\eqref{eq:clique-shift},
\eqref{eq:log-mean} yields
\[
    |k-k_0|
    =O\!\left(1+\frac{|\log\mu_k|}{L}\right)
    =O(k^2/n)=O(nq^{k_0}).
\]
Thus $|k-m_\tau|=O\bigl((n-m_\tau)q^{m_\tau}\bigr)$
by Proposition~\ref{prop:location}, so~\eqref{eq:normalrisk} applies.

By~\eqref{eq:local-means} and~\eqref{eq:clique-expansion},
\begin{align*}
    \E_*Z(S)
    &=(n-k)q^k
      =\frac{k^2}{e^2n}
       \left(1+O\!\left(\frac{k\log n}{n}\right)\right),\\
    \frac{\E_*D(S)}{\E_*Z(S)}
    &=\frac{kp}{q}
      =-k\log q+O(kp^2)
      =2\left(\log\frac nk+1\right)
       +O\!\left(\frac{k\log n}{n}\right).
\end{align*}
In particular,
$\log(ek/\E_*Z(S))=\log(n/k)+3+O(k\log n/n)$.
Substituting into the definition of $t_{\mu_k}$ and using~\eqref{eq:clique-shift}, we obtain
\begin{align*}
    t_{\mu_k}\sqrt{\E_*Z(S)}\log\frac{k}{\E_*Z(S)}
    &=\log\mu_k-\E_*Z(S)\log\frac{ek}{\E_*Z(S)}
      -\E_*D(S)\log 2\\
    &=t\,\frac{k}{e\sqrt n}\log\frac nk
      +O\!\left(\frac{k^3\log^2 n}{n^2}\right)\\
    &=(t+o(1))\frac{k}{e\sqrt n}\log\frac nk,
\end{align*}
where the last equality uses $k^2\log n/n^{3/2}=o(1)$ for
$\delta>1/4$. Since
$\sqrt{\E_*Z(S)}\log(k/\E_*Z(S))\sim(k/(e\sqrt n))\log(n/k)$,
we have $t_{\mu_k}=t+o(1)$. Hence~\eqref{eq:normalrisk} yields
\begin{equation}\label{eq:clique-pointwise}
    \mmse(k,q)=\Phi(t_{\mu_k})+o(1)=\Phi(t)+o(1).
\end{equation}

To prove uniformity, let $G_q$ denote the observed graph in the
planted clique model. For $0<q<q'<1$, conditional on $(S,G_q)$, let the edges
of $G_{q'}$ be independent with
\[
    \P_*\bigl(e\notin E(G_{q'})\mid S,G_q\bigr)
    =\frac{1-q'}{1-q}\ind_{\{e\notin E(G_q)\}},
    \qquad e\in\binom{[n]}2.
\]
Since $S\to G_q\to G_{q'}$ is a Markov chain,
$\E_*[U_S\mid G_q,G_{q'}]=\E_*[U_S\mid G_q]$.
Hence, by~\eqref{eq:risk} and orthogonality,
\[
    \mmse(k,q')-\mmse(k,q)
    =\frac{\E_*\bigl\|
        \E_*[U_S\mid G_q]-\E_*[U_S\mid G_{q'}]
    \bigr\|_2^2}{\binom{k}{2}}
    \ge 0.
\]

Fix an integer $r\ge2$. Applying~\eqref{eq:clique-pointwise}
with $t=\Phi^{-1}(j/r)$ for $1\le j<r$ and using the
monotonicity of $\mmse(k,q)$ and $\Phi(t(q))$ in $q$, we obtain
\[
    \limsup_{n\to\infty}\sup_{0<q<1}
    \bigl|\mmse(k,q)-\Phi(t(q))\bigr|
    \le\frac1r.
\]
Letting $r\to\infty$ proves~\eqref{eq:clique-risk}.
\end{proof}

\subsection{Recovering a hidden community with few errors}\label{sec:community}

We work under the assumptions of Theorem~\ref{thm:community}.
Since $kp^2=o(1)$, a Taylor expansion and~\eqref{eq:cutoff-size}
give, uniformly for $0\le c<1$,
\begin{equation}\label{eq:ratioW}
    \frac Wk
    =\frac{n-k}{k}(q^k)^{1-c}\exp\{O(kp^2)\}
    \sim e^{-2(1-c)}\left(\frac{d}{2L}\right)^{2c-1}.
\end{equation}

Comparing consecutive terms in the definition of $D_R$ gives $D_R=\frac{k^{R-j}W^j}{(R-j)!\,j!}$ for $j=\left\lfloor\frac{(R+1)W}{k+W}\right\rfloor.$ For fixed $R\ge1$ and fixed $c$, it follows from~\eqref{eq:ratioW}
that, for all sufficiently large $n$,
\[
    j=
    \begin{cases}
        0, & c<1/2,\\
        \lfloor (R+1)/(e+1)\rfloor, & c=1/2,\\
        R, & c>1/2.
    \end{cases}
\]
When $c=0$, \eqref{eq:smallR} gives $(R+1)W/k=O((R+1)L/d)=o(1)$
even for growing $R$. Hence $D_R=k^R/R!$ for all sufficiently large $n$.

\begin{remark}\label{rem:optimal-size}
In the first range of~\eqref{eq:soft}, candidates of size
$k+R-2j$ are asymptotically optimal.
For $0<c<1$, restricting all candidates to size $k$
replaces $D_R$ in~\eqref{eq:soft} by
$(kW)^{\lfloor R/2\rfloor}/(\lfloor R/2\rfloor!)^2$.
\end{remark}
\subsubsection{Likelihood and weighted extensions}

For a fixed $k$-set $S$, the conditional likelihood ratio is
\begin{equation}\label{eq:likelihood}
    \frac{\P_*^{(c)}(G\mid S)}{\P(G)}
    =c^{e_G(S)}
     \left(\frac{1-cp}{q}\right)^{\binom{k}{2}-e_G(S)}
    =\left(\frac{1-cp}{q}\right)^{\binom{k}{2}}r^{e_G(S)},
\end{equation}
where $r=cq/(1-cp)$ (recall that $0^0=1$).
For each $G$, the maximum total weight covered by at most $B$
candidates is
\[
    M_B(G)=\max_{\mathcal L}
    \sum_{S\in\binom{[n]}{k}}
        r^{e_G(S)}
        \ind_{\{\exists\,C\in\mathcal L(G):\,|C\triangle S|\le R\}}.
\]
Since the list can be chosen separately for each $G$, averaging
\eqref{eq:likelihood} over the uniform choice of $S$ gives
\begin{equation}\label{eq:mass}
    \max_{\mathcal L}\P_*^{(c)}
    \bigl(\exists\,C\in\mathcal L(G):\,|C\triangle S|\le R\bigr)
    =\frac{(1-cp)^{\binom{k}{2}}}{\mu_k}\,\E M_B(G).
\end{equation}
For $c=R=0$, $M_B(G)=\min\{B,X_k\}$, and~\eqref{eq:mass}
reduces to~\eqref{eq:list-prob}.

Suppose first that $B=1$ and $R=0$.
Deleting one endpoint of each edge in $G[S]$ leaves an independent
set of size at least $k-e_G(S)$. Hence
\[
    \ind_{\{\alpha(G)\ge k\}}
    \le M_1(G)=r^{\min_{|S|=k}e_G(S)}
    \le r^{(k-\alpha(G))_+}.
\]
Taking expectations and applying~\eqref{eq:mass} and
Theorem~\ref{thm:main}, we obtain
\begin{equation}\label{eq:one-soft}
\begin{aligned}
    0&\le
    \frac{\mu_k}{(1-cp)^{\binom{k}{2}}}
    \max_{\widehat S}\P_*^{(c)}(\widehat S(G)=S)
    -\P(\alpha(G)\ge k)\\
    &\le\sum_{j\ge1}r^j\P(\alpha(G)=k-j)
    \le C_\delta\frac{np^{3/2}}{\log n}\frac{r}{1-r}.
\end{aligned}
\end{equation}
Since $r\le c<1$, \eqref{eq:one-soft} and~\eqref{eq:tail}
give~\eqref{eq:soft} for $B=1$ and $R=0$.

For general $B$ and $R$, fix a candidate $C$ and group the $k$-sets
$S$ with $|C\triangle S|\le R$ according to $U=S\cap C$.
For a given $U$, we must add $j=k-|U|$ vertices from $[n]\setminus C$.
Each new vertex $v$ contributes a factor $r^{|N_U(v)|}$ to the
weight, and each edge between new vertices contributes a factor $r$.

For every candidate $C$,
\begin{equation}\label{eq:small-intersection-sum-bound}
\begin{aligned}
    \sum_{\substack{S\in\binom{[n]}{k}\\
                    |C\triangle S|\le R\\
                    r^{e_G(S\cap C)}<n^{-2(R+1)}}}
        r^{e_G(S)}
    \le n^{-2(R+1)}\sum_{\ell=0}^R\binom n\ell
    \le n^{-(R+1)}.
\end{aligned}
\end{equation}

\begin{lemma}\label{lem:extensions}
Fix $0<c<1$. Call $U\subseteq[n]$ admissible if
$k-R\le |U|\le k$ and $r^{e_G(U)}\ge n^{-2(R+1)}$.
There exists a deterministic sequence $\eta_n\to0$ such that
\begin{equation}\label{eq:extensions}
    \P\left(
        \left|
            \frac{j!}{r^{e_G(U)}W^j}
            \sum_{\substack{J\subseteq[n]\setminus C\\ |J|=j}}
                r^{e_G(U\cup J)}-1
        \right|\le\eta_n
        \quad\text{for all }(j,U,C)
    \right)
    \ge 1-\mu_k^{-\Omega(1)},
\end{equation}
where $(j,U,C)$ ranges over all triples with $U$ an admissible
$(k-j)$-set and $U\subseteq C\subseteq[n]$ satisfying
$|C\setminus U|\le R-j$.
\end{lemma}

\begin{proof}
Since $e_G(U)\sim\Bin(\binom{|U|}{2},p)$ for fixed $U$,
\begin{equation}\label{eq:admissible-sets}
\begin{aligned}
    \E\#\{U\subseteq[n]:U\text{ is admissible}\}
    &=\sum_{j=0}^R\mu_{k-j}
      \sum_{\substack{b\ge0\\r^b\ge n^{-2(R+1)}}}
      \binom{\binom{k-j}{2}}{b}
      \left(\frac pq\right)^b\\
    &\le\mu_k\exp\{O_c((R+1)\log^2 n)\}
    =\mu_k^{1+o(1)}.
\end{aligned}
\end{equation}
By~\eqref{eq:smallR} and~\eqref{eq:near-quantile},
$(R+1)\log^2 n=o(\log\mu_k)$.
The estimate~\eqref{eq:admissible-sets} also holds for $c=0$,
when only the term $b=0$ remains.

Fix $U$ of size $k-j$. For every $J\subseteq[n]\setminus U$,
\begin{equation}\label{eq:weight-factorization}
    r^{e_G(U\cup J)}
    =r^{e_G(U)}r^{e_G(J)}
    \prod_{v\in J}r^{|N_U(v)|}.
\end{equation}
Let $Y_U=\sum_{v\notin U}r^{|N_U(v)|},$ and $Q_U=\sum_{\substack{\{u,v\}\in E(G)\\u,v\notin U}}
        r^{|N_U(u)|+|N_U(v)|}.$ The summands of $Y_U$ are independent and lie in $[0,1]$,
so $\operatorname{Var}(Y_U)\le\E Y_U$.
Since $q+pr=q/(1-cp)$,
\[
    \E Y_U=(n-k+j)(q+pr)^{k-j}
    =W\bigl(1+O(pR)\bigr).
\]
By~\eqref{eq:near-quantile} and~\eqref{eq:ratioW},
\[
    \frac{\log\mu_k}{W}
    =O\left(\frac{L^{1+2c}}{d^{2c}}\right)=o(1).
\]

Conditional on $(N_U(v))_{v\notin U}$, $Q_U$ is a weighted
sum of independent Bernoulli random variables with weights
in $[0,1]$ and conditional mean at most $pY_U^2/2$.
Bernstein's inequality gives, for every fixed $A>0$
and all sufficiently large $n$,
\begin{align*}
    \P\left(|Y_U-\E Y_U|>A\sqrt{W\log\mu_k}\right)
    &\le 2\mu_k^{-A^2/4},\\
    \P\left(Q_U>pY_U^2+A\log\mu_k
        \,\middle|\,(N_U(v))_{v\notin U}\right)
    &\le\mu_k^{-3A/8}.
\end{align*}
Since $(Y_U,Q_U)$ is independent of $G[U]$, a union bound
using~\eqref{eq:admissible-sets} gives
\begin{align*}
    &\P\left(\exists\,\text{admissible }U:
        |Y_U-\E Y_U|>A\sqrt{W\log\mu_k}
        \ \text{or}\ Q_U>pY_U^2+A\log\mu_k\right)\\
    &\qquad\le\mu_k^{1+o(1)}
        \left(2\mu_k^{-A^2/4}+\mu_k^{-3A/8}\right)
    \le\mu_k^{-\Omega(1)}
\end{align*}
for sufficiently large $A$.

We may therefore assume that every admissible $U$ satisfies $Q_U=O(pW^2+\log\mu_k)$, and
\[
    \frac{Y_U}{W}
    =1+O\left(pR+\sqrt{\frac{\log\mu_k}{W}}\right).
\]
By~\eqref{eq:smallR},
\[
    R\sqrt{\frac{\log\mu_k}{W}}
    =O\left(\frac{RL^{1/2+c}}{d^c}\right)=o(1),
    \qquad
    pR^2=o\left(\frac{\log^2 n}{d^2}\right)=o(1).
\]
Hence $R^2/W=o(1)$ and, uniformly for $0\le j\le R$,
\begin{equation}\label{eq:YU-W-ratio}
    \left(\frac{Y_U}{W}\right)^j
    =1+O\left(pR^2+R\sqrt{\frac{\log\mu_k}{W}}\right).
\end{equation}

For $j=0$, the absolute value in~\eqref{eq:extensions} vanishes.
Fix an admissible $U$ of size $k-j$ with $1\le j\le R$ and
any $C\supseteq U$ with $|C\setminus U|\le R-j$.
Conditional on $G$, sample $v_1,\ldots,v_j$ independently
from $[n]\setminus U$ with
\[
    \P(v_a=v\mid G)=\frac{r^{|N_U(v)|}}{Y_U},
    \qquad v\notin U,\quad 1\le a\le j.
\]
A union bound over draws in $C\setminus U$, repeated vertices and adjacent pairs gives
\begin{equation}\label{eq:independent-set-prob}
\begin{aligned}
    &1-\P\bigl(\{v_1,\ldots,v_j\}\in\mathcal I_j,\,
        \{v_1,\ldots,v_j\}\cap C=\varnothing\mid G\bigr)\\
    &\qquad\le
        \frac{j}{Y_U}\sum_{v\in C\setminus U}r^{|N_U(v)|}
        +\binom{j}{2}
        \frac{\sum_{v\notin U}r^{2|N_U(v)|}+2Q_U}{Y_U^2}\\
    &\qquad\le
        \frac{jR}{Y_U}
        +\binom{j}{2}
        \left(\frac1{Y_U}+\frac{2Q_U}{Y_U^2}\right)\\
    &\qquad=O\left(\frac{R^2}{W}+pR^2\right)=o(1).
\end{aligned}
\end{equation}

Each independent $j$-set can be sampled in $j!$ different orders.
By~\eqref{eq:weight-factorization} and~\eqref{eq:independent-set-prob},
\begin{equation}\label{eq:remainder-bound}
\begin{aligned}
    0
    &\le 1-\frac{j!}{r^{e_G(U)}Y_U^j}
        \sum_{\substack{J\subseteq[n]\setminus C\\|J|=j}}
            r^{e_G(U\cup J)}\\
    &\le 1-\frac{j!}{Y_U^j}
        \sum_{\substack{J\in\mathcal I_j\\J\cap C=\varnothing}}
            \prod_{v\in J}r^{|N_U(v)|}
    =O\left(\frac{R^2}{W}+pR^2\right).
\end{aligned}
\end{equation}
Combining \eqref{eq:remainder-bound} with \eqref{eq:YU-W-ratio} proves
\eqref{eq:extensions} with
\[
    \eta_n=K\left(
        pR^2+R\sqrt{\frac{\log\mu_k}{W}}+\frac{R^2}{W}
    \right)=o(1)
\]
for a sufficiently large constant $K$.
\end{proof}

\subsubsection{Optimal candidate sizes and the range of linear gain}

\begin{proof}[Proof of Theorem~\ref{thm:community}]
By~\eqref{eq:mass}, it suffices to estimate $\E M_B(G)$. Suppose first that $0<c<1$ and let $\mathcal E$ be the
event in~\eqref{eq:extensions}.
Fix $C\subseteq[n]$ with $\bigl||C|-k\bigr|\le R$.
On $\mathcal E$, summing over the admissible intersections
$U=S\cap C$ gives, for all nonnegative integers $i,j$
with $i+j\le R$ and $i-j=|C|-k$,
\begin{equation}\label{eq:shell}
\begin{aligned}
    \sum_{\substack{S\in\binom{[n]}{k}\\
                    |C\setminus S|=i,\ |S\setminus C|=j\\
                    S\cap C\text{ admissible}}}
        r^{e_G(S)}
    &=(1+o(1))\frac{W^j}{j!}
        \sum_{\substack{U\subseteq C,\ |U|=k-j\\
                        U\text{ admissible}}}r^{e_G(U)}\\
    &\le (1+o(1))\frac{k^iW^j}{i!\,j!}
        r^{(k-R-\alpha(G[C]))_+}.
\end{aligned}
\end{equation}
Indeed, $e_G(U)\ge (|U|-\alpha(G[C]))_+$ and, uniformly for $i,j\le R$,
\[
    \binom{|C|}{i}=\frac{k^i}{i!}\exp\{O(R^2/k)\}
    =(1+o(1))\frac{k^i}{i!},
\]
since $R=o(w)$ and $w^2/k=O(L/d^2)=o(1)$. If $C$ is independent,
all $\binom{|C|}{i}$ intersections are admissible and have weight one.

Now choose $i,j$ subject to these constraints so that
$i+j$ is as large as possible. Since
$ij/(kW)\le R^2/(kW)=o(1)$, we have
\begin{equation}\label{eq:sum-asymptotic}
    \sum_{\substack{a+b\le R\\a-b=|C|-k}}
        \frac{k^aW^b}{a!\,b!}
    =(1+o(1))\frac{k^iW^j}{i!\,j!}.
\end{equation}
If $i+j=R$, the right-hand side of \eqref{eq:sum-asymptotic} is at most $(1+o(1))D_R$.
If $i+j=R-1$, then
\[
    \frac{k^iW^j}{i!\,j!}
    =\frac{i+1}{k}\frac{k^{i+1}W^j}{(i+1)!\,j!}
    \le\frac Rk D_R.
\]
Summing~\eqref{eq:shell} over $(a,b)$ and
applying~\eqref{eq:small-intersection-sum-bound}, we obtain,
uniformly in $C$,
\begin{equation}\label{eq:ball-positive}
    \sum_{\substack{S\in\binom{[n]}{k}\\ |S\triangle C|\le R}}
        r^{e_G(S)}
    \le (1+o(1))D_R r^{(k-R-\alpha(G[C]))_+}+n^{-(R+1)}.
\end{equation}
Now suppose $c=0$. The admissible sets are precisely the independent
sets of size between $k-R$ and $k$. For each fixed $U$ in this size
range, $Z(U)\sim\Bin(n-|U|,q^{|U|})$ independently of $G[U]$.
Since $pR=o(1)$, \eqref{eq:cutoff-size} and~\eqref{eq:near-quantile}
give, uniformly in $U$,
\[
    \E Z(U)=(n-|U|)q^{|U|}
    \sim(n-k)q^k\sim\frac{\log\mu_k}{L}.
\]
Let $\mathcal E$ be the event that $Z(U)\le\log\mu_k$ for every
admissible $U$. By the binomial upper tail bound and
\eqref{eq:admissible-sets},
\[
    \P(\mathcal E^c)
    \le \sum_{j=0}^R\mu_{k-j}
        \left(\frac{e+o(1)}{L}\right)^{\log\mu_k}
    \le\mu_k^{-\omega(1)}.
\]
For $S\in\mathcal I_k$ with $|S\triangle C|\le R$,
the set $U=S\cap C$ is admissible and
$S\setminus C\subseteq\mathcal Z(U)$.
Hence on $\mathcal E$, Vandermonde's identity gives
\begin{equation}\label{eq:ball-zero}
\begin{aligned}
    \#\{S\in\mathcal I_k:|S\triangle C|\le R\}
    &\le\sum_{i+j\le R}
        \binom{k+R}{i}\binom{\lfloor\log\mu_k\rfloor}{j}\\
    &=\sum_{\ell=0}^R
        \binom{k+R+\lfloor\log\mu_k\rfloor}{\ell}\\
    &=(1+o(1))\frac{k^R}{R!}=(1+o(1))D_R,
\end{aligned}
\end{equation}
where $R^2/k=o(1)$ and
$R\log\mu_k/k=O(RL^2/d)=o(1)$ by~\eqref{eq:smallR}.
The count in~\eqref{eq:ball-zero} vanishes if $\alpha(G[C])<k-R$.
Thus~\eqref{eq:ball-positive} holds also for $c=0$.

In both cases, since $M_B(G)\le Bn^{R+1}$ and
$(R+1)\log n=o(\log\mu_k)$,
\[
    \E\bigl[M_B(G)\ind_{\mathcal E^c}\bigr]
    \le Bn^{R+1}\P(\mathcal E^c)
    \le Bn^{R+1}\mu_k^{-\Omega(1)}=o(B).
\]
Since $\alpha(G[C])\le\alpha(G)$, \eqref{eq:ball-positive}
and Theorem~\ref{thm:main} give
\begin{equation}\label{eq:massupper}
\begin{aligned}
    \E\left[\left(\frac{M_B(G)}{BD_R}
        -\ind_{\{\alpha(G)\ge k\}}\right)_+\right]
    &\le\sum_{j\ge1}r^{(j-R)_+}\P(\alpha(G)=k-j)+o(1)\\
    &\le C_\delta\frac{np^{3/2}}{\log n}
        \left(R+\frac{r}{1-r}\right)+o(1)
    =o(1),
\end{aligned}
\end{equation}
where the last equality follows from $R=o(w)$ and $r\le c<1$.

Fix $\varepsilon>0$. Whenever $|\ell-k|=o(w)$,
we have $|\ell-m_\tau|=o(w)$ and
$\log\mu_\ell\sim\log\mu_k$ by~\eqref{eq:near-quantile}.

Suppose first that $B\le\mu_k^{\log 2-\varepsilon}$.
Choose $(i,j)$ attaining the maximum in $D_R$ and let
$\ell=k+R-2j$ be the candidate size. We greedily select independent $\ell$-sets, discarding all
sets within Hamming distance $2R$ of each selected set.
Since $|\ell-k|\le R$ and
\[
    B\sum_{h=0}^{2R}\binom nh
    \le Bn^{2R+1}
    \le\mu_k^{\log 2-\varepsilon+o(1)}
    \le\mu_\ell^{\log 2-\varepsilon/2},
\]
\eqref{eq:many-independent} with $k$ replaced by $\ell$ and $\varepsilon$ by $\varepsilon/2$ gives
\begin{align*}
    &\P\bigl(\mathcal E,\ \exists\,C_1,\ldots,C_B\in\mathcal I_\ell:
        |C_a\triangle C_b|>2R\ \text{for all }a<b\bigr)\\
    &\qquad\ge\P\bigl(\mathcal E,\,X_\ell\ge Bn^{2R+1}\bigr)\\
    &\qquad\ge\P(X_\ell>0)-o(1)
    =\P(\alpha(G)\ge\ell)-o(1).
\end{align*}
For $0<c<1$, \eqref{eq:shell} gives weight at least
$(1-o(1))k^iW^j/(i!\,j!)=(1-o(1))D_R$ in each ball.
For $c=0$, we have $\ell=k+R$, and each $C_a$ contains
$\binom{k+R}{R}\sim k^R/R!=D_R$ independent $k$-sets.
The balls are pairwise disjoint, so
\[
    M_B(G)\ge\sum_{a=1}^B
        \sum_{\substack{S\in\binom{[n]}{k}\\ |S\triangle C_a|\le R}}
            r^{e_G(S)}
    \ge(1-o(1))BD_R.
\]
Taking expectations and using~\eqref{eq:massupper}, we obtain
\[
    \P(\alpha(G)\ge\ell)-o(1)
    \le\frac{\E M_B(G)}{BD_R}
    \le\P(\alpha(G)\ge k)+o(1).
\]
Since $|\ell-k|\le R=o(w)$, \eqref{eq:tail} and~\eqref{eq:mass}
yield~\eqref{eq:soft} for $B\le\mu_k^{\log 2-\varepsilon}$.
The construction also shows that candidates of size
$k+R-2j$ are asymptotically optimal.

Suppose now that $B\ge\mu_k^{\log 2+\varepsilon}$.
Let $b=\lceil\log n\rceil$. Every $C$ with
$\alpha(G[C])\ge k-R-b$ contains an independent $(k-R-b)$-set. Hence
\[
    \#\{C\subseteq[n]: |C|\le k+R,\ \alpha(G[C])\ge k-R-b\}
    \le X_{k-R-b}\sum_{h=0}^{2R+b}\binom nh.
\]
For $\alpha(G[C])<k-R-b$, we have $r^{(k-R-\alpha(G[C]))_+}\le r^b$.
Thus on $\mathcal E$, \eqref{eq:ball-positive} gives
\[
    \frac{M_B(G)}{BD_R}
    \le (1+o(1))\left(
        r^b+\frac{X_{k-R-b}}{B}\sum_{h=0}^{2R+b}\binom nh
    \right)+o(1).
\]
Since $R+b=o(w)$ and $(2R+b+1)\log n=o(\log\mu_k)$,
\eqref{eq:massupper} and~\eqref{eq:many-independent} yield
\begin{align*}
    \frac{\E M_B(G)}{BD_R}
    &\le \E\min\left\{1,\frac{M_B(G)}{BD_R}\right\}+o(1)\\
    &\le \P\bigl(X_{k-R-b}>\mu_{k-R-b}^{\log 2+\varepsilon/2}\bigr)
        +r^b+\mu_k^{-\varepsilon/2+o(1)}+o(1)
    =o(1).
\end{align*}
Applying~\eqref{eq:mass} completes the proof of~\eqref{eq:soft}.

Finally, suppose $0<c<1$ and restrict all candidates to size $k$.
Then $i=j$ in~\eqref{eq:shell}, and the largest coefficient
occurs at $i=j=\lfloor R/2\rfloor$.
The same argument gives the upper bounds with $D_R$ replaced
throughout by the coefficient in Remark~\ref{rem:optimal-size}.
For the lower bound, select independent $k$-sets as above and
apply~\eqref{eq:shell} with $i=j=\lfloor R/2\rfloor$.
\end{proof}

\begin{corollary}\label{cor:addvertex}
Let $s(k,c)$ be the optimal probability of exact recovery with a
single candidate at planted size $k$. If $|k-m_\tau|=o(w)$, then,
uniformly for $0\le c\le c_*<1$,
\begin{equation}\label{eq:addvertex}
  \frac{s(k+1,c)}{s(k,c)}
    =\frac{k+1}{W}\left(1+
       O_{\delta,c_*,\tau}\left(\frac{np^{3/2}}{\log n}\right)\right).
\end{equation}
In particular, the ratio tends to infinity for fixed $c<1/2$ and
to zero for fixed $c>1/2$. For $c=1/2+\lambda/(2L)$ with fixed
$\lambda\in\R$ it tends to $\exp(1-\lambda)$.
\end{corollary}

\begin{proof}
By Theorem~\ref{thm:main} and~\eqref{eq:tail},
\[
    \frac{\P(\alpha(G)\ge k+1)}{\P(\alpha(G)\ge k)}
    =1-\frac{\P(\alpha(G)=k)}{\P(\alpha(G)\ge k)}
    =1+O_{\delta,\tau}(1/w).
\]
Since $r\le c\le c_*<1$, applying~\eqref{eq:one-soft}
at $k$ and $k+1$ gives
\begin{align*}
    \frac{s(k+1,c)}{s(k,c)}
    &=(1-cp)^k\frac{\mu_k}{\mu_{k+1}}
    \frac{\P(\alpha(G)\ge k+1)+O_{\delta,c_*}(1/w)}
         {\P(\alpha(G)\ge k)+O_{\delta,c_*}(1/w)}\\
    &=\frac{k+1}{n-k}
    \left(\frac{1-cp}{q}\right)^k
    \left(1+O_{\delta,c_*,\tau}(1/w)\right)\\
    &=\frac{k+1}{W}
    \left(1+O_{\delta,c_*,\tau}(1/w)\right),
\end{align*}
which proves~\eqref{eq:addvertex}.

By~\eqref{eq:ratioW}, uniformly for $0\le c\le c_*<1$,
\begin{equation}\label{eq:stirling-ratio-asymptotic}
    \frac{s(k+1,c)}{s(k,c)}
    \sim e^{2(1-c)}
    \left(\frac{d}{2L}\right)^{1-2c}.
\end{equation}
The right-hand side tends to infinity for fixed $c<1/2$ and to zero
for fixed $c>1/2$. For $c=1/2+\lambda/(2L)$,
\[
    e^{2(1-c)}
    \left(\frac{d}{2L}\right)^{1-2c}
    =\exp\left\{
        1-\frac{\lambda}{L}
        -\frac{\lambda}{L}\log\frac{d}{2L}
    \right\}
    \longrightarrow e^{1-\lambda}.
    \qedhere
\]
\end{proof}

\section*{Statement of generative AI use}
The authors acknowledge the use of GPT-6.2-Astra and DeepSeek-V4-Pro during 
the research and writing of this article, as well as GPT-6.3-Astra in the final revision phases. 
Inspired by Bohman and Hofstad~\cite{BH}, the authors proved Theorem~\ref{thm:main} independently
and subsequently realized that it could be applied to PIS recovery.
The main results in Sections~\ref{sec:preview}--\ref{subsec:softintro} were obtained by GPT-6.2-Astra using this approach.
 The final language
polishing was performed by GPT-6.3-Astra and DeepSeek-V4-Pro. The authors take sole responsibility for the veracity of the mathematical content of the paper.

\end{document}